\documentclass[11pt]{article}
\usepackage[latin1]{inputenc}
\usepackage{amsmath,amsthm,amssymb}
\usepackage{amsfonts}
\usepackage{amsmath,amsthm,amssymb,amscd}
\usepackage{latexsym}
\usepackage{color}
\usepackage{graphicx}
\usepackage{mathrsfs}
\usepackage{hyperref}
\usepackage{cite}

\makeatletter \@addtoreset{equation}{section} \makeatother

\newtheorem{theorem}{Theorem}[section]
\newtheorem{definition}{Definition}[section]

\newtheorem{proposition}{Proposition}[section]
\newtheorem{lemma}{Lemma}[section]
\newtheorem{remark}{Remark}[section]

\newtheorem{corollary}[theorem]{Corollary}

\allowdisplaybreaks[4]
\author{}

\begin{document}
	
	\title
	{\bf Complete Classification and Symmetry Breaking of Ground States in Spin-\(F\) Bose-Einstein Condensates}
	
	\date{}
	
	\maketitle
	\begin{center}
		\author{\bf{Juncheng Wei}}
		\footnote{Email addresses: wei@math.cuhk.edu.hk (Wei).}
		\author{\bf{Maoding Zhen}}
		\footnote{Email addresses: maodingzhen@163.com (Zhen).}
	\end{center}
	\begin{center}
		\footnotesize {1 Department of Mathematics, Chinese University of Hong Kong, Shatin, NT, Hong Kong}\\
		\footnotesize {2 School of Mathematics, Hefei University of Technology, Hefei, 230009, P. R. China}\\
	\end{center}

	\begin{abstract}
		{Spin-$F$ Bose--Einstein condensates (BECs) provide a
fundamental platform for exploring the interplay between
superfluidity, quantum magnetism, and spontaneous symmetry
breaking in ultracold atomic gases. Spin-exchange collisions
redistribute particles among magnetic sublevels while
preserving the total particle number and longitudinal
magnetization. The competition among the $F+1$ admissible
$s$-wave scattering channels, together with quantum kinetic
energy and external confinement, gives rise to diverse
magnetic phases and intricate ground-state structures
\cite{HOT,Stenger}. In this paper, we investigate the existence, uniqueness, and qualitative properties
of ground states for two-dimensional spin-$F$ Gross--Pitaevskii
systems with arbitrary positive integer spin $F$ and general
rotationally invariant two-body contact interactions.
Under two explicit classes of ferromagnetic coupling conditions,
we establish a complete classification of ground states
with prescribed mass and longitudinal magnetization.
These yield an exact reduction of the constrained vector-valued
variational problem to a scalar minimization problem.
In particular, every ground state is necessarily the product
of a positive scalar minimizer and a spatially constant
spin-coherent vector, and conversely.
The component amplitudes and admissible phases are determined
explicitly, thereby providing a rigorous justification of
the single-mode approximation for arbitrary integer spin.
For attractive effective interactions, we identify the sharp
critical mass separating existence from nonexistence and
establish uniqueness in the small-mass regime.
As the prescribed mass approaches the critical value from
below, we derive precise concentration rates, limiting
profiles, and leading-order energy asymptotics for power-law
and ring-shaped trapping potentials.
We further establish rotational symmetry breaking in
ring-shaped traps and characterize the componentwise
blow-up behavior in the simultaneous limits of mass
concentration and magnetization saturation.

		}\medskip
		
		\medskip
		
	\end{abstract}

	\section{Introduction}
	In the early experiments, magnetic traps were used and the spin degrees of the atoms
	were then frozen. In the optical trap, particles with different hyperfine states allow different
	angular momentum in space, resulting in a rich variety of spin texture. Therefore, degenerate quantum spinor gases maintain both magnetism and superfluidity, and are quite
	promising for many fields, such as topological quantum structure, fractional quantum
	Hall effect. For a spin-F Bose condensate, there are 2F+1 hyperfine states
	and the spinor condensate can be described by a 2F+1 component vector wave function. For the theory of spinor BEC,
	we refer to \cite{HOT,Stenger,KYU} and references therein.
	
Let $F\geq 1$ be an integer and
set $n=2F+1$. We consider a spin-$F$ Bose--Einstein
condensate confined by a spin-independent trapping
potential $V:\mathbb{R}^2\to[0,\infty)$. Within the
mean-field approximation, the condensate is described
by a complex-valued spinor
\begin{equation*}
    \Phi(x)
    =(\varphi_F(x),\varphi_{F-1}(x),\ldots,
    \varphi_{-F}(x))^T:
    \mathbb{R}^2\longrightarrow\mathbb{C}^{n},
\end{equation*}
whose particle density and spin density are respectively
given by
\begin{equation*}
    \rho^2(\Phi)=\Phi^\dagger\Phi
    =\sum_{m=-F}^{F}|\varphi_m|^2,
    \
    \mathbf{S}(\Phi)
    =\left(\Phi^\dagger f_x\Phi,
    \Phi^\dagger f_y\Phi,
    \Phi^\dagger f_z\Phi\right).
\end{equation*}
Here $f_x,f_y$ and $f_z$ denote the Hermitian generators
of the $(2F+1)$-dimensional irreducible representation
of $SO(3)$, satisfying
\begin{equation*}
    [f_x,f_y]=if_z,\
    [f_y,f_z]=if_x,\
    [f_z,f_x]=if_y,
\end{equation*}
together with the Casimir identity
$
    f_x^2+f_y^2+f_z^2=F(F+1)I_n.
$
Let $\mathcal H_F\simeq\mathbb C^{2F+1}$ and let
$U_F:\mathrm{SU}(2)\to\mathcal U(\mathcal H_F)$
denote the irreducible spin-$F$ representation.
By the Clebsch--Gordan decomposition, we have
\[
\mathcal H_F\otimes\mathcal H_F
=\bigoplus_{J=0}^{2F}\mathcal H_J,
\
\dim\mathcal H_J=2J+1.
\]
For the exchange operator $\mathcal P$,
$
\mathcal P(u\otimes v)=v\otimes u,
\
\mathcal P|_{\mathcal H_J}
=(-1)^{2F-J}I_{\mathcal H_J}.
$
Since $F\in\mathbb N$, then
\[
\begin{aligned}
\operatorname{Sym}^2(\mathcal H_F)=\ker(\mathcal P-I)=\bigoplus_{\substack{0\leq J\leq 2F\\ J\ {\rm even}}}
\mathcal H_J=\bigoplus_{r=0}^{F}\mathcal H_{2r},
\end{aligned}
\]
with
$
\dim\operatorname{Sym}^2(\mathcal H_F)=\sum_{r=0}^{F}(4r+1)=(F+1)(2F+1)=\frac{(2F+1)(2F+2)}{2}.
$
Let $P_{2r}$ be the orthogonal projection onto
$\mathcal H_{2r}$. Then
\[
\begin{gathered}
P_{2r}^*=P_{2r},
\
P_{2r}P_{2s}=\delta_{rs}P_{2r},\ \operatorname{Ran}P_{2r}=\mathcal H_{2r},
\
\operatorname{rank}P_{2r}=4r+1,\ \sum_{r=0}^{F}P_{2r}
=I_{\operatorname{Sym}^2(\mathcal H_F)}.
\end{gathered}
\]
Schur's lemma yields
\[
\begin{gathered}
P_{2r}TP_{2s}
=\delta_{rs}g_{2r}P_{2r},
\ g_{2r}\in\mathbb R,\
T|_{\mathcal H_{2r}}=g_{2r}I_{\mathcal H_{2r}},
\
T=\sum_{r=0}^{F}g_{2r}P_{2r}.
\end{gathered}
\]
Consequently, for every $z\in\mathcal H_F$, then
\[
\begin{aligned}
q(z)=\langle z\otimes z,T(z\otimes z)\rangle=\sum_{r=0}^{F}g_{2r}
\langle z\otimes z,P_{2r}(z\otimes z)\rangle=\sum_{r=0}^{F}g_{2r}
\|P_{2r}(z\otimes z)\|^2=\sum_{r=0}^{F}g_{2r}W_{2r}(z),
\end{aligned}
\]
where
$
W_{2r}(z):=\|P_{2r}(z\otimes z)\|^2\geq0,\ \sum_{r=0}^{F}W_{2r}(z)
=\|z\otimes z\|^2=|z|^4.
$
For any $z\in\mathbb{C}^{n}$, the corresponding quartic
interaction polynomial is given by
\begin{equation*}
\begin{aligned}
    q(z)=\langle z\otimes z,T(z\otimes z)\rangle=\sum_{r=0}^{F}g_{2r}
    \left\|P_{2r}(z\otimes z)\right\|^2
    =\sum_{r=0}^{F}g_{2r}W_{2r}(z),
\end{aligned}
\end{equation*}
where, for $J\in\{0,2,\ldots,2F\}$,
$
    W_J(z)=\sum_{a=-J}^{J}|A_{Ja}(z)|^2,
   \
    A_{Ja}(z)=z^TC_{Ja}z,
$
and $C_{Ja}$ is the real symmetric matrix determined
by the Clebsch--Gordan coefficients
\begin{equation*}
    (C_{Ja})_{m\ell}
    =\langle J,a\mid F,m;F,\ell\rangle,
   \ -F\leq m,\ell\leq F.
\end{equation*}
By orthogonality and completeness of the Clebsch--Gordan decomposition,
$
    \sum_{r=0}^{F}W_{2r}(z)=|z|^4.
$
For the spin-coupling operator
$
    \mathcal{K}=\sum_{j=x,y,z}f_j\otimes f_j,
$
we infer from the angular momentum addition formula
that
\begin{equation*}
    \left.\mathcal{K}\right|_{\mathcal{H}_J}
    =t_J I_{\mathcal{H}_J},
   \
    t_J=\frac{1}{2}
    \left[J(J+1)-2F(F+1)\right].
\end{equation*}
It follows that
$
    |\mathbf{S}(z)|^2=\langle z\otimes z,
    \mathcal{K}(z\otimes z)\rangle=\sum_{r=0}^{F}t_{2r}W_{2r}(z).
$
Since $t_{2F}=F^2$ and
$t_{2F-2}=F^2-4F+1$, eliminating the two highest
scattering channels from the preceding identities
leads to the following equivalent representation
of the interaction polynomial:
\begin{equation}\label{E2}
    q(z)
    =\tau_0|z|^4+\tau_1|\mathbf{S}(z)|^2
    +\sum_{J\in\mathcal{J}_F}\kappa_J
    \sum_{a=-J}^{J}|A_{Ja}(z)|^2,
\end{equation}
where
$
    \mathcal{J}_F
    =\{J\in 2\mathbb{N}_0:0\leq J\leq 2F-4\},
    \ \mathcal{J}_1=\varnothing,
$
and the interaction coefficients are uniquely
determined by
\begin{equation*}
    \tau_1=\frac{g_{2F}-g_{2F-2}}{4F-1},
    \
    \tau_0=g_{2F}-F^2\tau_1,
    \
    \kappa_J=g_J-\tau_0-\tau_1t_J.
\end{equation*}
The decomposition \eqref{E2} separates the
density-dependent interaction, the spin-exchange
interaction and the residual spin-pair interactions,
while retaining all rotationally invariant two-body
scattering channels.

In the absence of external magnetic fields and
long-range dipolar interactions, the dimensionless
Gross--Pitaevskii energy functional associated with
the spin-$F$ condensate takes the form
\begin{equation*}
\begin{aligned}
    E_F(\Phi)
    &=\frac{1}{2}\int_{\mathbb{R}^2}
    \left(|\nabla\Phi|^2+V(x)|\Phi|^2\right)\,dx
    +\frac{1}{4}\int_{\mathbb{R}^2}q(\Phi)\,dx\\
    &=\frac{1}{2}\int_{\mathbb{R}^2}
    \left(|\nabla\Phi|^2+V(x)|\Phi|^2\right)\,dx+\frac{\tau_0}{4}
    \int_{\mathbb{R}^2}|\Phi|^4\,dx
    +\frac{\tau_1}{4}
    \int_{\mathbb{R}^2}|\mathbf{S}(\Phi)|^2\,dx\\
    &\quad+\frac{1}{4}
    \sum_{J\in\mathcal{J}_F}\kappa_J
    \sum_{a=-J}^{J}
    \int_{\mathbb{R}^2}|A_{Ja}(\Phi)|^2\,dx.
\end{aligned}
\end{equation*}
It is worth observing that the quartic polynomial
$q$ is invariant under the natural action of
$U(1)\times SO(3)$ on $\mathbb{C}^{n}$, namely,
\begin{equation*}
    q\left(e^{i\theta}D^{(F)}(R)z\right)=q(z),
    \
    (\theta,R)\in\mathbb{R}\times SO(3),
\end{equation*}
where $D^{(F)}$ denotes the irreducible spin-$F$
representation of $SO(3)$.

The conservation of the total particle number and
the longitudinal magnetization naturally leads to
the two integral constraints
\begin{equation*}
\begin{aligned}
    \int_{\mathbb{R}^2}|\Phi|^2\,dx
    &=\sum_{m=-F}^{F}
    \int_{\mathbb{R}^2}|\varphi_m|^2\,dx=N,\\
    \int_{\mathbb{R}^2}\Phi^\dagger f_z\Phi\,dx
    &=\sum_{m=-F}^{F}m
    \int_{\mathbb{R}^2}|\varphi_m|^2\,dx=M,
\end{aligned}
\end{equation*}
where $N>0$ and $|M|\leq FN$.
Since prescribing the longitudinal magnetization
generally breaks the full spin-rotational invariance
of the admissible class, the constrained variational
problem exhibits a more delicate structure than
the corresponding unconstrained spin optimization
problem. For subsequent analysis, we introduce the Hermitian
matrix-valued quadratic map
\begin{equation*}
\begin{aligned}
    B_{\mathbb{C}}(z)=\tau_0|z|^2I_n
    +\tau_1\sum_{j=x,y,z}S_j(z)f_j+\sum_{J\in\mathcal{J}_F}
    \kappa_J\sum_{a=-J}^{J}
    (C_{Ja}\bar{z})(C_{Ja}\bar{z})^\dagger.
\end{aligned}
\end{equation*}
A straightforward computation gives
\begin{equation*}
    q(z)=z^\dagger B_{\mathbb{C}}(z)z,
   \
    \frac{\partial q}{\partial\bar{z}}
    =2B_{\mathbb{C}}(z)z.
\end{equation*}
Consequently, at every constrained critical point
satisfying the constraint qualification, the
associated Euler--Lagrange system reads
\begin{equation}\label{E1}
    -\Delta\Phi+
    \left[V(x)I_n+\lambda I_n+\mu f_z
    +B_{\mathbb{C}}(\Phi)\right]\Phi=0
    \ \mbox{in }\mathbb{R}^2,
\end{equation}
where $\lambda,\mu\in\mathbb{R}$ are the Lagrange
multipliers corresponding to the prescribed particle
number and longitudinal magnetization, respectively.

More explicitly, system \eqref{E1} can be expressed
as a system of $2F+1$ coupled nonlinear elliptic
equations
\begin{equation}\label{eq9.4}
\begin{aligned}
    0={}&-\Delta\varphi_m+
    \left(V(x)+\lambda+\mu m
    +\tau_0\rho^2(\Phi)\right)\varphi_m+\tau_1mS_z(\Phi)\varphi_m\\
    &+\frac{\tau_1}{2}
    \left(S_x(\Phi)-iS_y(\Phi)\right)
    \nu_{m-1}\varphi_{m-1}+\frac{\tau_1}{2}
    \left(S_x(\Phi)+iS_y(\Phi)\right)
    \nu_m\varphi_{m+1}\\
    &+\sum_{J\in\mathcal{J}_F}\kappa_J
    \sum_{a=-J}^{J}A_{Ja}(\Phi)
    (C_{Ja}\overline{\Phi})_m,
    \ -F\leq m\leq F,
\end{aligned}
\end{equation}
where
\begin{equation*}
    \nu_m=\sqrt{(F-m)(F+m+1)},
    \ -F\leq m\leq F-1,
\end{equation*}
with the convention that all terms involving magnetic
indices outside $\{-F,\ldots,F\}$ vanish.
Throughout the sequel, we assume that
$V\in C(\mathbb{R}^2,[0,\infty))$ satisfies the
coercivity condition
$
    \lim_{|x|\to\infty}V(x)=+\infty.
$
The natural energy space associated with
\eqref{eq9.4} is defined by
\begin{equation*}
    H_V=
    \left\{
    u\in H^1(\mathbb{R}^2,\mathbb{C}):
    \int_{\mathbb{R}^2}V(x)|u|^2\,dx<\infty
    \right\},
\end{equation*}
endowed with the norm
\begin{equation*}
    \|u\|_V^2
    =\int_{\mathbb{R}^2}
    \left(|\nabla u|^2+(1+V(x))|u|^2\right)\,dx.
\end{equation*}
For any prescribed $N>0$ and $M\in[-FN,FN]$,
we are concerned with the following constrained
minimization problem
\begin{equation}\label{eq9.5}
    m_F(N,M)
    =\inf\left\{
    E_F(\Phi):
    \Phi\in H_V^n,\,
    \int_{\mathbb{R}^2}|\Phi|^2\,dx=N,\,
    \int_{\mathbb{R}^2}\Phi^\dagger f_z\Phi\,dx=M
    \right\}.
\end{equation}
A ground state of the spin-$F$ Gross--Pitaevskii
system is a global minimizer of
\eqref{eq9.5}.
The associated scalar problem is
\begin{equation}\label{B8}
e_b(N) = \inf_{\substack{W \in H_V\bigcap \mathcal{N}  }} \left\{ \frac{1}{2} \int_{\mathbb{R}^2} (|\nabla W|^2 + V W^2) + \frac{b}{4} \int_{\mathbb{R}^2} W^4 \right\},
\end{equation}
where\begin{align}\label{B9}
		\mathcal{N}=\Big\{W\in H^1(\mathbb{R}^d)\big|\int_{\mathbb{R}^{2}}u^{2}dx=N\Big\}.
	\end{align}
To this end, we associate with the constrained minimization
problem \eqref{eq9.5} the following scalar energy functional:
\begin{equation*}
E_b(W) = \frac{1}{2} \int_{\mathbb{R}^2} \left( |\partial_{x_1} W|^2 + |\partial_{x_2} W|^2 + V(x) W(x)^2 \right) dx + \frac{b}{4} \int_{\mathbb{R}^2} W(x)^4 dx.
\end{equation*}
Thus \(e_b(N) = \inf_{\int W^2 = N} E_b(W)\). In the attractive regime, we write $e(N):=e_{-\gamma}(N)$
for brevity. Whenever the infimum $e(N)$ is attained,
we denote by $W_N$ an arbitrary positive minimizer and by
$\ell_N$ the corresponding Lagrange multiplier, so that
\begin{equation*}
-\Delta W_N + V W_N + b W_N^3 = \ell_N W_N, \ \int_{\mathbb{R}^2} W_N^2 = N.
\end{equation*}
Recently, in \cite{LLWZ22,LLWZ24}, we developed an exhaustive analysis on standing waves with prescribed mass of physical states for spin-1 Bose-Einstein condensate in $\mathbb{R}^{3}$ and we give a complete description on ground states  of spin-1 Bose-Einstein condensates  with Ioffe-Pritchard magnetic field in $\mathbb{R}^{2}$ and $\mathbb{R}^{3}$. In addition, in \cite{LLWZ25}, we gave a complete classification of ground state solutions and show the validity of single-mode approximation (SMA) phenomenon in $\mathbb{R}^{d}$. We also presented the thresholds for the existence and nonexistence of ground state, and analyzed the asymptotic behavior of the ground state at the thresholds. For more results on ground states and excited states of spinor Bose-Einstein condensates, we refer the reader to \cite{LPB,BCZ,HQWang11,CCW11,CCWang12,LinCH,AP,LLWZ22,TCWW} and the reference therein.

	To our best knowledge, mathematical theories about uniqueness, symmetry breaking for ground states of spinor Bose-Einstein condensates and the SMA phenomenon in experimental observations \cite{LPB} and numerical simulations \cite{HQWang11} has never been rigorous mathematical justifications. In this paper, as a continuation of our previous work \cite{LLWZ22,LLWZ25,LLWZ26}, we establish a complete classification
of ground states for two-dimensional spin-$F$
Bose--Einstein condensates with arbitrary integer spin
$F\geq1$, subject to prescribed mass and magnetization. Under two classes of ferromagnetic interaction parameters,
we derive an exact variational reduction of the coupled
Gross--Pitaevskii system, thereby providing a rigorous
justification of the single-mode approximation (SMA).
We further establish existence and uniqueness results,
determine the sharp mass threshold for collapse in the
attractive regime, and derive precise concentration
rates and energy asymptotics near criticality.
In particular, we establish mass-induced rotational
symmetry breaking in ring-shaped traps and characterize
the interplay between spatial concentration and
magnetic saturation.

   Firstly, we give a complete classification results for ground states of \eqref{eq9.4}-\eqref{eq9.5} in $\mathbb{R}^{d}(d=1,2,3)$. To state our main results, let $W$ be a positive solution of \eqref{B8}-\eqref{B9} and define
	\begin{align*}
		&(H1):\ \ \ \tau_1 < 0, \ \kappa_0 > F^2(2F + 1)\tau_1, \ \kappa_J \ge 0 \ (J \in \mathcal{J}_F, \, J \ge 2), \\
		&(H2):\ \ \ \tau_1 < 0, \ \kappa_J > \tau_1(F^2 - t_J) \ (J \in \mathcal{J}_F).
	\end{align*}\medskip
	Our main results in this aspect are the following:
	
	\begin{theorem}\label{t}
Assume (H1) or (H2) hold. Then $m_F(N,M)=e_b(N)$. Moreover, the infimum $m_F(N,M)$
is attained if and only if $e_b(N)$ is attained.
Furthermore, if $|M|<FN$, the set of all real-valued
nonnegative ground states is precisely given by
\begin{equation*}
u_m(x) = \sqrt{\binom{2F}{F+m}} \frac{(FN + M)^{(F+m)/2} (FN - M)^{(F-m)/2}}{(2FN)^F} W_N(x), \ m = -F, \dots, F.
\end{equation*}
Every real-valued nonnegative ground state admits the
above representation. Conversely, for any positive
minimizer $W_N$ of the associated scalar variational
problem, the above representation yields a ground state
of the spinor system. In particular, setting
\[
    \eta=\frac{M}{N},\
    p=\frac{FN+M}{2FN},\
    q=\frac{FN-M}{2FN},\
    c_m=c_m(\eta),
\]
we obtain
\begin{equation*}
u_m = c_m(\eta) W_N, \ c_m(\eta) = \sqrt{\binom{2F}{F+m}} p^{(F+m)/2} q^{(F-m)/2}.
\end{equation*}
\begin{equation*}
\begin{gathered}
\int_{\mathbb{R}^2} u_m^2dx = N \binom{2F}{F+m} p^{F+m} q^{F-m}, \ u_{m-1}/u_m = \sqrt{(F + m)/(F - m + 1)} \sqrt{q/p}.
\end{gathered}
\end{equation*}
\end{theorem}
	\begin{remark}
For $|M|<FN$, every complex-valued ground state
admits the representation
\begin{equation*}
    \varphi_m(x)
    =e^{i(\theta-m\alpha)}c_m W_N(x),
    \ -F\leq m\leq F,
\end{equation*}
for some $\theta,\alpha\in\mathbb{R}$. In particular,
every real-valued ground state is necessarily of the form
\begin{equation*}
    \varphi_m(x)=\sigma\varepsilon^m c_m W_N(x),
    \ -F\leq m\leq F,
\end{equation*}
for some $\sigma,\varepsilon\in\{-1,1\}$.
Thus, the signs of the individual components are
completely determined by two discrete parameters and
cannot be prescribed independently.
\end{remark}
	
	The proof of Theorem~\ref{t} relies on an exact variational
reduction and the rigidity of the associated equality cases.
Under either {\rm (H1)} or {\rm (H2)}, the sharp interaction
estimate and the diamagnetic inequality yield
$
q(\Phi)\geq b|\Phi|^4,
\
|\nabla|\Phi||^2\leq|\nabla\Phi|^2,
$
and hence
$
E_F(\Phi)\geq E_b(|\Phi|)\geq e_b(N).
$
The reverse inequality follows by testing with
$\Phi=c(M/N)u$, yielding
$
m_F(N,M)=e_b(N).
$
For any minimizer $\Phi$, the positivity of
$\rho=|\Phi|$ and the decomposition $\Phi=\rho\zeta$
give
\[
0=E_F(\Phi)-E_b(\rho)
=\frac12\int_{\mathbb R^2}\rho^2|\nabla\zeta|^2
+\frac14\int_{\mathbb R^2}\rho^4(q(\zeta)-b).
\]
The nonnegativity of both terms implies
$
\nabla\zeta=0,
\ q(\zeta)=b
\ \text{a.e. in }\mathbb R^2.
$
Thus every ground state admits a factorization into a
positive scalar minimizer and a spatially constant
spin-coherent vector, which yields the complete
classification.
\begin{equation*}
\begin{aligned}
    E_F(\Phi)-E_b(\rho)=\frac{1}{2}\int_{\mathbb{R}^2}
    \rho^2|\nabla\zeta|^2\,dx+\frac{1}{4}\int_{\mathbb{R}^2}
    \rho^4\left(q(\zeta)-b\right)\,dx.
\end{aligned}
\end{equation*}
Since both terms on the right-hand side are
nonnegative, the minimality of $\Phi$ implies that
\begin{equation*}
    \nabla\zeta=0,\ q(\zeta)=b
    \quad\mbox{a.e. in }\mathbb{R}^2.
\end{equation*}
Consequently, every ground state admits the factorization
\[
\Phi(x)=W_N(x)\zeta_0,
\
W_N>0,\
\|W_N\|_2^2=N,\
E_b(W_N)=e_b(N),
\]
where $\zeta_0\in\mathbb C^{2F+1}$ is a constant
spin-coherent vector satisfying
\[
|\zeta_0|=1,\
|\mathbf S(\zeta_0)|=F,\
\zeta_0^\dagger f_z\zeta_0=\frac{M}{N}.
\]The prescribed magnetization,
combined with the characterization of the equality
cases in the sharp algebraic inequality, completely
determines the component amplitudes and the admissible
relative phases. This variational reduction enables us to establish
the equivalence of the two constrained minimization
problems with respect to attainment and to derive
a complete classification of ground states for
arbitrary integer spin $F$. In particular, the
single-mode structure follows directly from the
variational characterization of ground states,
without imposing any a priori proportionality
assumption on their components.
	
Recall the following nonlinear equation in $\mathbb{R}^2$:
	\begin{equation}\label{eq2.e}
		-\Delta u+u=u^3,\ u\in H^1(\mathbb{R}^2),
	\end{equation}
	from \cite{MKK}, there exists a unique positive solution $Q(x)$ for \eqref{eq2.e}. By the related Pohozaev identity, we get
	\begin{equation}\label{eq2.1a}
		a^*:=\int_{\mathbb{R}^2}|Q|^2dx=\int_{\mathbb{R}^2}|\nabla Q|^2dx=\frac{1}{2}\int_{\mathbb{R}^2}|Q|^4dx.
	\end{equation}
	Moreover, we obtain from \cite{GNN} that $Q(x)$ satisfies
	\begin{equation*}
		Q(x),~|\nabla Q(x)|=O\big(|x|^{-\frac{1}{2}}e^{-|x|}\big),\ \text{as~}|x|\to\infty.
	\end{equation*}
	In the following, we always denote
	\begin{equation}\label{eq2.2}
N_* = \frac{a_*}{\gamma} = - \frac{a_*}{\tau_0 + F^2 \tau_1}.
	\end{equation}
	which is the critical number of atoms.
\begin{theorem}\label{T3}
Assume that either (H1) or (H2) holds and that
$b=-\gamma<0$. Suppose further that
$V\in C(\mathbb{R}^2,[0,\infty))$ satisfies
\begin{equation*}
    \lim_{|x|\to\infty}V(x)=+\infty,
   \
    \min_{x\in\mathbb{R}^2}V(x)=0.
\end{equation*}
Then, for any $M\in[-FN,FN]$, the constrained
minimization problem \eqref{eq9.5} admits a minimizer
if and only if $0<N<N_*$. More precisely, the
following assertions hold:
\begin{itemize}
    \item[(i)] If $0<N<N_*$, then $m_F(N,M)$ is
    attained.

    \item[(ii)] If $N=N_*$, then $m_F(N,M)=0$,
    but the infimum is not attained.

    \item[(iii)] If $N>N_*$, then
    $m_F(N,M)=-\infty$.
\end{itemize}
Moreover, the nonattainment of the infimum at the
critical mass $N=N_*$ holds without any restriction
on the Lebesgue measure of the zero set
$\{x\in\mathbb{R}^2:V(x)=0\}$.

If more generally,
$\min_{x\in\mathbb{R}^2}V(x)=v_0>0$, then
$
    m_F(N_*,M)=\frac{N_*v_0}{2},
$
and all the remaining conclusions continue to hold.
\end{theorem}
\begin{remark}
The sharp mass threshold in Theorem~\ref{T3} is a
consequence of the $L^2$-critical scaling of the cubic
nonlinearity in dimension two. By Theorem~\ref{t}, we have
\[
m_F(N,M)=e_{-\gamma}(N),
\
N_*=\frac{a_*}{\gamma},
\ |M|\leq FN.
\]
For every $u\in H_V$ satisfying $\|u\|_2^2=N$, the sharp
Gagliardo--Nirenberg inequality yields
\[
\begin{aligned}
E_{-\gamma}(u)
&=\frac12\|\nabla u\|_2^2
+\frac12\int_{\mathbb R^2}V|u|^2
-\frac{\gamma}{4}\|u\|_4^4\\
&\geq\frac12
\left(1-\frac{\gamma N}{a_*}\right)
\|\nabla u\|_2^2
+\frac12\int_{\mathbb R^2}V|u|^2\\
&=\frac12\left(1-\frac{N}{N_*}\right)
\|\nabla u\|_2^2
+\frac12\int_{\mathbb R^2}V|u|^2.
\end{aligned}
\]
For $0<N<N_*$, the coercivity of $E_{-\gamma}$ on
the mass constraint, together with the compact embedding
\[
H_V\hookrightarrow\hookrightarrow L^p(\mathbb R^2),
\ 2\leq p<\infty,
\]
ensures the attainment of $e_{-\gamma}(N)$ by the
direct method of the calculus of variations.

At the critical mass $N=N_*$, coercivity is lost.
Let $x_0\in\mathbb R^2$ satisfy
$
V(x_0)=\min_{x\in\mathbb R^2}V(x)=0.
$
A suitably truncated and normalized family of
concentrating optimizers satisfies
\[
\begin{gathered}
\|u_\varepsilon\|_2^2=N,
\
|u_\varepsilon|^2\rightharpoonup N\delta_{x_0}
\ \text{in }\mathcal M(\mathbb R^2),\ \|\nabla u_\varepsilon\|_2^2
=\frac{N}{\varepsilon^2}+o(1),\
\|u_\varepsilon\|_4^4
=\frac{2N^2}{a_*\varepsilon^2}+o(1),\
\int_{\mathbb R^2}V|u_\varepsilon|^2=o(1).
\end{gathered}
\]
Consequently,
$
E_{-\gamma}(u_\varepsilon)
=\frac{N}{2\varepsilon^2}
\left(1-\frac{N}{N_*}\right)+o(1),
$
which implies that
\[
e_{-\gamma}(N_*)=0,
\
e_{-\gamma}(N)=-\infty
\ \text{for }N>N_*.
\]
If $e_{-\gamma}(N_*)$ were attained by some
$u_*\in H_V$, then
\[
\begin{gathered}
\|u_*\|_2^2=N_*,
\
\|u_*\|_4^4
=\frac{2}{a_*}
\|\nabla u_*\|_2^2\|u_*\|_2^2,\ \int_{\mathbb R^2}V|u_*|^2=0.
\end{gathered}
\]
The characterization of the optimizers of the sharp
Gagliardo--Nirenberg inequality yields
\[
|u_*(x)|=AQ\big(t(x-y_0)\big)>0,
\
A,t>0,\ y_0\in\mathbb R^2.
\]
Hence
$
V|u_*|^2=0\ \text{a.e. in }\mathbb R^2,
$ which implies that $V\equiv0,$
contradicting the coercivity of $V$.
Thus critical nonattainment requires no additional
restriction on the Lebesgue measure of $V^{-1}(0)$.
In particular, for every $|M|\leq FN$, we have
\[
m_F(N,M)=
\begin{cases}
e_{-\gamma}(N)>0,
&0<N<N_*,\\[3pt]
0,
&N=N_*,\\[3pt]
-\infty,
&N>N_*,
\end{cases}
\]
and
$
m_F(N,M)
$ is attained, which implies that $0<N<N_*.$
The critical mass $N_*$ is therefore independent of
the prescribed longitudinal magnetization.
\end{remark}

We next consider the nonnegative effective interaction
regime $b\geq0$. In this case,
\[
E_b(u)
\geq\frac12\|\nabla u\|_2^2
+\frac12\int_{\mathbb R^2}V|u|^2,
\ u\in H_V.
\]
For $b>0$, uniqueness follows from the strict convexity
of the scalar energy in the density variable $\rho=|u|^2$,
\[
E_b(\sqrt{\rho})
=\frac12\int_{\mathbb R^2}|\nabla\sqrt{\rho}|^2
+\frac12\int_{\mathbb R^2}V\rho
+\frac b4\int_{\mathbb R^2}\rho^2.
\]
We next consider the case $b\geq0$.
By Theorem~\ref{t}, we have
\[
m_F(N,M)=e_b(N),
\ N>0,\ |M|\leq FN.
\]
Since
\[
E_b(u)\geq\frac12\int_{\mathbb R^2}
\big(|\nabla u|^2+V(x)|u|^2\big)\,dx,
\ \|u\|_2^2=N,
\]
coercivity and compactness yield the existence of
minimizers for every $N>0$.
Uniqueness follows from the strict convexity of
\[
\rho\longmapsto E_b(\sqrt{\rho})
\ \text{on}\
\left\{\rho\geq0:
\sqrt{\rho}\in H_V,\
\int_{\mathbb R^2}\rho\,dx=N\right\}
\]
for $b>0$, and the simplicity of the principal
eigenvalue of $H=-\Delta+V$ for $b=0$.
We thus obtain the following result.

\begin{theorem}\label{T4}
Assume that either \textup{(H1)} or \textup{(H2)} holds
and $b\geq0$. Then, for every $N>0$ and $|M|\leq FN$, we have
\[
m_F(N,M)=e_b(N)>-\infty,
\]
and both infima are attained. Moreover, there exists
a unique $W_N\in H_V$ satisfying
\[
W_N>0,\ \|W_N\|_2^2=N,\
E_b(W_N)=e_b(N).
\]
Consequently, the unique nonnegative ground state of
\eqref{eq9.5} is given by
$
\Phi_{N,M}=c(M/N)W_N.
$
Furthermore, all complex-valued ground states are
precisely of the form
\[
\varphi_m(x)
=e^{i\theta-im\alpha}c_m(M/N)W_N(x),
\  m=-F,\ldots,F,
\]
where $\theta,\alpha\in\mathbb R$.
\end{theorem}
\begin{remark}
By Theorem~\ref{t}, the proof of Theorem~\ref{T4}
reduces to the existence and uniqueness of positive
minimizers of the scalar variational problem.
Existence follows from the direct method.
For $b>0$, the key ingredient is the strict convexity
of the energy in the density variable. Indeed, setting
\[
W_t=\big((1-t)W_1^2+tW_2^2\big)^{1/2},
\ t\in(0,1),
\]
we have
\[
\begin{aligned}
\|W_t\|_2^2&=N,\
E_b(W_t)\leq(1-t)E_b(W_1)+tE_b(W_2)-\frac b4t(1-t)\|W_1^2-W_2^2\|_2^2.
\end{aligned}
\]
Consequently,
\[
E_b(W_1)=E_b(W_2)=e_b(N)
\ \Longrightarrow\ W_1=W_2.
\]
For $b=0$, uniqueness follows from the simplicity
of the principal eigenvalue of $-\Delta+V$.
\end{remark}
We next consider the attractive regime $b=-\gamma<0$,
where the convexity argument underlying
Theorem~\ref{T4} is no longer applicable.
Setting $u_N=N^{-1/2}W_N$ and $H=-\Delta+V$,
the scalar Euler--Lagrange equation reduces to
\[
Hu_N-\gamma Nu_N^3=\ell_Nu_N,\
u_N>0,\ \|u_N\|_2=1.
\]
As $N\downarrow0$, we have
\[
u_N\longrightarrow\psi_0
\ \text{strongly in }H_V,\
\ell_N\longrightarrow\ell_0,
\]
where
\[
\ell_0=\inf\sigma(H),\
H\psi_0=\ell_0\psi_0,\
\psi_0>0,\ \|\psi_0\|_2=1.
\]
The simplicity of $\ell_0$ and the implicit function
theorem yield uniqueness in the small-mass regime.
For fixed $\eta=M/N\in[-F,F]$, we further derive
precise asymptotic expansions of $\Phi_N$, $\ell_N$
and $e_{-\gamma}(N)$ as $N\downarrow0$.
\begin{theorem}\label{T5}
Assume that either \textup{(H1)} or \textup{(H2)} holds
and $b=-\gamma<0$. Let
\[
H=-\Delta+V,\
\ell_0=\inf\sigma(H),\
I_4:=\int_{\mathbb R^2}\psi_0^4\,dx,
\]
where $\psi_0$ satisfies
\[
H\psi_0=\ell_0\psi_0,\
\psi_0>0,\ \|\psi_0\|_2=1.
\]
Then there exists $N_0\in(0,N_*)$ such that,
for every $N\in(0,N_0)$, the constrained minimization
problem \eqref{B8} admits a unique positive minimizer
$W_N\in H_V$ satisfying
\[
E_{-\gamma}(W_N)=e_{-\gamma}(N),\
\|W_N\|_2^2=N.
\]
Let $\ell_N\in\mathbb R$ be the associated Lagrange
multiplier, i.e.,
\[
HW_N-\gamma W_N^3=\ell_NW_N
\ \text{in }H_V^*.
\]
\begin{equation*}
    -\Delta W_N+V(x)W_N-\gamma W_N^3
    =\ell_N W_N,
    \ \mbox{in }\mathbb{R}^2,
\end{equation*}
we have the following asymptotic expansions as
$N\downarrow0$:
\begin{align*}
    &W_N
    =N^{\frac12}\psi_0
    +N^{\frac32}\chi
    +O_{H_V}(N^{\frac52}),\
    \ell_N
    =\ell_0-\gamma I_4N+O(N^2),\\
    & e_{-\gamma}(N)
    =\frac{\ell_0}{2}N
    -\frac{\gamma I_4}{4}N^2
    -\frac12\langle\chi,(H-\ell_0)\chi\rangle N^3
    +O(N^4),
\end{align*}
where $\chi\in H_V$ is uniquely determined by
\begin{equation*}
    \begin{cases}
        (H-\ell_0)\chi
        =\gamma(\psi_0^3-I_4\psi_0),
        &\mbox{in }\mathbb{R}^2,\\[4pt]
        \displaystyle
        \int_{\mathbb{R}^2}\chi\psi_0\,dx=0.
    \end{cases}
\end{equation*}
Furthermore, for any fixed $\eta\in[-F,F]$ and
$M_N=\eta N$, the constrained minimization problem
\eqref{eq9.5} admits a unique nonnegative ground state
$\Phi_N$, which is given by
$
    \Phi_N=c(\eta)W_N,
$
where $c(\eta)$ is the normalized spin-coherent vector
defined in Theorem~\ref{t}. In particular,
\begin{equation*}
    \left\|
    \Phi_N-\sqrt{N}\,c(\eta)\psi_0
    \right\|_{H_V^{2F+1}}
    =O(N^{\frac32})
    \ \mbox{as }N\downarrow0.
\end{equation*}
\end{theorem}
\begin{remark}
The small-mass threshold $N_0$ in Theorem~\ref{T5}
can be chosen uniformly in $\eta\in[-F,F]$, owing to
the variational reduction
\[
m_F(N,\eta N)=e_{-\gamma}(N),
\
\Phi_{N,\eta}=c(\eta)W_N,
\
|c(\eta)|=1.
\]
In particular, for every $0<N<N_0$, we have
\[
\begin{aligned}
\sup_{\eta\in[-F,F]}
\left\|
\Phi_{N,\eta}-\sqrt N\,c(\eta)\psi_0
\right\|_{H_V^{2F+1}}&=
\sup_{\eta\in[-F,F]}|c(\eta)|
\left\|W_N-\sqrt N\,\psi_0\right\|_{H_V}\\
&=
\left\|W_N-\sqrt N\,\psi_0\right\|_{H_V}
=O(N^{3/2})
\ \text{as }N\downarrow0.
\end{aligned}
\]
More precisely, the asymptotic expansion of $W_N$ yields
\[
\sup_{\eta\in[-F,F]}
\left\|
\frac{\Phi_{N,\eta}}{\sqrt N}
-c(\eta)(\psi_0+N\chi)
\right\|_{H_V^{2F+1}}
=O(N^2).
\]
In view of $|c(\eta)|=1$ and Theorem~\ref{T5}, we have
\[
\begin{aligned}
\sup_{\eta\in[-F,F]}
\left\|
\frac{\Phi_{N,\eta}}{\sqrt N}-c(\eta)\psi_0
\right\|_{H_V^{2F+1}}
&=\left\|\frac{W_N}{\sqrt N}-\psi_0\right\|_{H_V}=O(N)\longrightarrow0
\ \text{as }N\downarrow0.
\end{aligned}
\]
In particular, the spatial profile is independent of
$\eta$, with the magnetization dependence entirely
determined by $c(\eta)$.
The uniqueness assertion of Theorem~\ref{T5} is local
in $N$ and does not extend to the entire subcritical
interval $(0,N_*)$ by the implicit function theorem alone.
\end{remark}

We next investigate the saturation regime
$
N>0\ \text{fixed},
\
|M|\uparrow FN,
\
\eta=\frac{M}{N}\to\pm F.
$
Let $W_N>0$ satisfy
$
\|W_N\|_2^2=N,
\ E_b(W_N)=e_b(N).
$
By Theorem~\ref{t}, we have
\[
\Phi_{N,M}=c(\eta)W_N,
\
\|\varphi_{m,N,M}\|_2^2=Nc_m^2(\eta),
\]
where
$
c_m^2(\eta)
=\binom{2F}{F+m}
\left(\frac{F+\eta}{2F}\right)^{F+m}
\left(\frac{F-\eta}{2F}\right)^{F-m}.
$
The following theorem establishes the strong convergence
to the fully polarized states $W_Ne_{\pm F}$ and the
sharp componentwise asymptotics as $\eta\to\pm F$.
\begin{theorem}\label{T6}
Assume (H1) or (H2). Let $N>0$ and $W_N\in H_V$ satisfy
\[
W_N>0,\
\|W_N\|_2^2=N,\
E_b(W_N)=e_b(N).
\]
For each $M\in[-FN,FN]$, let
$
\Phi_M
=(\varphi_F,\ldots,\varphi_{-F})^T
=c(M/N)W_N
$
be the corresponding nonnegative ground state
of \eqref{eq9.5} given by Theorem~\ref{t}. Set
$
    d:=\frac{FN-M}{2FN}.
$
Then, for each $k=0,1,\ldots,2F$, we have
\begin{align*}
    c_{F-k}
    &=\sqrt{\binom{2F}{k}}
    (1-d)^{F-\frac{k}{2}}d^{\frac{k}{2}},\
    \|\varphi_{F-k}\|_2^2=N\binom{2F}{k}(1-d)^{2F-k}d^k.
\end{align*}
Moreover, as $M\uparrow FN$,  the dominant component satisfies
$
    \varphi_F
    =\left(1-Fd+O(d^2)\right)W_N,
$
whereas, for each $k=1,\ldots,2F$, the remaining
components admit the asymptotic expansions
\begin{equation*}
    \varphi_{F-k}
    =\sqrt{\binom{2F}{k}}\,d^{\frac{k}{2}}
    \left[1-\left(F-\frac{k}{2}\right)d
    +O(d^2)\right]W_N.
\end{equation*}
In particular, for $X=H_V$ or
$X=L^q(\mathbb{R}^2)$ with $2\leq q<\infty$, then
\begin{equation*}
    \lim_{d\downarrow0}
    \frac{\|\varphi_{F-k}\|_X}{d^{\frac{k}{2}}}
    =\sqrt{\binom{2F}{k}}\,\|W_N\|_X,
    \ k=1,\ldots,2F.
\end{equation*}
Consequently,
\begin{equation*}
    \Phi_M\longrightarrow(W_N,0,\ldots,0)^T
    \ \mbox{strongly in }H_V^{2F+1}
    \ \mbox{as }M\uparrow FN.
\end{equation*}
The corresponding asymptotics as $M\downarrow-FN$
follow by the substitutions
\[
m\mapsto -m,\
d\mapsto\frac{FN+M}{2FN}.
\]
For complex-valued ground states, the same expansions
hold with $\varphi_m$ replaced by $|\varphi_m|$,
in view of Theorem~\ref{t}.
\end{theorem}
\begin{remark}
By Theorem~\ref{T6}, the asymptotic behavior of the
component masses is independent of the choice of $W_N$.
Indeed, setting
$
d:=\frac{FN-M}{2FN}\downarrow0
\ \text{as }M\uparrow FN,
$
we obtain
\[
\|\varphi_{F-k}\|_2^2
=N\binom{2F}{k}(1-d)^{2F-k}d^k
=N\binom{2F}{k}d^k[1+O(d)],
\ k=1,\ldots,2F.
\]
\begin{equation*}
    \int_{\mathbb{R}^2}|\varphi_{F-k}|^2\,dx
    =N\binom{2F}{k}d^k\left(1+O(d)\right),
    \ k=1,\ldots,2F.
\end{equation*}
In particular,
\begin{equation*}
    \lim_{M\uparrow FN}
    \frac{\displaystyle
    \int_{\mathbb{R}^2}|\varphi_{F-1}|^2\,dx}
    {FN-M}=1,
    \
    \sum_{k=2}^{2F}
    \int_{\mathbb{R}^2}|\varphi_{F-k}|^2\,dx
    =O(Nd^2).
\end{equation*}
In view of the identity
$
    FN-M
    =\sum_{k=1}^{2F}k
    \int_{\mathbb{R}^2}|\varphi_{F-k}|^2\,dx,
$
Consequently, as $d\downarrow0$, we have
\[
FN-M
=\sum_{k=1}^{2F}k\|\varphi_{F-k}\|_2^2
=\|\varphi_{F-1}\|_2^2+O(Nd^2),
\]
and hence
\[
\frac{\|\varphi_{F-1}\|_2^2}{FN-M}\longrightarrow1,
\
\sum_{k=2}^{2F}k\|\varphi_{F-k}\|_2^2=O(Nd^2).
\]
In particular, the leading-order magnetization deficit
is concentrated in the $(F-1)$-th component, with
\[
\|\varphi_{F-k}\|_2^2\asymp d^k,\
c_{F-k}\asymp d^{k/2},
\ k=1,\ldots,2F.
\]

Analogous conclusions hold as $M\downarrow-FN$ by
the symmetry under the transformation
$(m,M)\mapsto(-m,-M)$.
\end{remark}
We next consider the critical mass limit
\[
b=-\gamma<0,\
N\uparrow N_*,\
\eta_N:=\frac{M_N}{N}\longrightarrow\eta_*\in[-F,F].
\]
By Theorem~\ref{t}, we have
$
\Phi_N=c(\eta_N)W_N,\
m_F(N,M_N)=e_{-\gamma}(N).
$
Thus the concentration analysis reduces to the scalar
constrained minimization problem \eqref{B8}.
We establish the precise blow-up rates, limiting
profiles and leading-order energy asymptotics,
with particular emphasis on the geometry of
the minimum set of $V$.

We consider the trapping potentials
\[
V(x)=|x|^p,\ p>0,
\ \text{and}\
V(x)=(|x|-A)^2,\  A>0.
\]
The limiting regimes
$
N\uparrow N_*,
\
\frac{M_N}{N}\longrightarrow\pm F
$
are also included, allowing for simultaneous spatial
concentration and magnetic saturation. More precisely,
we have the following result.
\begin{theorem}\label{T7}
Assume (H1) or (H2), and let $b=-\gamma<0$.
For
$
0<N<N_*,\ |M_N|\leq FN,
$
let
\[
\Phi_N=(\varphi_{F,N},\ldots,\varphi_{-F,N})^T
\in\mathcal A_{N,M_N},\
\Phi_N\geq0,
\]
be an arbitrary minimizer of \eqref{eq9.5}, i.e.,
\[
E_F(\Phi_N)
=m_F(N,M_N)
=e_{-\gamma}(N).
\] Suppose that, as $N\uparrow N_*$,
\[
\eta_N:=\frac{M_N}{N}\longrightarrow\eta_*\in[-F,F],
\
\delta_N:=1-\frac{N}{N_*}\downarrow0.
\]
Let $W_N$ be the associated positive scalar minimizer
satisfying
\[
-\Delta W_N+VW_N-\gamma W_N^3=\ell_NW_N,
\
\|W_N\|_2^2=N.
\]
Throughout, we take
\[
(\lambda_N,\mu_N)=(-\ell_N,0),
\ |M_N|\leq FN,
\]
including the saturated cases $M_N=\pm FN$.

\medskip
\noindent
{\rm (i)}
Suppose that $V(x)=|x|^p$ for some $p>0$. Define
\begin{equation*}
    C_p:=\frac{1}{a_*}
    \int_{\mathbb{R}^2}|x|^pQ^2(x)\,dx,
    \
    \varepsilon_N:=
    \left(\frac{2\delta_N}{pC_p}\right)^{\frac{1}{p+2}}.
\end{equation*}
Then every nonnegative scalar minimizer is radially
symmetric and nonincreasing with respect to $|x|$.
Moreover, for each $m=-F,\ldots,F$, we have
\begin{equation*}
    \varepsilon_N
    \varphi_{m,N}(\varepsilon_N x)
    \longrightarrow
    c_m(\eta_*)\sqrt{\frac{N_*}{a_*}}Q(x)
    \ \mbox{as }N\uparrow N_*,
\end{equation*}
strongly in $H^1(\mathbb{R}^2)$ and in
$C_{\rm loc}^1(\mathbb{R}^2)$.

Furthermore, the ground-state energy admits the
following sharp asymptotic expansion
\begin{equation*}
    m_F(N,M_N)
    =\frac{N_*(p+2)}{4}
    C_p^{\frac{2}{p+2}}
    \left(\frac{2\delta_N}{p}\right)^{\frac{p}{p+2}}
    \left(1+o(1)\right)
    \ \mbox{as }N\uparrow N_*,
\end{equation*}
and the kinetic energy and the associated Lagrange
multiplier satisfy
\begin{equation*}
    \lim_{N\uparrow N_*}
    \varepsilon_N^2
    \int_{\mathbb{R}^2}|\nabla\Phi_N|^2\,dx
    =N_*,
    \
    \lim_{N\uparrow N_*}
    \varepsilon_N^2\lambda_N=1.
\end{equation*}
In particular, if $|\eta_*|<F$, then
\begin{equation*}
    \lim_{N\uparrow N_*}
    \varepsilon_N
    \|\varphi_{m,N}\|_{L^\infty(\mathbb{R}^2)}
    =c_m(\eta_*)\sqrt{\frac{N_*}{a_*}}Q(0),
    \ -F\leq m\leq F.
\end{equation*}

\medskip
\noindent
{\rm (ii) }
Suppose that $V(x)=(|x|-A)^2$ for some $A>0$.
Set
\begin{equation*}
    C_r:=\frac{1}{a_*}
    \int_{\mathbb{R}^2}(e\cdot x)^2Q^2(x)\,dx
    =\frac{1}{2a_*}
    \int_{\mathbb{R}^2}|x|^2Q^2(x)\,dx,
   \
    \varepsilon_N:=
    \left(\frac{\delta_N}{C_r}\right)^{\frac14},
\end{equation*}
where $e\in\mathbb{S}^1$ is arbitrary.
Let $z_N$ be any global maximum point of the
corresponding positive scalar minimizer $W_N$.
Then
$
    |z_N|\longrightarrow A,
    \
    \frac{|z_N|-A}{\varepsilon_N}
    \longrightarrow0
    \ \mbox{as }N\uparrow N_*.
$
Moreover, for each $m=-F,\ldots,F$, we have
\begin{equation*}
    \varepsilon_N
    \varphi_{m,N}(z_N+\varepsilon_N x)
    \longrightarrow
    c_m(\eta_*)\sqrt{\frac{N_*}{a_*}}Q(x)
    \ \mbox{as }N\uparrow N_*,
\end{equation*}
strongly in $H^1(\mathbb{R}^2)$ and in
$C_{\rm loc}^1(\mathbb{R}^2)$.
In particular, up to a subsequence, there exists
$x_0\in\mathbb{R}^2$ with $|x_0|=A$ such that
$
    z_N\longrightarrow x_0
    \ \mbox{as }N\uparrow N_*.
$

Furthermore, the ground-state energy satisfies
\begin{equation*}
    m_F(N,M_N)
    =N_*\sqrt{C_r}\,\delta_N^{\frac12}
    \left(1+o(1)\right)
    \ \mbox{as }N\uparrow N_*,
\end{equation*}
and the following asymptotic estimates hold:
\begin{align*}
    \lim_{N\uparrow N_*}
    \varepsilon_N^2
    \int_{\mathbb{R}^2}|\nabla\Phi_N|^2\,dx
    =N_*,\ \lim_{N\uparrow N_*}
    \frac{1}{\varepsilon_N^2}
    \int_{\mathbb{R}^2}V(x)|\Phi_N|^2\,dx
    =N_*C_r,\ \lim_{N\uparrow N_*}
    \varepsilon_N^2\lambda_N&=1.
\end{align*}
In both cases, all nontrivial components of $\Phi_N$
possess precisely the same set of global maximum
points. More precisely, for every $m$ such that
$c_m(\eta_N)>0$, we have
\begin{equation*}
    \operatorname*{arg\,max}_{x\in\mathbb{R}^2}
    \varphi_{m,N}(x)
    =
    \operatorname*{arg\,max}_{x\in\mathbb{R}^2}
    W_N(x).
\end{equation*}
Moreover,
\begin{equation*}
    \|\varphi_{m,N}\|_{L^\infty(\mathbb{R}^2)}
    =\frac{c_m(\eta_N)}{\varepsilon_N}
    \sqrt{\frac{N_*}{a_*}}Q(0)
    \left(1+o(1)\right)
   \ \mbox{as }N\uparrow N_*.
\end{equation*}
In particular, if $|\eta_*|<F$, then for every
$m\in\mathcal M_F$, then
\[
\lim_{N\uparrow N_*}
\varepsilon_N\|\varphi_{m,N}\|_\infty
=c_m(\eta_*)\sqrt{\frac{N_*}{a_*}}\,Q(0)>0.
\]
Consequently,
$
\|\varphi_{m,N}\|_\infty
\sim c_m(\eta_*)\sqrt{\frac{N_*}{a_*}}\,
Q(0)\varepsilon_N^{-1}.
$
If $\eta_*=\sigma F$, $\sigma\in\{-1,1\}$, setting
$
d_N:=\frac{F-\sigma\eta_N}{2F}\longrightarrow0,
$
Theorem~\ref{T6} yields, for $k=0,\ldots,2F$, then
\[
\begin{aligned}
\|\varphi_{\sigma(F-k),N}\|_\infty
&=\sqrt{\binom{2F}{k}}
\sqrt{\frac{N_*}{a_*}}\,Q(0) \times\varepsilon_N^{-1}d_N^{k/2}
\big(1+o(1)\big).
\end{aligned}
\]
Thus the componentwise asymptotics are governed by the
relative rates of spatial concentration and magnetization
saturation.
\end{theorem}
\begin{remark}
Theorem~\ref{T7} quantifies the loss of compactness of
constrained minimizers as $N\uparrow N_*$. In particular,
$
\|\nabla\Phi_N\|_2^2\sim\frac{N_*}{\varepsilon_N^2}
\longrightarrow+\infty,
\
\lambda_N\varepsilon_N^2\longrightarrow1,
$
whereas, after a suitable translation and rescaling,
\[
\varepsilon_N\Phi_N(x_N+\varepsilon_N x)
\longrightarrow
\sqrt{\frac{N_*}{a_*}}\,c(\eta_*)Q(x)
\]
strongly in $H^1(\mathbb R^2;\mathbb R^{2F+1})$
and in $C_{\mathrm{loc}}^1(\mathbb R^2;\mathbb R^{2F+1})$.
Moreover,
\[
\|\varphi_{m,N}\|_\infty
=c_m(\eta_N)\sqrt{\frac{N_*}{a_*}}\,
Q(0)\varepsilon_N^{-1}(1+o(1)).
\]
In the simultaneous limit
$
N\uparrow N_*,\ |\eta_N|\longrightarrow F,
$
the componentwise blow-up behavior is governed by
\[
\frac{c_m(\eta_N)}{\varepsilon_N},
\ -F\leq m\leq F.
\]
The proof relies on a refined blow-up analysis
and matching energy estimates. By Theorem~\ref{t}, we have
\[
\Phi_N=c(\eta_N)W_N,\
m_F(N,M_N)=e_{-\gamma}(N),
\]
and hence
\[
\|\varphi_{m,N}\|_\infty
=c_m(\eta_N)\|W_N\|_\infty,\
\|\nabla\varphi_{m,N}\|_2^2
=c_m(\eta_N)^2\|\nabla W_N\|_2^2.
\]
$
m_F(N,M_N)=e_{-\gamma}(N),
\
\Phi_N=c(\eta_N)W_N.
$
Setting
$
\delta_N=1-\frac{N}{N_*},
\
r_N=\frac{\sqrt N}{\|\nabla W_N\|_2},
$
the sharp Gagliardo--Nirenberg inequality yields
\[
e_{-\gamma}(N)
\geq\frac{N\delta_N}{2r_N^2}
+\frac12\int_{\mathbb R^2}V(x)W_N^2(x)\,dx.
\]
By concentration-compactness and the characterization
of the sharp Gagliardo--Nirenberg optimizers, there
exists a sequence $\{x_N\}\subset\mathbb R^2$ such that
\[
r_NW_N(x_N+r_Nx)
\longrightarrow\sqrt{\frac{N_*}{a_*}}Q(x)
\ \text{strongly in }H^1(\mathbb R^2),
\]
with
$
r_N\longrightarrow0,
\
\operatorname{dist}(x_N,V^{-1}(0))\longrightarrow0.
$
The optimal concentration scale is determined by the
asymptotic minimization of
$
\mathcal F_N(r)
:=\frac{N_*}{2}
\left(\frac{\delta_N}{r^2}+Cr^s\right),
\ r>0,
$
where
\[
(s,C)=
\begin{cases}
(p,C_p),&V(x)=|x|^p,\\
(2,C_r),&V(x)=(|x|-A)^2.
\end{cases}
\]
More precisely,
\[
\begin{gathered}
\varepsilon_N
=\left(\frac{2\delta_N}{sC}\right)^{1/(s+2)},
\
\frac{r_N}{\varepsilon_N}\longrightarrow1,\\
m_F(N,M_N)
=(1+o(1))\inf_{r>0}\mathcal F_N(r)=\frac{N_*(s+2)}{4}
C^{2/(s+2)}
\left(\frac{2\delta_N}{s}\right)^{s/(s+2)}
(1+o(1)).
\end{gathered}
\]
For the ring-shaped potential, the nonisolated minimum set
$
V^{-1}(0)=\{x\in\mathbb R^2:|x|=A\}
$
requires a refined analysis of the rescaled potential
energy. Along any subsequence satisfying
\[
\frac{x_N}{|x_N|}\longrightarrow e\in\mathbb S^1,
\
\frac{|x_N|-A}{r_N}\longrightarrow\beta\in\mathbb R,
\]
one has
\[
\frac{V(x_N+r_Nx)}{r_N^2}
\longrightarrow(\beta+e\cdot x)^2
\ \text{locally uniformly in }\mathbb R^2.
\]
By the radial symmetry of $Q$, then
\[
\begin{aligned}
\frac1{a_*}\int_{\mathbb R^2}
(\beta+e\cdot x)^2Q^2(x)\,dx
&=\beta^2+
\frac1{a_*}\int_{\mathbb R^2}
(e\cdot x)^2Q^2(x)\,dx=\beta^2+C_r\geq C_r,
\end{aligned}
\]
with equality if and only if $\beta=0$.
The asymptotic optimality of the energy estimates
therefore implies
\[
\frac{\operatorname{dist}(x_N,V^{-1}(0))}
{\varepsilon_N}
=\frac{\big||x_N|-A\big|}{\varepsilon_N}
\longrightarrow0.
\]
\end{remark}
For the ring-shaped potential
\[
V(x)=(|x|-A)^2,\
V^{-1}(0)=\{x\in\mathbb R^2:|x|=A\},\ A>0,
\]
uniqueness and rotational invariance imply
\[
\Phi_N(Rx)=\Phi_N(x),\ R\in SO(2),
\]
for all sufficiently small $N>0$.
As $N\uparrow N_*$, the single-point concentration
established in Theorem~\ref{T7} precludes radial symmetry.
Consequently, for $N$ sufficiently close to $N_*$,
$
\{\Phi_N\circ R:R\in SO(2)\}
$
constitutes a continuum of distinct ground states.
More precisely, we have the following result.
\begin{theorem}\label{T8}
Assume (H1) or (H2), and let
\[
b<0,\ V(x)=(|x|-A)^2,\ A>0.
\]
Then there exist
$
0<N_1<N_2<N_*,
$
independent of $M$, such that the following assertions
hold for all $|M|\leq FN$.

\medskip
\noindent\textup{(i)}
If $0<N<N_1$, then \eqref{eq9.5} admits a unique
nonnegative minimizer $\Phi_N$ satisfying
\[
\Phi_N\circ R=\Phi_N,\ \forall\,R\in SO(2).
\]

\medskip
\noindent\textup{(ii)}
If $N_2<N<N_*$, then every nonnegative minimizer
$\Phi_N$ of \eqref{eq9.5} is nonradial. Moreover,
\[
\Phi_N\circ R\in\mathcal A_{N,M},\
E_F(\Phi_N\circ R)=m_F(N,M),
\ \forall\,R\in SO(2),
\]
and the orbit
$
\{\Phi_N\circ R:R\in SO(2)\}
$
contains a continuum of distinct nonnegative minimizers.
\end{theorem}
\begin{remark}
Theorem~\ref{T8} establishes mass-dependent rotational
symmetry breaking for ground states. In particular,
\[
\begin{cases}
\Phi_N\circ R=\Phi_N,\ \forall\,R\in SO(2),
& 0<N<N_1,\\[4pt]
\Phi_N\circ R\neq\Phi_N,\ \exists\,R\in SO(2),
& N_2<N<N_*.
\end{cases}
\]
Moreover, since
\[
\big|e^{i\theta-im\alpha}\varphi_{m,N}\big|
=|\varphi_{m,N}|,
\ \theta,\alpha\in\mathbb R,
\]
the multiplicity induced by spatial rotations persists
modulo the internal phase symmetries characterized
in Theorem~\ref{t}.
\end{remark}


\textbf{Notation.} \(L^q = L^q(\mathbb{R}^2)\), and \(\|\cdot\|_q\) denotes its norm; the \(H_V\) norm is used componentwise for vector fields. \(N_* = a_*/\gamma\), and \(Q\) is the free radial solution with a peak at the origin. The mass of \(W_N\) is \(N\), and the mass of \(u_N = W_N/\sqrt{N}\) is \(1\). \(s_N\) denotes the intrinsic scale defined by the gradient, and \(\varepsilon_N\) denotes the explicit asymptotic scale.	
	
	The  paper is organized as follows.
In Section~\ref{T2}, we establish several preliminary
results and sharp algebraic inequalities that play a
crucial role in the subsequent analysis.
Section~\ref{S1} is devoted to the proof of
Theorem~\ref{t}, concerning the complete classification
of ground states. In Sections~\ref{S2}--\ref{S4},
we establish the existence and uniqueness results
stated in Theorems~\ref{T3}--\ref{T5}, respectively.
Section~\ref{S5} is concerned with the asymptotic
behavior of ground states near extremal magnetization
and contains the proof of Theorem~\ref{T6}.
In Section~\ref{S6}, we carry out a refined blow-up
analysis to prove Theorem~\ref{T7}.
Finally, Section~\ref{S7} is devoted to the proof of
Theorem~\ref{T8} on radial symmetry and symmetry
breaking of ground states in ring-shaped trapping
potentials.

	\section{Preliminaries}\label{T2}
	In this section, we establish several auxiliary results
that will be used throughout the sequel. We begin by
deriving two algebraic identities associated with the
Clebsch--Gordan decomposition, which constitute the
key ingredients in establishing the sharp lower bound
for the quartic interaction functional and the rigidity
of its equality cases.
	\begin{lemma}[Finite-dimensional pairing decomposition]\label{L4}
Let
\begin{equation*}
W_J(z) = \sum_{a=-J}^{J} \left| \sum_{m=\max\{-F, a-F\}}^{\min\{F, a+F\}} (C_{Ja})_{m, a-m} z_m z_{a-m} \right|^2, \qquad J = 0, 2, \dots, 2F.
\end{equation*}
Then
\begin{equation*}
\sum_{r=0}^{F} W_{2r} = |z|^4, \ |S(z)|^2 = \sum_{r=0}^{F} t_{2r} W_{2r},
\end{equation*}
\begin{equation*}
t_J = [J(J + 1) - 2F(F + 1)]/2, \ t_{2F} = F^2 .
\end{equation*}
\end{lemma}
\begin{proof}
Let $\mathcal{H}_F=\mathbb{C}^{2F+1}$. By the
Clebsch--Gordan decomposition, we have
\begin{equation*}
    \mathcal{H}_F\otimes\mathcal{H}_F
    =\bigoplus_{J=0}^{2F}\mathcal{H}_J,
    \
    \dim\mathcal{H}_J=2J+1.
\end{equation*}
Let $\mathcal{P}$ denote the permutation operator
defined by
$
    \mathcal{P}(u\otimes v)=v\otimes u,
    \ u,v\in\mathcal{H}_F.
$
It follows from the exchange symmetry of the
Clebsch--Gordan coefficients that
\begin{equation*}
\begin{aligned}
    (C_{Ja})_{\ell m}=\langle J,a\mid F,\ell;F,m\rangle=(-1)^{2F-J}
    \langle J,a\mid F,m;F,\ell\rangle=(-1)^J(C_{Ja})_{m\ell}.
\end{aligned}
\end{equation*}
Consequently,
\begin{equation*}
    C_{Ja}^T=(-1)^JC_{Ja},
    \
    \left.\mathcal{P}\right|_{\mathcal{H}_J}
    =(-1)^JI_{\mathcal{H}_J}.
\end{equation*}
Since $F$ is a positive integer, we have
\begin{equation*}
\begin{aligned}
    \operatorname{Sym}^2(\mathcal{H}_F)
    &=\ker(\mathcal{P}-I)
    =\bigoplus_{r=0}^{F}\mathcal{H}_{2r},\\
    \dim\operatorname{Sym}^2(\mathcal{H}_F)
    &=\sum_{r=0}^{F}(4r+1)=(F+1)(2F+1)
    =\frac{(2F+1)(2F+2)}{2}.
\end{aligned}
\end{equation*}
For each $J=0,\ldots,2F$, let $P_J$ be the
orthogonal projection onto $\mathcal{H}_J$. Then
\begin{equation*}
    P_J^*=P_J,\
    P_JP_K=\delta_{JK}P_J,\
    \sum_{J=0}^{2F}P_J=I,\ \text{and}\ \sum_{r=0}^{F}P_{2r}
    =\frac{1}{2}(I+\mathcal{P}).
\end{equation*}
In particular, for any $z\in\mathcal{H}_F$,  we have
\begin{equation*}
    P_{2r+1}(z\otimes z)=0,
   \
    z\otimes z
    =\sum_{r=0}^{F}P_{2r}(z\otimes z).
\end{equation*}
By the orthogonality relations of the Clebsch--Gordan
coefficients, we get
\begin{equation*}
    \sum_{m,\ell=-F}^{F}
    (C_{Ja})_{m\ell}(C_{Kb})_{m\ell}
    =\delta_{JK}\delta_{ab},
\end{equation*}
and
\begin{equation*}
\begin{aligned}
    (P_J)_{m\ell,rs}=\sum_{a=-J}^{J}
    (C_{Ja})_{m\ell}(C_{Ja})_{rs},\ \sum_{r=0}^{F}(P_{2r})_{m\ell,st}=\frac{1}{2}
    \left(\delta_{ms}\delta_{\ell t}
    +\delta_{mt}\delta_{\ell s}\right).
\end{aligned}
\end{equation*}
Therefore,
\begin{equation*}
\begin{aligned}
    \left(P_J(z\otimes z)\right)_{m\ell}=\sum_{r,s=-F}^{F}
    (P_J)_{m\ell,rs}z_rz_s=\sum_{a=-J}^{J}(C_{Ja})_{m\ell}
    \sum_{r,s=-F}^{F}(C_{Ja})_{rs}z_rz_s=\sum_{a=-J}^{J}
    (C_{Ja})_{m\ell}A_{Ja}(z).
\end{aligned}
\end{equation*}
It follows that
\begin{equation*}
\begin{aligned}
    &\|P_J(z\otimes z)\|^2
    =\sum_{m,\ell=-F}^{F}
    \left|
    \sum_{a=-J}^{J}(C_{Ja})_{m\ell}A_{Ja}(z)
    \right|^2\\
    &=\sum_{a,b=-J}^{J}
    A_{Ja}(z)\overline{A_{Jb}(z)}
    \sum_{m,\ell=-F}^{F}
    (C_{Ja})_{m\ell}(C_{Jb})_{m\ell}=\sum_{a=-J}^{J}|A_{Ja}(z)|^2=W_J(z).
\end{aligned}
\end{equation*}
Hence, by Parseval's identity, we get
\begin{equation*}
\begin{aligned}
    \sum_{r=0}^{F}W_{2r}(z)=\sum_{r=0}^{F}
    \|P_{2r}(z\otimes z)\|^2=\|z\otimes z\|^2=\sum_{m,\ell=-F}^{F}|z_m|^2|z_\ell|^2=\left(\sum_{m=-F}^{F}|z_m|^2\right)^2=|z|^4.
\end{aligned}
\end{equation*}
This proves the first identity. To establish the second identity, set
\begin{equation*}
    L_j=f_j\otimes I_n+I_n\otimes f_j,
   \  j=x,y,z,\ \mathcal{L}^2=\sum_{j=x,y,z}L_j^2,
   \
    \mathcal{K}=\sum_{j=x,y,z}f_j\otimes f_j.
\end{equation*}
Using the Casimir identity
$
    \sum_{j=x,y,z}f_j^2=F(F+1)I_n,
$
we obtain
\begin{equation*}
\begin{aligned}
    \mathcal{L}^2=\sum_{j=x,y,z}
    (f_j\otimes I_n+I_n\otimes f_j)^2=\sum_{j=x,y,z}
    \left(f_j^2\otimes I_n
    +I_n\otimes f_j^2
    +2f_j\otimes f_j\right)=2F(F+1)I+2\mathcal{K}.
\end{aligned}
\end{equation*}
On the other hand,
$
    \mathcal{L}^2P_J=J(J+1)P_J,
    \ J=0,\ldots,2F.
$
Consequently
\begin{equation*}
\begin{aligned}
    \mathcal{K}P_J=\frac{1}{2}
    \left(\mathcal{L}^2-2F(F+1)I\right)P_J=\frac{J(J+1)-2F(F+1)}{2}P_J=t_JP_J,
\end{aligned}
\end{equation*}
where
$
    t_J=\frac{J(J+1)-2F(F+1)}{2}.
$
Thus, the spectral decomposition of $\mathcal{K}$
on $\operatorname{Sym}^2(\mathcal{H}_F)$ reads
\begin{equation*}
    \left.\mathcal{K}\right|_{
    \operatorname{Sym}^2(\mathcal{H}_F)}
    =\sum_{r=0}^{F}t_{2r}P_{2r}.
\end{equation*}
Since $f_j=f_j^\dagger$, we have
\begin{equation*}
\begin{aligned}
    &|\mathbf{S}(z)|^2=\sum_{j=x,y,z}(z^\dagger f_jz)^2=\sum_{j=x,y,z}
    \langle z,f_jz\rangle
    \langle z,f_jz\rangle=\sum_{j=x,y,z}
    \langle z\otimes z,
    (f_j\otimes f_j)(z\otimes z)\rangle\\
    &=\langle z\otimes z,
    \mathcal{K}(z\otimes z)\rangle=\sum_{r=0}^{F}t_{2r}
    \langle z\otimes z,
    P_{2r}(z\otimes z)\rangle=\sum_{r=0}^{F}t_{2r}
    \|P_{2r}(z\otimes z)\|^2=\sum_{r=0}^{F}t_{2r}W_{2r}(z).
\end{aligned}
\end{equation*}
In particular,
\begin{equation*}
    t_{2F}=F^2,\
    t_{2F-2}=F^2-4F+1,
    \
    t_{2F}-t_{2F-2}=4F-1.
\end{equation*}
This completes the proof.
\end{proof}
\begin{remark}
Let $T$ be a Hermitian operator on
$\operatorname{Sym}^2(\mathcal{H}_F)$ satisfying
\begin{equation*}
    T\left(D^{(F)}(R)\otimes D^{(F)}(R)\right)
    =
    \left(D^{(F)}(R)\otimes D^{(F)}(R)\right)T,
    \ R\in SO(3).
\end{equation*}
By Schur's lemma and the multiplicity-free
Clebsch--Gordan decomposition, we have
\begin{equation*}
    T=\sum_{r=0}^{F}g_{2r}P_{2r},
    \ g_{2r}\in\mathbb{R}.
\end{equation*}
Consequently,
\begin{equation*}
\begin{aligned}
    q(z)=\langle z\otimes z,T(z\otimes z)\rangle=\sum_{r=0}^{F}g_{2r}
    \|P_{2r}(z\otimes z)\|^2=\sum_{r=0}^{F}g_{2r}W_{2r}(z).
\end{aligned}
\end{equation*}
Set
\begin{equation*}
    \tau_1:=\frac{g_{2F}-g_{2F-2}}{4F-1},
    \
    \tau_0:=g_{2F}-F^2\tau_1,
\end{equation*}
and
\begin{equation*}
    \kappa_J:=g_J-\tau_0-\tau_1t_J,
   \ J\in\{0,2,\ldots,2F\}.
\end{equation*}
A direct computation yields that
\begin{equation*}
\begin{aligned}
    \kappa_{2F}
    &=g_{2F}-\tau_0-F^2\tau_1=0,\\
    \kappa_{2F-2}
    &=g_{2F-2}-\tau_0
    -(F^2-4F+1)\tau_1=g_{2F-2}-g_{2F}
    +(4F-1)\tau_1=0.
\end{aligned}
\end{equation*}
It follows from Lemma~\ref{L4} that
\begin{equation*}
\begin{aligned}
    q(z)
    &=\sum_{r=0}^{F}
    \left(\tau_0+\tau_1t_{2r}
    +\kappa_{2r}\right)W_{2r}(z)=\tau_0\sum_{r=0}^{F}W_{2r}(z)
    +\tau_1\sum_{r=0}^{F}t_{2r}W_{2r}(z)
    +\sum_{J\in\mathcal{J}_F}\kappa_JW_J(z)\\
    &=\tau_0|z|^4+\tau_1|\mathbf{S}(z)|^2
    +\sum_{J\in\mathcal{J}_F}\kappa_JW_J(z)=\tau_0|z|^4+\tau_1|\mathbf{S}(z)|^2
    +\sum_{J\in\mathcal{J}_F}\kappa_J
    \sum_{a=-J}^{J}|A_{Ja}(z)|^2.
\end{aligned}
\end{equation*}
In particular, the linear transformation
$
    (g_0,g_2,\ldots,g_{2F})
    \longmapsto
    (\tau_0,\tau_1,(\kappa_J)_{J\in\mathcal{J}_F})
$
is invertible, with inverse given by
\begin{equation*}
    g_J=
    \begin{cases}
        \tau_0+\tau_1t_J+\kappa_J,
        &J\in\mathcal{J}_F,\\[4pt]
        \tau_0+(F^2-4F+1)\tau_1,
        &J=2F-2,\\[4pt]
        \tau_0+F^2\tau_1,
        &J=2F.
    \end{cases}
\end{equation*}
Thus, the representation \eqref{E2} preserves all
$F+1$ independent interaction parameters.
\end{remark}
In view of Lemma~\ref{L4}, the sharp pointwise estimate
\begin{equation*}
    |\mathbf{S}(z)|\leq F|z|^2,
    \ z\in\mathbb{C}^{2F+1},
\end{equation*}
follows immediately from the spectral decomposition
of the spin-coupling operator. We next establish a
rigidity result characterizing all nontrivial extremizers
of this inequality, which constitutes a key ingredient
in the subsequent classification of ground states.

\begin{lemma}\label{L1}
For any $z\in\mathbb{C}^{2F+1}$, there holds the
sharp inequality
\begin{equation*}
    |\mathbf{S}(z)|^2
    =\sum_{j=x,y,z}|z^\dagger f_jz|^2
    \leq F^2|z|^4.
\end{equation*}
Moreover, for $z\neq0$, the following assertions
are equivalent:
\begin{itemize}
    \item[(i)]
    $|\mathbf{S}(z)|=F|z|^2$.

    \item[(ii)]
    $P_{2F}(z\otimes z)=z\otimes z$, or equivalently,
    $
        W_J(z)=0,\ J=0,2,\ldots,2F-2.
    $

    \item[(iii)] There exists $\omega\in\mathbb{S}^2$
    such that
   $
        (\omega\cdot\mathbf{f})z=Fz,
        \ \mathbf{f}=(f_x,f_y,f_z).
    $

    \item[(iv)] There exist $\theta\in\mathbb{R}$
    and $R\in SO(3)$ such that
   $
        z=|z|e^{i\theta}D^{(F)}(R)e_F,
        \ e_F=(1,0,\ldots,0)^T.
   $
\end{itemize}
In particular, every nontrivial extremizer admits
the explicit representation
\begin{equation*}
    z_m=|z|e^{i(\theta-m\alpha)}
    \sqrt{\binom{2F}{F+m}}
    \left(\cos\frac{\beta}{2}\right)^{F+m}
    \left(\sin\frac{\beta}{2}\right)^{F-m},
    \ -F\leq m\leq F,
\end{equation*}
for some $\theta,\alpha\in\mathbb{R}$ and
$\beta\in[0,\pi]$.
\end{lemma}

\begin{proof}
We divide the proof into the following four steps.

\medskip
\noindent
\textit{Step 1.} For any $\omega=(\omega_1,\omega_2,\omega_3)
\in\mathbb{S}^2$, set
\begin{equation*}
    f_\omega:=\omega\cdot\mathbf{f}
    =\omega_1f_x+\omega_2f_y+\omega_3f_z.
\end{equation*}
By the rotational covariance of the spin matrices,
there exists $R_\omega\in SO(3)$ such that
\begin{equation*}
    R_\omega e_3=\omega,\
    f_\omega
    =D^{(F)}(R_\omega)f_z
    D^{(F)}(R_\omega)^\dagger,
\end{equation*}
where $e_3=(0,0,1)^T$. Consequently,
$
    \sigma(f_\omega)=\{-F,-F+1,\ldots,F\},
    \
    -FI_n\leq f_\omega\leq FI_n.
$
Hence,
\begin{equation*}
\begin{aligned}
    |\mathbf{S}(z)|=\max_{\omega\in\mathbb{S}^2}
    \omega\cdot\mathbf{S}(z)=\max_{\omega\in\mathbb{S}^2}
    z^\dagger f_\omega z\leq\max_{\omega\in\mathbb{S}^2}
    \lambda_{\max}(f_\omega)|z|^2=F|z|^2.
\end{aligned}
\end{equation*}
In particular,
$
    \sum_{j=x,y,z}|z^\dagger f_jz|^2
    \leq F^2|z|^4.
$
The optimality of the constant $F^2$ follows from
\begin{equation*}
    \mathbf{S}(e_F)=(0,0,F),
    \
    |\mathbf{S}(e_F)|^2=F^2|e_F|^4.
\end{equation*}
We next characterize the nontrivial equality cases.
Let $z\neq0$ and suppose that
$|\mathbf{S}(z)|=F|z|^2$. Taking
\begin{equation*}
    \omega_z=\frac{\mathbf{S}(z)}{|\mathbf{S}(z)|},
    \
    w=D^{(F)}(R_{\omega_z})^\dagger z,
\end{equation*}
we obtain
\begin{equation*}
\begin{aligned}
    0=F|z|^2-|\mathbf{S}(z)|=z^\dagger(FI_n-f_{\omega_z})z=w^\dagger(FI_n-f_z)=\sum_{m=-F}^{F}(F-m)|w_m|^2=\sum_{m=-F}^{F-1}(F-m)|w_m|^2.
\end{aligned}
\end{equation*}
Since $F-m>0$ for $-F\leq m\leq F-1$, it follows
that
$
    w_m=0,\ -F\leq m\leq F-1.
$
Thus,
$
    w=w_Fe_F,\ |w_F|=|z|,
$
and hence
$
    z=|z|e^{i\theta}D^{(F)}(R_{\omega_z})e_F
$
for some $\theta\in\mathbb{R}$. Equivalently,
\begin{equation*}
\begin{aligned}
    f_{\omega_z}z=D^{(F)}(R_{\omega_z})
    f_zD^{(F)}(R_{\omega_z})^\dagger z=D^{(F)}(R_{\omega_z})f_zw=FD^{(F)}(R_{\omega_z})w=Fz.
\end{aligned}
\end{equation*}
Conversely, if $f_\omega z=Fz$ for some
$\omega\in\mathbb{S}^2$, then
\begin{equation*}
    F|z|^2
    =z^\dagger f_\omega z
    =\omega\cdot\mathbf{S}(z)
    \leq|\mathbf{S}(z)|
    \leq F|z|^2,
\end{equation*}
which implies that
$
    |\mathbf{S}(z)|=F|z|^2.
$
Moreover, since
\begin{equation*}
    \ker(FI_n-f_\omega)
    =D^{(F)}(R_\omega)\ker(FI_n-f_z)
    =\operatorname{span}
    \{D^{(F)}(R_\omega)e_F\},
\end{equation*}
we conclude that
$
    {\rm (i)}\Longleftrightarrow{\rm (iii)}
    \Longleftrightarrow{\rm (iv)}.
$

\medskip
\noindent
\textit{Step 2} By Lemma~\ref{L4}, we have
\begin{equation*}
\begin{aligned}
    F^2|z|^4-|\mathbf{S}(z)|^2
    &=F^2\sum_{r=0}^{F}W_{2r}(z)
    -\sum_{r=0}^{F}t_{2r}W_{2r}(z)=\sum_{r=0}^{F-1}
    (F^2-t_{2r})W_{2r}(z).
\end{aligned}
\end{equation*}
For all $r=0,\ldots,F-1$, a direct computation gives
\begin{equation*}
\begin{aligned}
    F^2-t_{2r}=F^2+F(F+1)-r(2r+1)=F(2F+1)-r(2r+1)=(F-r)(2F+2r+1)>0.
\end{aligned}
\end{equation*}
 Consequently,
\begin{equation*}
\begin{aligned}
    F^2|z|^4-|\mathbf{S}(z)|^2
    &=\sum_{r=0}^{F-1}
    (F-r)(2F+2r+1)W_{2r}(z)=\sum_{r=0}^{F-1}
    (F-r)(2F+2r+1)
    \|P_{2r}(z\otimes z)\|^2\\
    &\geq(4F-1)\sum_{r=0}^{F-1}
    \|P_{2r}(z\otimes z)\|^2=(4F-1)
    \|(I-P_{2F})(z\otimes z)\|^2.
\end{aligned}
\end{equation*}
It follows that
\begin{equation*}
\begin{aligned}
    |\mathbf{S}(z)|=F|z|^2&\Longleftrightarrow
    W_{2r}(z)=0,\ 0\leq r\leq F-1\Longleftrightarrow
    P_{2r}(z\otimes z)=0,\ 0\leq r\leq F-1\\
    &\Longleftrightarrow
    P_{2F}(z\otimes z)=z\otimes z \Longleftrightarrow z\otimes z\in\mathcal{H}_{2F}.
\end{aligned}
\end{equation*}
In particular,
$
    A_{Ja}(z)=0,
   \
    J=0,2,\ldots,2F-2,\ -J\leq a\leq J.
$
This establishes
\begin{equation*}
    {\rm (i)}\Longleftrightarrow{\rm (ii)}
    \Longleftrightarrow{\rm (iii)}
    \Longleftrightarrow{\rm (iv)}.
\end{equation*}

\medskip
\noindent
\textit{Step 3} Let $\zeta=z/|z|$. By Step 1, there exist
$\theta,\alpha\in\mathbb{R}$ and $\beta\in[0,\pi]$
such that
$
    \zeta=e^{i\theta}
    e^{-i\alpha f_z}e^{-i\beta f_y}e_F.
$
Using the canonical realization, we have
$
    \mathcal{H}_F
    \simeq\operatorname{Sym}^{2F}(\mathbb{C}^2),
$
let $\{e_+,e_-\}$ be the standard orthonormal
basis of $\mathbb{C}^2$. For $-F\leq m\leq F$,
set
\begin{equation*}
    \mathcal{I}_m
    :=\left\{
    (s_1,\ldots,s_{2F})\in\{+,-\}^{2F}:
    \sum_{j=1}^{2F}\mathbf{1}_{\{s_j=+\}}=F+m
    \right\}.
\end{equation*}
Then
$
    |\mathcal{I}_m|=\binom{2F}{F+m},
$
and the normalized symmetric basis is given by
\begin{equation*}
    e_m=
    \binom{2F}{F+m}^{-\frac12}
    \sum_{s\in\mathcal{I}_m}
    e_{s_1}\otimes\cdots\otimes e_{s_{2F}}.
\end{equation*}
In particular,
$
    \langle e_m,e_\ell\rangle=\delta_{m\ell},
    \
    e_F=e_+^{\otimes 2F}.
$
Let
$
    a=e^{-\frac{i\alpha}{2}}
    \cos\frac{\beta}{2},
    \
    b=e^{\frac{i\alpha}{2}}
    \sin\frac{\beta}{2}.
$
Since $|a|^2+|b|^2=1$, we have
\begin{equation*}
\begin{aligned}
    \zeta
    =e^{i\theta}(ae_++be_-)^{\otimes 2F}&=e^{i\theta}\sum_{m=-F}^{F}
    a^{F+m}b^{F-m}
    \sum_{s\in\mathcal{I}_m}
    e_{s_1}\otimes\cdots\otimes e_{s_{2F}}\\
    &=e^{i\theta}\sum_{m=-F}^{F}
    \sqrt{\binom{2F}{F+m}}\,
    a^{F+m}b^{F-m}e_m.
\end{aligned}
\end{equation*}
Noting that
\begin{equation*}
\begin{aligned}
    a^{F+m}b^{F-m}
    &=e^{-\frac{i\alpha}{2}(F+m)}
    e^{\frac{i\alpha}{2}(F-m)}
    \left(\cos\frac{\beta}{2}\right)^{F+m}
    \left(\sin\frac{\beta}{2}\right)^{F-m}\\
    &=e^{-im\alpha}
    \left(\cos\frac{\beta}{2}\right)^{F+m}
    \left(\sin\frac{\beta}{2}\right)^{F-m},
\end{aligned}
\end{equation*}
we obtain
\begin{equation*}
    \zeta_m
    =e^{i(\theta-m\alpha)}
    \sqrt{\binom{2F}{F+m}}
    \left(\cos\frac{\beta}{2}\right)^{F+m}
    \left(\sin\frac{\beta}{2}\right)^{F-m}.
\end{equation*}
Consequently, every nontrivial extremizer admits
the explicit representation
\begin{equation*}
    z_m
    =|z|e^{i(\theta-m\alpha)}
    \sqrt{\binom{2F}{F+m}}
    \left(\cos\frac{\beta}{2}\right)^{F+m}
    \left(\sin\frac{\beta}{2}\right)^{F-m},
    \quad -F\leq m\leq F.
\end{equation*}
Conversely, any vector of the above form belongs
to the orbit of the highest-weight vector under
the action of $U(1)\times SO(3)$ after normalization.
More precisely,
$
    \zeta=e^{i\theta}
    D^{(F)}(R_z(\alpha)R_y(\beta))e_F,
$
and hence
\begin{equation*}
\begin{aligned}
    \mathbf{S}(\zeta)=F R_z(\alpha)R_y(\beta)e_3=F(\sin\beta\cos\alpha,
    \sin\beta\sin\alpha,\cos\beta)^T.
\end{aligned}
\end{equation*}
Therefore,
$
    |\mathbf{S}(\zeta)|^2
    =F^2\left(\sin^2\beta+\cos^2\beta\right)
    =F^2,
$which proves the converse assertion.

\medskip
\noindent
\textit{Step 4} Set
\begin{equation*}
    p=\cos^2\frac{\beta}{2},
    \
    q=\sin^2\frac{\beta}{2},
    \ p+q=1,\  c_m:=|\zeta_m|
    =\sqrt{\binom{2F}{F+m}}\,
    p^{\frac{F+m}{2}}q^{\frac{F-m}{2}}.
\end{equation*}
By the binomial theorem, we have
\begin{equation*}
\begin{aligned}
    \sum_{m=-F}^{F}c_m^2=\sum_{m=-F}^{F}
    \binom{2F}{F+m}p^{F+m}q^{F-m}=\sum_{j=0}^{2F}
    \binom{2F}{j}p^jq^{2F-j}=(p+q)^{2F}=1.
\end{aligned}
\end{equation*}
Moreover,
\begin{equation*}
\begin{aligned}
    \sum_{j=0}^{2F}
    j\binom{2F}{j}p^jq^{2F-j}
    &=2Fp\sum_{j=1}^{2F}
    \binom{2F-1}{j-1}
    p^{j-1}q^{2F-j}=2Fp(p+q)^{2F-1}=2Fp.
\end{aligned}
\end{equation*}
Consequently,
\begin{equation*}
\begin{aligned}
    \zeta^\dagger f_z\zeta=\sum_{m=-F}^{F}m|\zeta_m|^2=\sum_{j=0}^{2F}
    (j-F)\binom{2F}{j}p^jq^{2F-j}=2Fp-F=F(p-q)=F\cos\beta.
\end{aligned}
\end{equation*}
For any prescribed $\eta\in[-F,F]$, the constraint
$\zeta^\dagger f_z\zeta=\eta$ uniquely determines
\begin{equation*}
    \cos\beta=\frac{\eta}{F},
    \
    p=\frac{F+\eta}{2F},
    \
    q=\frac{F-\eta}{2F}.
\end{equation*}
It follows that
\begin{equation*}
    c_m(\eta)
    =\sqrt{\binom{2F}{F+m}}
    \left(\frac{F+\eta}{2F}\right)^{\frac{F+m}{2}}
    \left(\frac{F-\eta}{2F}\right)^{\frac{F-m}{2}}.
\end{equation*}
In particular,
\begin{equation*}
    \sum_{m=-F}^{F}c_m^2(\eta)=1,
    \
    \sum_{m=-F}^{F}mc_m^2(\eta)=\eta,
    \
    |\mathbf{S}(c(\eta))|=F.
\end{equation*}
If $|\eta|<F$, for every
$m=-F,\ldots,F$, then $c_m(\eta)>0$. Furthermore,
\begin{equation*}
\begin{aligned}
    \frac{c_{m+1}^2(\eta)}{c_m^2(\eta)}
    =\frac{\binom{2F}{F+m+1}}
    {\binom{2F}{F+m}}\frac{p}{q}=\frac{F-m}{F+m+1}
    \frac{F+\eta}{F-\eta}.
\end{aligned}
\end{equation*}
Thus,
\begin{equation*}
    \frac{c_{m+1}(\eta)}{c_m(\eta)}
    =\sqrt{\frac{F-m}{F+m+1}}
    \sqrt{\frac{F+\eta}{F-\eta}},
    \ -F\leq m\leq F-1.
\end{equation*}
Equivalently,
\begin{equation*}
    c_m(\eta)
    =c_{-F}(\eta)
    \sqrt{\binom{2F}{F+m}}
    \left(\frac{F+\eta}{F-\eta}\right)^{\frac{F+m}{2}}.
\end{equation*}
The normalization condition yields
\begin{equation*}
\begin{aligned}
    1=c_{-F}^2(\eta)
    \sum_{j=0}^{2F}\binom{2F}{j}
    \left(\frac{F+\eta}{F-\eta}\right)^j=c_{-F}^2(\eta)
    \left(\frac{2F}{F-\eta}\right)^{2F},
\end{aligned}
\end{equation*}
whence
$
c_{-F}(\eta)
    =\left(\frac{F-\eta}{2F}\right)^F.
$
Therefore, the nonnegative extremizer is uniquely
determined by the normalization and magnetization
constraints.

For $\eta=F$, we have
$
    0=F-\eta
    =\sum_{m=-F}^{F}(F-m)|\zeta_m|^2,
$
which implies
$
    \zeta_m=0\ (m<F),
   \ |\zeta_F|=1.
$
Similarly, for $\eta=-F$, we have
$
    0=F+\eta
    =\sum_{m=-F}^{F}(F+m)|\zeta_m|^2,
$
and hence
\begin{equation*}
    \zeta_m=0\ (m>-F),
    \ |\zeta_{-F}|=1.
\end{equation*}
Consequently,
$
    c(F)=e_F,\ c(-F)=e_{-F}.
$
Finally, defining
\begin{equation*}
    \mathcal{C}_\eta
    :=\left\{
    \zeta\in\mathbb{C}^{2F+1}:
    |\zeta|=1,\
    \zeta^\dagger f_z\zeta=\eta,\
    |\mathbf{S}(\zeta)|=F
    \right\},
\end{equation*}
we conclude that
$
    \mathcal{C}_\eta
    =\left\{
    e^{i\theta}e^{-i\alpha f_z}c(\eta):
    \theta,\alpha\in\mathbb{R}
    \right\},
$
 in particular
$
    \mathcal{C}_\eta\cap[0,\infty)^{2F+1}
    =\{c(\eta)\}.
$
This completes the proof.
\end{proof}
\begin{remark}
The preceding proof also yields the quantitative
estimate
\begin{equation*}
\begin{aligned}
    (4F-1)\|(I-P_{2F})(z\otimes z)\|^2
    &\leq F^2|z|^4-|\mathbf{S}(z)|^2\leq F(2F+1)
    \|(I-P_{2F})(z\otimes z)\|^2
\end{aligned}
\end{equation*}
for all $z\in\mathbb{C}^{2F+1}$.
Indeed,
$
    4F-1\leq F^2-t_{2r}\leq F(2F+1),
    \ r=0,\ldots,F-1.
$
Consequently, the deficit in the maximal-spin
inequality is equivalent to the squared distance
of $z\otimes z$ from the highest-spin subspace
$\mathcal{H}_{2F}$.
\end{remark}
As a consequence of Lemma~\ref{L1}, we obtain the
following finite-dimensional variational characterization
of the normalized spin-coherent vector.

\begin{proposition}[Uniqueness of the nonnegative maximizer]
For any $\eta\in[-F,F]$, let
\begin{equation*}
    \mathcal{K}_\eta
    :=\left\{
    z\in[0,\infty)^{2F+1}:
    \sum_{m=-F}^{F}z_m^2=1,\quad
    \sum_{m=-F}^{F}mz_m^2=\eta
    \right\}.
\end{equation*}
Then
\begin{equation*}
    \max_{z\in\mathcal{K}_\eta}
    \left\{
    \left(\sum_{m=-F}^{F-1}
    \sqrt{(F-m)(F+m+1)}\,z_mz_{m+1}
    \right)^2+\eta^2
    \right\}=F^2.
\end{equation*}
Moreover, the above maximization problem admits a
unique maximizer
\begin{equation*}
    c(\eta)
    =(c_F(\eta),c_{F-1}(\eta),\ldots,
    c_{-F}(\eta))^T,
\end{equation*}
where
\begin{equation*}
    c_m(\eta)
    =\sqrt{\binom{2F}{F+m}}
    \left(\frac{F+\eta}{2F}\right)^{\frac{F+m}{2}}
    \left(\frac{F-\eta}{2F}\right)^{\frac{F-m}{2}},
    \ -F\leq m\leq F.
\end{equation*}
In particular,
\begin{equation*}
    \operatorname*{arg\,max}_{z\in\mathcal{K}_\eta}
    |\mathbf{S}(z)|^2=\{c(\eta)\}.
\end{equation*}
\end{proposition}

\begin{proof}
For any $z\in\mathcal{K}_\eta$, set
\begin{equation*}
    \nu_m:=\sqrt{(F-m)(F+m+1)},
    \ -F\leq m\leq F-1.
\end{equation*}
Since $z$ is real-valued, we have
\begin{equation*}
\begin{aligned}
    S_x(z)&=\sum_{m=-F}^{F-1}\nu_mz_mz_{m+1},\ S_y(z)=0,\ S_z(z)=\sum_{m=-F}^{F}mz_m^2=\eta.
\end{aligned}
\end{equation*}
Consequently,
$
    |\mathbf{S}(z)|^2
    =\left(\sum_{m=-F}^{F-1}
    \nu_mz_mz_{m+1}\right)^2+\eta^2.
$
By the normalization and magnetization constraints, we have
\begin{equation*}
\begin{aligned}
    \sum_{m=-F}^{F-1}(F-m)z_m^2
    &=F\sum_{m=-F}^{F}z_m^2
    -\sum_{m=-F}^{F}mz_m^2=F-\eta,
\end{aligned}
\end{equation*}
and
\begin{equation*}
\begin{aligned}
    \sum_{m=-F}^{F-1}(F+m+1)z_{m+1}^2
    &=\sum_{m=-F}^{F}(F+m)z_m^2=F\sum_{m=-F}^{F}z_m^2
    +\sum_{m=-F}^{F}mz_m^2=F+\eta.
\end{aligned}
\end{equation*}
Hence, by the Cauchy--Schwarz inequality, we obtain
\begin{equation*}
\begin{aligned}
    S_x^2(z)
    &=\left(
    \sum_{m=-F}^{F-1}
    \sqrt{F-m}\,z_m
    \sqrt{F+m+1}\,z_{m+1}
    \right)^2\\
    &\leq
    \left(\sum_{m=-F}^{F-1}(F-m)z_m^2\right)
    \left(\sum_{m=-F}^{F-1}
    (F+m+1)z_{m+1}^2\right)=(F-\eta)(F+\eta)=F^2-\eta^2.
\end{aligned}
\end{equation*}
It follows that
$
    \sup_{z\in\mathcal{K}_\eta}
    |\mathbf{S}(z)|^2\leq F^2.
$
Suppose first that $|\eta|<F$. Set
$
    p:=\frac{F+\eta}{2F},
    \
    q:=\frac{F-\eta}{2F}.
$
Then
\begin{equation*}
    p,q\in(0,1),\ p+q=1,\
    F(p-q)=\eta.
\end{equation*}
A direct computation yields the identity
\begin{equation*}
\begin{aligned}
    &\sum_{m=-F}^{F-1}
    \left(
    \sqrt{p(F-m)}\,z_m
    -\sqrt{q(F+m+1)}\,z_{m+1}
    \right)^2\\
    &\quad=p(F-\eta)+q(F+\eta)
    -2\sqrt{pq}\sum_{m=-F}^{F-1}
    \nu_m z_mz_{m+1}\\
    &\quad=4Fpq-2\sqrt{pq}\,S_x(z)=2\sqrt{pq}
    \left(\sqrt{F^2-\eta^2}-S_x(z)\right).
\end{aligned}
\end{equation*}
Consequently,
\begin{equation*}
\begin{aligned}
    F^2-|\mathbf{S}(z)|^2
    &=F^2-\eta^2-S_x^2(z)=\frac{\sqrt{F^2-\eta^2}+S_x(z)}
    {2\sqrt{pq}}\\
    &\quad\times
    \sum_{m=-F}^{F-1}
    \left(
    \sqrt{p(F-m)}\,z_m
    -\sqrt{q(F+m+1)}\,z_{m+1}
    \right)^2.
\end{aligned}
\end{equation*}
Since $S_x(z)\geq0$, for all $-F\leq m\leq F-1$,  we deduce that
\begin{equation*}
\begin{aligned}
    |\mathbf{S}(z)|^2=F^2
    \ \Longleftrightarrow\
    \sqrt{q(F+m+1)}\,z_{m+1}
    =\sqrt{p(F-m)}\,z_m.
\end{aligned}
\end{equation*}
In particular, if $z_{-F}=0$, the preceding
recurrence relation implies $z\equiv0$, which
contradicts $|z|=1$. Thus,
$
    z_m>0,\ -F\leq m\leq F,
$
and
\begin{equation*}
    \frac{z_{m+1}}{z_m}
    =\sqrt{\frac{F-m}{F+m+1}}
    \sqrt{\frac{p}{q}},
    \ -F\leq m\leq F-1.
\end{equation*}
Iterating the above relation, we obtain
\begin{equation*}
\begin{aligned}
    z_m
    &=z_{-F}
    \prod_{j=-F}^{m-1}
    \left(
    \frac{F-j}{F+j+1}
    \right)^{\frac12}
    \left(\frac{p}{q}\right)^{\frac{F+m}{2}}=z_{-F}
    \left(
    \frac{(2F)!}{(F-m)!(F+m)!}
    \right)^{\frac12}
    \left(\frac{p}{q}\right)^{\frac{F+m}{2}}\\
    &=z_{-F}
    \sqrt{\binom{2F}{F+m}}
    \left(\frac{p}{q}\right)^{\frac{F+m}{2}}.
\end{aligned}
\end{equation*}
By the normalization condition, we get
\begin{equation*}
\begin{aligned}
    1
    &=\sum_{m=-F}^{F}z_m^2=z_{-F}^2
    \sum_{m=-F}^{F}
    \binom{2F}{F+m}
    \left(\frac{p}{q}\right)^{F+m}\\
    &=z_{-F}^2
    \sum_{j=0}^{2F}
    \binom{2F}{j}
    \left(\frac{p}{q}\right)^j=z_{-F}^2
    \left(1+\frac{p}{q}\right)^{2F}=z_{-F}^2q^{-2F}.
\end{aligned}
\end{equation*}
Therefore,
$
    z_{-F}=q^F,
$
and hence
$
    z_m
    =\sqrt{\binom{2F}{F+m}}
    p^{\frac{F+m}{2}}
    q^{\frac{F-m}{2}}
    =c_m(\eta).
$
Conversely, let $c=c(\eta)$. By the binomial
theorem, we get
\begin{equation*}
\begin{aligned}
    \sum_{m=-F}^{F}c_m^2=\sum_{j=0}^{2F}
    \binom{2F}{j}p^jq^{2F-j}=(p+q)^{2F}=1,
\end{aligned}
\end{equation*}
and
\begin{equation*}
\begin{aligned}
    \sum_{m=-F}^{F}mc_m^2
    &=\sum_{j=0}^{2F}
    (j-F)\binom{2F}{j}p^jq^{2F-j}=2Fp(p+q)^{2F-1}-F(p+q)^{2F}=F(p-q)=\eta.
\end{aligned}
\end{equation*}
Thus $c\in\mathcal{K}_\eta$. Moreover,
$
    \nu_m c_{m+1}
    =(F-m)\sqrt{\frac{p}{q}}\,c_m,\ \nu_{m-1}c_{m-1}
=(F+m)\sqrt{\frac{q}{p}}\,c_m,
$
with the convention that the terms involving indices
outside $\{-F,\ldots,F\}$ vanish. Consequently,
\begin{equation*}
\begin{aligned}
    S_x(c)=\sum_{m=-F}^{F-1}\nu_mc_mc_{m+1}=\sqrt{\frac{p}{q}}
    \sum_{m=-F}^{F}(F-m)c_m^2=\sqrt{\frac{p}{q}}(F-\eta)=2F\sqrt{pq}.
\end{aligned}
\end{equation*}
Therefore,
\begin{equation*}
\begin{aligned}
    |\mathbf{S}(c)|^2=S_x^2(c)+S_y^2(c)+S_z^2(c)=4F^2pq+F^2(p-q)^2=F^2(p+q)^2=F^2.
\end{aligned}
\end{equation*}
This proves both the existence and uniqueness of
the maximizer for $|\eta|<F$.

For $\eta=F$, the constraints imply
$
    \sum_{m=-F}^{F}(F-m)z_m^2
    =F-\eta=0,
$
whence
$
    z_m=0\ (m<F),\ z_F=1.
$
Similarly, for $\eta=-F$, we have
$
    \sum_{m=-F}^{F}(F+m)z_m^2
    =F+\eta=0,
$
which yields
$$
    z_m=0\ (m>-F),\ z_{-F}=1.
$$
In particular,
$
    \mathcal{K}_F=\{e_F\},
   \
    \mathcal{K}_{-F}=\{e_{-F}\}.
$
Combining the above arguments, we conclude that
\begin{equation*}
    \max_{z\in\mathcal{K}_\eta}
    |\mathbf{S}(z)|^2=F^2,
   \
    \operatorname*{arg\,max}_{z\in\mathcal{K}_\eta}
    |\mathbf{S}(z)|^2=\{c(\eta)\}.
\end{equation*}
This completes the proof.
\end{proof}
Under {\rm (H1)}, the sharp lower bound for $q$
requires a refinement of Lemma~\ref{L1}.
More precisely, we establish
\[
F^2|z|^4-|\mathbf S(z)|^2
\geq F^2(2F+1)|A_{00}(z)|^2,
\ z\in\mathbb C^{2F+1},
\]
which allows for $\kappa_0<0$ under the condition
$
\kappa_0-F^2(2F+1)\tau_1>0.
$
\begin{lemma}\label{L2}
For any $z\in\mathbb{C}^{2F+1}$, there holds
\begin{equation*}
    |\mathbf{S}(z)|^2
    +F^2(2F+1)|A_{00}(z)|^2
    \leq F^2|z|^4.
\end{equation*}
\end{lemma}

\begin{proof}
Let $\Theta:\mathbb{C}^{2F+1}\to\mathbb{C}^{2F+1}$
be the antilinear operator defined by
\begin{equation*}
    (\Theta z)_m=(-1)^{F-m}\bar{z}_{-m},
    \ -F\leq m\leq F.
\end{equation*}
It is readily verified that
\begin{equation*}
    \Theta^2=I_n,\
    \Theta^{-1}=\Theta,\
    \langle\Theta z,\Theta w\rangle
    =\overline{\langle z,w\rangle}.
\end{equation*}
In particular,
$
    |\Theta z|=|z|,
    \
    \Theta(i z)=-i\Theta z.
$
Setting
\begin{equation*}
    f_\pm=f_x\pm if_y,\
    \nu_m=\sqrt{(F-m)(F+m+1)},
\end{equation*}
we have
\begin{equation*}
    (f_+z)_m=\nu_{m-1}z_{m-1},
   \
    (f_-z)_m=\nu_mz_{m+1},
    \
    (f_zz)_m=mz_m.
\end{equation*}
Noting that
$
    \nu_{-m-1}=\nu_m,\
    \nu_{-m}=\nu_{m-1},
$
a direct computation yields that
\begin{equation*}
\begin{aligned}
    (\Theta f_zz)_m=(-1)^{F-m}(-m)\bar{z}_{-m}=-m(\Theta z)_m=-(f_z\Theta z)_m,
\end{aligned}
\end{equation*}
and
\begin{equation*}
\begin{aligned}
    &(\Theta f_+z)_m=(-1)^{F-m}\nu_{-m-1}\bar{z}_{-m-1}=-\nu_m(-1)^{F-m-1}\bar{z}_{-m-1}=-(f_-\Theta z)_m,\\
    &(\Theta f_-z)_m=(-1)^{F-m}\nu_{-m}\bar{z}_{-m+1}=-\nu_{m-1}(-1)^{F-m+1}\bar{z}_{-m+1}=-(f_+\Theta z)_m.
\end{aligned}
\end{equation*}
Consequently,
$
    \Theta f_z\Theta^{-1}=-f_z,
    \
    \Theta f_\pm\Theta^{-1}=-f_\mp.
$
Since
$
    f_x=\frac12(f_++f_-),
   \
    f_y=\frac{1}{2i}(f_+-f_-),
$
the antilinearity of $\Theta$ implies that
\begin{equation*}
\begin{aligned}
    \Theta f_x\Theta^{-1}=-\frac12(f_-+f_+)=-f_x,\ \Theta f_y\Theta^{-1}=-\frac{1}{2i}(-f_-+f_+)=-f_y.
\end{aligned}
\end{equation*}
Thus,
$
    \Theta f_j\Theta^{-1}=-f_j,
    \ j=x,y,z.
$
It follows that
\begin{equation*}
\begin{aligned}
    S_j(\Theta z)=\langle\Theta z,f_j\Theta z\rangle=-\langle\Theta z,\Theta f_jz\rangle=-\overline{\langle z,f_jz\rangle}=-\langle z,f_jz\rangle=-S_j(z),
\end{aligned}
\end{equation*}
where we have used the self-adjointness of $f_j$.
In particular,
$
    \mathbf{S}(\Theta z)=-\mathbf{S}(z).
$
On the other hand, by the explicit expression of the
Clebsch--Gordan coefficients in the singlet channel, we have
\begin{equation*}
    (C_{00})_{m\ell}
    =\frac{(-1)^{F-m}}{\sqrt{2F+1}}
    \delta_{m,-\ell},
\end{equation*}
and
\begin{equation*}
\begin{aligned}
    A_{00}(z)=z^TC_{00}z=\frac{1}{\sqrt{2F+1}}
    \sum_{m=-F}^{F}(-1)^{F-m}z_mz_{-m}=\frac{1}{\sqrt{2F+1}}
    \overline{\langle z,\Theta z\rangle}.
\end{aligned}
\end{equation*}
Consequently,
$
    |\langle z,\Theta z\rangle|^2
    =(2F+1)|A_{00}(z)|^2
    \leq |z|^4.
$
We now introduce the Hermitian operators
\begin{equation*}
    P=zz^\dagger,\
    P_\Theta=(\Theta z)(\Theta z)^\dagger,
    \
    D=P-P_\Theta.
\end{equation*}
Clearly, we have
\begin{equation*}
    D^\dagger=D,\
    \operatorname{rank}(D)\leq2,\
    \operatorname{tr}(D)=0,
\end{equation*}
and
\begin{equation*}
\begin{aligned}
    P^2=|z|^2P,\ P_\Theta^2=|z|^2P_\Theta,\ \operatorname{tr}(P)=\operatorname{tr}(P_\Theta)=|z|^2,\
    \operatorname{tr}(PP_\Theta)=\operatorname{tr}(P_\Theta P)=|\langle z,\Theta z\rangle|^2.
\end{aligned}
\end{equation*}
Therefore,
\begin{equation*}
\begin{aligned}
    \operatorname{tr}(D^2)=\operatorname{tr}
    \left(P^2+P_\Theta^2-PP_\Theta-P_\Theta P\right)=2|z|^4-2|\langle z,\Theta z\rangle|^2=2\left(|z|^4-(2F+1)|A_{00}(z)|^2\right).
\end{aligned}
\end{equation*}
Since $D$ is self-adjoint, traceless and of rank
at most two, its eigenvalues, counted with
multiplicity, are
\begin{equation*}
    \lambda_1(D)=\Lambda,\
    \lambda_2(D)=-\Lambda,\
    \lambda_j(D)=0,\ 3\leq j\leq 2F+1,
\end{equation*}
where
\begin{equation*}
\begin{aligned}
    \Lambda^2=\frac12\operatorname{tr}(D^2)=|z|^4-|\langle z,\Theta z\rangle|^2=|z|^4-(2F+1)|A_{00}(z)|^2.
\end{aligned}
\end{equation*}
Consequently,
\begin{equation*}
\begin{aligned}
    \|D\|_{\mathfrak{S}_1}:=\operatorname{tr}\left((D^\dagger D)^{1/2}\right)=\sum_{j=1}^{2F+1}|\lambda_j(D)|=2\Lambda=2\sqrt{|z|^4-(2F+1)|A_{00}(z)|^2}.
\end{aligned}
\end{equation*}
For any $\omega\in\mathbb{S}^2$, set
$
    f_\omega=\omega\cdot\mathbf{f}
    =\omega_1f_x+\omega_2f_y+\omega_3f_z.
$
By the rotational covariance of the spin matrices, we have
$
    f_\omega
    =D^{(F)}(R_\omega)f_z
    D^{(F)}(R_\omega)^\dagger
$
for some $R_\omega\in SO(3)$. Since $f_\omega$ is Hermitian and unitarily
equivalent to $f_z$, we have
\[
\sigma(f_\omega)=\{-F,-F+1,\ldots,F\},
\
\|f_\omega\|_{\mathrm{op}}
=\max_{\lambda\in\sigma(f_\omega)}|\lambda|
=F.
\]
Moreover,
\begin{equation*}
\begin{aligned}
    \operatorname{tr}(f_\omega D)=\operatorname{tr}(f_\omega P)
    -\operatorname{tr}(f_\omega P_\Theta)=z^\dagger f_\omega z
    -(\Theta z)^\dagger f_\omega(\Theta z)=\omega\cdot\mathbf{S}(z)
    -\omega\cdot\mathbf{S}(\Theta z)=2\omega\cdot\mathbf{S}(z).
\end{aligned}
\end{equation*}
By the duality between the operator and trace norms, we obtain
\begin{equation*}
\begin{aligned}
    2|\mathbf{S}(z)|
    &=2\sup_{\omega\in\mathbb{S}^2}
    |\omega\cdot\mathbf{S}(z)|=\sup_{\omega\in\mathbb{S}^2}
    |\operatorname{tr}(f_\omega D)|\leq\sup_{\omega\in\mathbb{S}^2}
    \|f_\omega\|_{\mathrm{op}}\operatorname{tr}|D|\\
    &=F\operatorname{tr}|D|=2F\sqrt{|z|^4-(2F+1)|A_{00}(z)|^2}.
\end{aligned}
\end{equation*}
Squaring the preceding inequality, we obtain
\begin{equation*}
\begin{aligned}
    |\mathbf{S}(z)|^2
    &\leq F^2\bigl(|z|^4-(2F+1)|A_{00}(z)|^2\bigr)=F^2|z|^4-F^2(2F+1)|A_{00}(z)|^2.
\end{aligned}
\end{equation*}
Consequently,
\begin{equation*}
    F^2|z|^4-|\mathbf{S}(z)|^2
    \geq F^2(2F+1)|A_{00}(z)|^2
    \geq0.
\end{equation*}
This completes the proof.
\end{proof}
For later use, we introduce the nonnegative quartic
functional
\begin{equation*}
    \mathcal{D}_F(z)
    :=F^2|z|^4-|\mathbf{S}(z)|^2
    -F^2(2F+1)|A_{00}(z)|^2.
\end{equation*}
By Lemma~\ref{L2}, we have
$
    \mathcal{D}_F(z)\geq0,
    \ z\in\mathbb{C}^{2F+1}.
$
Recalling that $b=\tau_0+F^2\tau_1$, for $F\geq2$,
we obtain
\begin{equation*}
\begin{aligned}
    q(z)-b|z|^4
    &=-\tau_1
    \left(F^2|z|^4-|\mathbf{S}(z)|^2\right)
    +\sum_{J\in\mathcal{J}_F}\kappa_JW_J(z)\\
    &=-\tau_1\mathcal{D}_F(z)+
    \left[\kappa_0-F^2(2F+1)\tau_1\right]
    |A_{00}(z)|^2+
    \sum_{\substack{J\in\mathcal{J}_F\\J\geq2}}
    \kappa_JW_J(z).
\end{aligned}
\end{equation*}
Under assumption {\rm (H1)}, each term on the
right-hand side is nonnegative. Consequently,
$
    q(z)\geq b|z|^4,
$
with equality if and only if
$
    |\mathbf{S}(z)|=F|z|^2.
$

\begin{lemma}\label{L6}
Assume that either {\rm (H1)} or {\rm (H2)} holds.
Then, for any $z\in\mathbb{C}^{2F+1}$,
\begin{equation*}
    q(z)\geq b|z|^4,
   \ b:=\tau_0+F^2\tau_1=g_{2F}.
\end{equation*}
Moreover, the constant $b$ is optimal, namely,
$
    \inf_{z\in\mathbb{C}^{2F+1}\setminus\{0\}}
    \frac{q(z)}{|z|^4}
    =\min_{|z|=1}q(z)=b.
$
For any $z\neq0$, the following assertions are equivalent:
\begin{equation*}
\begin{aligned}
    q(z)=b|z|^4\Longleftrightarrow
    |\mathbf{S}(z)|=F|z|^2\Longleftrightarrow
    P_{2F}(z\otimes z)=z\otimes z\Longleftrightarrow
    z=|z|e^{i\theta}D^{(F)}(R)e_F
\end{aligned}
\end{equation*}
for some $\theta\in\mathbb{R}$ and $R\in SO(3)$.
In particular,
\begin{equation*}
    \operatorname*{arg\,min}_{|z|=1}q(z)
    =
    \left\{
    e^{i\theta}D^{(F)}(R)e_F:
    \theta\in\mathbb{R},\ R\in SO(3)
    \right\}.
\end{equation*}
\end{lemma}

\begin{proof}
For any $z\in\mathbb{C}^{2F+1}$, set
\begin{equation*}
    D(z):=F^2|z|^4-|\mathbf{S}(z)|^2,
    \
    K_F:=F^2(2F+1).
\end{equation*}
By Lemmas~\ref{L4} and \ref{L2}, we have
\begin{equation*}
\begin{aligned}
    D(z)=\sum_{r=0}^{F-1}
    (F^2-t_{2r})W_{2r}(z)=\sum_{r=0}^{F-1}
    (F-r)(2F+2r+1)W_{2r}(z)\geq K_F|A_{00}(z)|^2\geq0.
\end{aligned}
\end{equation*}
Recalling that $b=\tau_0+F^2\tau_1$, we obtain
\begin{equation*}
\begin{aligned}
    q(z)-b|z|^4=
    \tau_1\left(|\mathbf{S}(z)|^2-F^2|z|^4\right)
    +\sum_{J\in\mathcal{J}_F}\kappa_JW_J(z)=-\tau_1D(z)
    +\sum_{J\in\mathcal{J}_F}\kappa_JW_J(z).
\end{aligned}
\end{equation*}
We claim that, under either {\rm (H1)} or {\rm (H2)},
there exists a constant $C_F>0$, independent of $z$,
such that
\begin{equation*}
    q(z)-b|z|^4\geq C_F D(z).
\end{equation*}

\medskip
\noindent
\textit{Case 1. Assume that {\rm (H1)} holds.}

Suppose first that $F\geq2$. By Lemma~\ref{L2}, we have
$
    D(z)-K_F|A_{00}(z)|^2\geq0.
$
Since $W_0(z)=|A_{00}(z)|^2$, we have the following
exact decomposition:
\begin{equation*}
\begin{aligned}
    q(z)-b|z|^4
    &=-\tau_1D(z)+\kappa_0|A_{00}(z)|^2
    +\sum_{\substack{J\in\mathcal{J}_F\\J\geq2}}
    \kappa_JW_J(z)\\
    &=-\tau_1
    \left(D(z)-K_F|A_{00}(z)|^2\right)+
    \left(\kappa_0-K_F\tau_1\right)
    |A_{00}(z)|^2+
    \sum_{\substack{J\in\mathcal{J}_F\\J\geq2}}
    \kappa_JW_J(z).
\end{aligned}
\end{equation*}
By assumption {\rm (H1)}, we have
\begin{equation*}
    -\tau_1>0,\
    \kappa_0-K_F\tau_1>0,\
    \kappa_J\geq0
    \ (J\in\mathcal{J}_F,\ J\geq2).
\end{equation*}
Setting
$
    C_F^{(1)}
    :=\min\left\{
    -\tau_1,\,
    \frac{\kappa_0-K_F\tau_1}{K_F}
    \right\}>0,
$
we deduce that
\begin{equation*}
\begin{aligned}
    q(z)-b|z|^4
    &\geq C_F^{(1)}
    \left(D(z)-K_F|A_{00}(z)|^2\right)+C_F^{(1)}K_F|A_{00}(z)|^2\\
    &=C_F^{(1)}D(z)=C_F^{(1)}
    \left(F^2|z|^4-|\mathbf{S}(z)|^2\right)
    \geq0.
\end{aligned}
\end{equation*}
In particular, $q(z)=b|z|^4,$ which implies that $ D(z)=0.$ For $F=1$, since $\mathcal{J}_1=\varnothing$, we have
\begin{equation*}
\begin{aligned}
    q(z)-b|z|^4
    &=-\tau_1\left(|z|^4-|\mathbf{S}(z)|^2\right)=-\tau_1D(z)\geq0,
\end{aligned}
\end{equation*}
and the desired estimate follows with
$C_1^{(1)}=-\tau_1>0$.

\medskip
\noindent
\textit{Case 2. Assume that {\rm (H2)} holds.}
Let
$
    \mathcal{I}_F:=\{0,2,\ldots,2F-2\},
$
and set
\begin{equation*}
    g_J:=\tau_0+\tau_1t_J+\kappa_J,
    \
    \kappa_{2F-2}=\kappa_{2F}=0.
\end{equation*}
Since
$
    t_{2F}=F^2,\
    t_{2F-2}=F^2-4F+1,
$
we have
$
    g_{2F}=\tau_0+F^2\tau_1=b,\
    g_{2F-2}-b=-(4F-1)\tau_1>0,
$
and, for any $J\in\mathcal{J}_F$, we get
\begin{equation*}
\begin{aligned}
    g_J-b=\tau_1(t_J-F^2)+\kappa_J=\kappa_J-\tau_1(F^2-t_J)>0.
\end{aligned}
\end{equation*}
Consequently,
$
    d_g:=\min_{J\in\mathcal{I}_F}
    (g_J-g_{2F})>0.
$
By Lemma~\ref{L4}, we have
\begin{equation*}
\begin{aligned}
    q(z)-b|z|^4
    &=\sum_{r=0}^{F}g_{2r}W_{2r}(z)
    -g_{2F}\sum_{r=0}^{F}W_{2r}(z)=\sum_{r=0}^{F-1}
    (g_{2r}-g_{2F})W_{2r}(z)\\
    &\geq d_g\sum_{r=0}^{F-1}W_{2r}(z)=d_g\|(I-P_{2F})(z\otimes z)\|^2.
\end{aligned}
\end{equation*}
On the other hand, for $r=0,\ldots,F-1$, we have
$
4F-1\leq F^2-t_{2r}\leq F(2F+1).
$
It follows that
\begin{equation*}
\begin{aligned}
    D(z)
    &=\sum_{r=0}^{F-1}
    (F^2-t_{2r})W_{2r}(z)\leq F(2F+1)
    \sum_{r=0}^{F-1}W_{2r}(z)=F(2F+1)
    \|(I-P_{2F})(z\otimes z)\|^2.
\end{aligned}
\end{equation*}
Therefore,
\begin{equation*}
\begin{aligned}
    q(z)-b|z|^4
    \geq\frac{d_g}{F(2F+1)}D(z)=\frac{d_g}{F(2F+1)}
    \left(F^2|z|^4-|\mathbf{S}(z)|^2\right)
    \geq0.
\end{aligned}
\end{equation*}
This proves the claim with
$
    C_F^{(2)}=\frac{d_g}{F(2F+1)}>0.
$
Combining the preceding estimates, we conclude that
\begin{equation*}
\begin{aligned}
    q(z)-b|z|^4\geq C_F
    \left(F^2|z|^4-|\mathbf{S}(z)|^2\right)\geq C_F(4F-1)
    \|(I-P_{2F})(z\otimes z)\|^2\geq0,
\end{aligned}
\end{equation*}
where $C_F>0$ depends only on $F$ and the interaction
coefficients. Suppose that $z\neq0$ and $q(z)=b|z|^4$. Then
$
    F^2|z|^4-|\mathbf{S}(z)|^2=0.
$
By Lemma~\ref{L1}, there exist $\theta\in\mathbb{R}$
and $R\in SO(3)$ such that
$
    z=|z|e^{i\theta}D^{(F)}(R)e_F.
$
Conversely, if
$
    z=|z|e^{i\theta}D^{(F)}(R)e_F,
$
then Lemma~\ref{L1} yields
\begin{equation*}
    |\mathbf{S}(z)|^2=F^2|z|^4,
    \
    W_J(z)=0,\ J\in\mathcal{I}_F,
\end{equation*}
and hence
\begin{equation*}
\begin{aligned}
    q(z)
    &=\tau_0|z|^4+\tau_1|\mathbf{S}(z)|^2
    +\sum_{J\in\mathcal{J}_F}\kappa_JW_J(z)=(\tau_0+F^2\tau_1)|z|^4=b|z|^4.
\end{aligned}
\end{equation*}
Consequently,
\begin{equation*}
\begin{aligned}
    q(z)=b|z|^4\Longleftrightarrow
    |\mathbf{S}(z)|=F|z|^2\Longleftrightarrow
    P_{2F}(z\otimes z)=z\otimes z\Longleftrightarrow
    z=|z|e^{i\theta}D^{(F)}(R)e_F.
\end{aligned}
\end{equation*}
Finally, since $|e_F|=1$ and $q(e_F)=b$, we obtain
\begin{equation*}
    \inf_{z\in\mathbb{C}^{2F+1}\setminus\{0\}}
    \frac{q(z)}{|z|^4}
    =\min_{|z|=1}q(z)
    =q(e_F)=b.
\end{equation*}
In particular,
\begin{equation*}
    \operatorname*{arg\,min}_{|z|=1}q(z)
    =
    \left\{
    e^{i\theta}D^{(F)}(R)e_F:
    \theta\in\mathbb{R},\ R\in SO(3)
    \right\}.
\end{equation*}
This completes the proof.
\end{proof}
\begin{remark}
Under either {\rm (H1)} or {\rm (H2)}, there exist
constants $0<C_1\leq C_2<\infty$, depending only
on $F$ and the interaction coefficients, such that
\begin{equation*}
\begin{aligned}
    C_1\left(F^2|z|^4-|\mathbf{S}(z)|^2\right)
    &\leq q(z)-b|z|^4\leq C_2
    \left(F^2|z|^4-|\mathbf{S}(z)|^2\right)
\end{aligned}
\end{equation*}
for all $z\in\mathbb{C}^{2F+1}$.
Indeed, the lower bound follows from the preceding
proof. For the upper bound, by Lemma~\ref{L4}, we have
\begin{equation*}
\begin{aligned}
    q(z)-b|z|^4
    &=\sum_{r=0}^{F-1}
    (g_{2r}-b)W_{2r}(z)\leq\sum_{r=0}^{F-1}
    |g_{2r}-b|W_{2r}(z)\\
    &\leq
    \max_{0\leq r\leq F-1}
    \frac{|g_{2r}-b|}{F^2-t_{2r}}
    \sum_{r=0}^{F-1}
    (F^2-t_{2r})W_{2r}(z)\\
    &= \max_{0\leq r\leq F-1}
    \frac{|g_{2r}-b|}{F^2-t_{2r}}
    \left(F^2|z|^4-|\mathbf{S}(z)|^2\right).
\end{aligned}
\end{equation*}
Consequently,
\begin{equation*}
    q(z)-b|z|^4
    \asymp F^2|z|^4-|\mathbf{S}(z)|^2
    \asymp\|(I-P_{2F})(z\otimes z)\|^2.
\end{equation*}
\end{remark}
\begin{corollary}
Let $p\in(0,1)$ and set
$
    z=z(p)=(z_F,z_{F-1},\ldots,z_{-F})^T,
$
where
\begin{equation*}
    z_m=\sqrt{\binom{2F}{F+m}}\,
    p^{\frac{F+m}{2}}(1-p)^{\frac{F-m}{2}},
    \ -F\leq m\leq F.
\end{equation*}
Then
$
    |z|=1,\ z_m>0,
    \ -F\leq m\leq F,
$
and
\begin{equation*}
\begin{aligned}
    z^Tf_xz=2F\sqrt{p(1-p)},\ z^\dagger f_yz=0,\ z^Tf_zz=F(2p-1).
\end{aligned}
\end{equation*}
Moreover,
$
    |\mathbf{S}(z)|=F,\
    P_{2F}(z\otimes z)=z\otimes z,
$
and
\begin{equation*}
    A_{Ja}(z)=0,\
    J=0,2,\ldots,2F-2,\ -J\leq a\leq J.
\end{equation*}
In particular, for arbitrary interaction coefficients,
\begin{equation*}
    q(z)=b,\
    \mathcal{N}(z)=bz,
    \ b=\tau_0+F^2\tau_1.
\end{equation*}
\end{corollary}

\begin{proof}
By the binomial theorem, we have
\begin{equation*}
\begin{aligned}
    |z|^2=\sum_{m=-F}^{F}
    \binom{2F}{F+m}p^{F+m}(1-p)^{F-m}=\sum_{j=0}^{2F}
    \binom{2F}{j}p^j(1-p)^{2F-j}=(p+1-p)^{2F}=1.
\end{aligned}
\end{equation*}
Moreover,
\begin{equation*}
\begin{aligned}
    z^Tf_zz
    &=\sum_{m=-F}^{F}mz_m^2=\sum_{j=0}^{2F}
    (j-F)\binom{2F}{j}p^j(1-p)^{2F-j}\\
    &=2Fp\sum_{j=1}^{2F}
    \binom{2F-1}{j-1}p^{j-1}(1-p)^{2F-j}-F=2Fp-F=F(2p-1).
\end{aligned}
\end{equation*}
For $-F\leq m\leq F-1$, we have
\begin{equation*}
\begin{aligned}
    \frac{z_{m+1}}{z_m}=\left(
    \frac{\binom{2F}{F+m+1}}
    {\binom{2F}{F+m}}
    \right)^{\frac12}
    \left(\frac{p}{1-p}\right)^{\frac12}=\left(\frac{F-m}{F+m+1}\right)^{\frac12}
    \left(\frac{p}{1-p}\right)^{\frac12}.
\end{aligned}
\end{equation*}
Consequently,
\begin{equation*}
\begin{aligned}
    \nu_mz_{m+1}=(F-m)\sqrt{\frac{p}{1-p}}\,z_m,\ \nu_{m-1}z_{m-1}=(F+m)\sqrt{\frac{1-p}{p}}\,z_m,
\end{aligned}
\end{equation*}
where $\nu_m=\sqrt{(F-m)(F+m+1)}$.
It follows that
\begin{equation*}
\begin{aligned}
    z^Tf_xz&=\sum_{m=-F}^{F-1}\nu_mz_mz_{m+1}=\sqrt{\frac{p}{1-p}}
    \sum_{m=-F}^{F}(F-m)z_m^2\\
    &=\sqrt{\frac{p}{1-p}}
    \left(F|z|^2-z^Tf_zz\right)=\sqrt{\frac{p}{1-p}}
    \left(F-F(2p-1)\right)=2F\sqrt{p(1-p)}.
\end{aligned}
\end{equation*}
Since $z\in\mathbb{R}^{2F+1}$ and $f_y^T=-f_y$, we have
$
    z^\dagger f_yz=z^Tf_yz
    =z^Tf_y^Tz=-z^Tf_yz=0.
$
Hence,
\begin{equation*}
\begin{aligned}
    |\mathbf{S}(z)|^2=\sum_{j=x,y,z}|z^\dagger f_jz|^2=4F^2p(1-p)+F^2(2p-1)^2=F^2.
\end{aligned}
\end{equation*}
Setting
$
    \omega=
    \left(2\sqrt{p(1-p)},0,2p-1\right)^T,
$
we obtain
$
    |\omega|=1,\
    \mathbf{S}(z)=F\omega.
$
Furthermore,
\begin{equation*}
\begin{aligned}
    (f_xz)_m
    &=\frac12
    \left(\nu_{m-1}z_{m-1}+\nu_mz_{m+1}\right)\\
    &=\frac12\left[
    (F+m)\sqrt{\frac{1-p}{p}}
    +(F-m)\sqrt{\frac{p}{1-p}}
    \right]z_m=\frac{F-m(2p-1)}
    {2\sqrt{p(1-p)}}z_m.
\end{aligned}
\end{equation*}
Therefore,
\begin{equation*}
\begin{aligned}
    ((\omega\cdot\mathbf{f})z)_m
    &=2\sqrt{p(1-p)}(f_xz)_m
    +(2p-1)(f_zz)_m=\left[F-m(2p-1)+m(2p-1)\right]z_m=Fz_m.
\end{aligned}
\end{equation*}
In particular,
$
    (\omega\cdot\mathbf{f})z=Fz,
    \
    \sum_{j=x,y,z}S_j(z)f_jz=F^2z.
$
By Lemma~\ref{L4}, we have
\begin{equation*}
\begin{aligned}
    0
    &=F^2|z|^4-|\mathbf{S}(z)|^2=\sum_{r=0}^{F-1}
    (F^2-t_{2r})W_{2r}(z)=\sum_{r=0}^{F-1}
    (F-r)(2F+2r+1)
    \sum_{a=-2r}^{2r}|A_{2r,a}(z)|^2.
\end{aligned}
\end{equation*}
Since
\begin{equation*}
    (F-r)(2F+2r+1)>0,
    \ r=0,\ldots,F-1,
\end{equation*}
we deduce that
\begin{equation*}
    A_{Ja}(z)=0,\
    J=0,2,\ldots,2F-2,\ -J\leq a\leq J,
\end{equation*}
and hence
$
    P_{2F}(z\otimes z)=z\otimes z.
$
Finally, by \eqref{E2}, we have
\begin{equation*}
\begin{aligned}
    q(z)
    &=\tau_0|z|^4+\tau_1|\mathbf{S}(z)|^2
    +\sum_{J\in\mathcal{J}_F}\kappa_J
    \sum_{a=-J}^{J}|A_{Ja}(z)|^2=\tau_0+F^2\tau_1=b,
\end{aligned}
\end{equation*}
and
\begin{equation*}
\begin{aligned}
    \mathcal{N}(z)&=\frac14\nabla q(z)=\tau_0|z|^2z
    +\tau_1\sum_{j=x,z}S_j(z)f_jz\quad+\sum_{J\in\mathcal{J}_F}
    \kappa_J\sum_{a=-J}^{J}
    A_{Ja}(z)C_{Ja}z\\
    &=\tau_0z+\tau_1F(\omega\cdot\mathbf{f})z=\tau_0z+\tau_1F^2z=(\tau_0+F^2\tau_1)z=bz.
\end{aligned}
\end{equation*}
This completes the proof.
\end{proof}

\begin{proposition}
Let $X=H_V^n$ be regarded as a real Hilbert space.
For $N>0$ and $|M|\leq FN$, define
$
G=(G_0,G_1):X\longrightarrow\mathbb R^2,
$
where
\[
\begin{aligned}
G_0(\Phi)
:=\int_{\mathbb R^2}|\Phi|^2
=\sum_{m=-F}^{F}\|\varphi_m\|_2^2,\ G_1(\Phi):=\int_{\mathbb R^2}\Phi^\dagger f_z\Phi
=\sum_{m=-F}^{F}m\|\varphi_m\|_2^2,
\end{aligned}
\]
and set
\[
\mathcal A_{N,M}
:=G^{-1}(\{(N,M)\})
=\{\Phi\in X:G_0(\Phi)=N,\ G_1(\Phi)=M\}.
\]
Then the following assertions hold.

\medskip
\noindent
{\rm (i)}
One has
$
E_F\in C^\infty(X,\mathbb R),
\
G\in C^\infty(X,\mathbb R^2),
$
with
$
DG(\Phi)[h]
=2\begin{pmatrix}
\displaystyle
\operatorname{Re}\int_{\mathbb R^2}h^\dagger\Phi\\[6pt]
\displaystyle
\operatorname{Re}\int_{\mathbb R^2}h^\dagger f_z\Phi
\end{pmatrix},
\ h\in X.
$
For every $\Phi\in\mathcal A_{N,M}$, let
\[
\begin{aligned}
\Delta_\Phi
&:=\det
\begin{pmatrix}
N&M\\
M&\|f_z\Phi\|_2^2
\end{pmatrix}=N\|f_z\Phi\|_2^2-M^2=N\left\|
\left(f_z-\frac{M}{N}I_n\right)\Phi
\right\|_2^2\\
&=N\sum_{m=-F}^{F}
\left(m-\frac{M}{N}\right)^2
\|\varphi_m\|_2^2=\sum_{-F\leq m<\ell\leq F}
(m-\ell)^2
\|\varphi_m\|_2^2\|\varphi_\ell\|_2^2.
\end{aligned}
\]
Then
\[
\begin{aligned}
\operatorname{rank}DG(\Phi)=2
\ \Longleftrightarrow\
\Delta_\Phi>0\
\ \Longleftrightarrow\
\exists\,m,\ell\in\mathcal M_F,\
m\neq\ell,\
\|\varphi_m\|_2\|\varphi_\ell\|_2>0.
\end{aligned}
\]
Moreover,
$
\operatorname{rank}DG(\Phi)=1
\ \Longleftrightarrow\
\Phi=ue_{m_0}
$
for some $m_0\in\mathcal M_F$ and $u\in H_V$ satisfying
$$
\|u\|_2^2=N,
\ M=m_0N.
$$

\medskip
\noindent
{\rm (ii)}
If $\Delta_\Phi>0$, then $\mathcal A_{N,M}$ is locally
a $C^\infty$ submanifold of $X$ of codimension two, with
\[
\begin{aligned}
T_\Phi\mathcal A_{N,M}=\ker DG(\Phi)=\ker G_0'(\Phi)\cap\ker G_1'(\Phi)=\left\{
h\in X:
\begin{array}{l}
\displaystyle
\operatorname{Re}\int_{\mathbb R^2}
h^\dagger\Phi=0,\\[5pt]
\displaystyle
\operatorname{Re}\int_{\mathbb R^2}
h^\dagger f_z\Phi=0
\end{array}
\right\}.
\end{aligned}
\]
In particular,
$
\big(T_\Phi\mathcal A_{N,M}\big)^\perp
=\operatorname{Ran}DG(\Phi)^*
=\operatorname{span}_{\mathbb R}
\{G_0'(\Phi),G_1'(\Phi)\}
\subset X^*,
$
where $(T_\Phi\mathcal A_{N,M})^\perp$ denotes the
annihilator of $T_\Phi\mathcal A_{N,M}$ in $X^*$.

\medskip
\noindent
{\rm (iii)}
Let $\Phi\in\mathcal A_{N,M}$ satisfy $\Delta_\Phi>0$.
Then
$
\left(E_F|_{\mathcal A_{N,M}}\right)'(\Phi)=0
$
if and only if there exists a unique pair
$(\lambda,\mu)\in\mathbb R^2$ such that
$
E_F'(\Phi)
+\frac{\lambda}{2}G_0'(\Phi)
+\frac{\mu}{2}G_1'(\Phi)=0
\ \text{in }X^*.
$
Equivalently, $\Phi$ satisfies
\[
\begin{aligned}
-\Delta\Phi
&+\big[(V+\lambda+\tau_0\rho^2)I_n+\mu f_z\big]\Phi+\tau_1\sum_{j\in\{x,y,z\}}S_jf_j\Phi+\sum_{J\in\mathcal J_F}\kappa_J
\sum_{a=-J}^{J}v_{Ja}v_{Ja}^\dagger\Phi
=0
\ \text{in }X^*,
\end{aligned}
\]
where
\[
\begin{gathered}
\rho^2=\Phi^\dagger\Phi,
\
S_j=\Phi^\dagger f_j\Phi,
\
A_{Ja}=\Phi^TC_{Ja}\Phi,\
v_{Ja}=C_{Ja}\overline{\Phi},
\
v_{Ja}^\dagger\Phi=A_{Ja},\
v_{Ja}v_{Ja}^\dagger\Phi
=A_{Ja}C_{Ja}\overline{\Phi}.
\end{gathered}
\]
More precisely, setting
$
\begin{aligned}
B_{\mathbb C}(\Phi)
&:=\tau_0\rho^2I_n
+\tau_1\sum_{j\in\{x,y,z\}}S_jf_j+\sum_{J\in\mathcal J_F}\kappa_J
\sum_{a=-J}^{J}v_{Ja}v_{Ja}^\dagger,
\end{aligned}
$
one has
\[
\begin{gathered}
B_{\mathbb C}(\Phi)^\dagger=B_{\mathbb C}(\Phi),
\
\Phi^\dagger B_{\mathbb C}(\Phi)\Phi=q(\Phi),\ \mathcal N(\Phi)=B_{\mathbb C}(\Phi)\Phi.
\end{gathered}
\]
The constrained Euler--Lagrange system admits the
equivalent matrix formulation
\[
\begin{cases}
\big[-\Delta I_n+(V+\lambda)I_n
+\mu f_z+B_{\mathbb C}(\Phi)\big]\Phi=0
&\text{in }X^*,\\[4pt]
\displaystyle\int_{\mathbb R^2}|\Phi|^2=N,\
\displaystyle\int_{\mathbb R^2}\Phi^\dagger f_z\Phi=M.
\end{cases}
\]
Its weak formulation is given by
\[
\begin{aligned}
&\int_{\mathbb R^2}
\sum_{i=1}^{2}
(\partial_i h)^\dagger\partial_i\Phi+\int_{\mathbb R^2}
h^\dagger\big[
(V+\lambda)I_n+\mu f_z+B_{\mathbb C}(\Phi)
\big]\Phi=0,
\ h\in X.
\end{aligned}
\]

\medskip
\noindent
{\rm (iv)}
The pair $(\lambda,\mu)$ is uniquely determined by
\[
\begin{pmatrix}
N&M\\
M&\|f_z\Phi\|_2^2
\end{pmatrix}
\begin{pmatrix}
\lambda\\
\mu
\end{pmatrix}
=-
\begin{pmatrix}
\langle E_F'(\Phi),\Phi\rangle_{X^*,X}\\
\langle E_F'(\Phi),f_z\Phi\rangle_{X^*,X}
\end{pmatrix}.
\]
In particular,
\[
\begin{aligned}
\lambda
&=\frac{1}{\Delta_\Phi}
\Big(
M\langle E_F'(\Phi),f_z\Phi\rangle_{X^*,X}-\|f_z\Phi\|_2^2
\langle E_F'(\Phi),\Phi\rangle_{X^*,X}
\Big),\\
\mu
&=\frac{1}{\Delta_\Phi}
\Big(
M\langle E_F'(\Phi),\Phi\rangle_{X^*,X}-N\langle E_F'(\Phi),f_z\Phi\rangle_{X^*,X}
\Big).
\end{aligned}
\]
Furthermore,
\[
\begin{aligned}
-\lambda N-\mu M=\langle E_F'(\Phi),\Phi\rangle_{X^*,X}=\int_{\mathbb R^2}
\big(|\nabla\Phi|^2+V|\Phi|^2\big)
+\int_{\mathbb R^2}q(\Phi)=2E_F(\Phi)
+\frac12\int_{\mathbb R^2}q(\Phi).
\end{aligned}
\]
\end{proposition}
\begin{proof}
We first establish the real Fr\'echet differentiability of
the energy functional. Recall that
\[
E_F(\Phi)
=\frac12\int_{\mathbb R^2}
 \big(|\nabla\Phi|^2+V|\Phi|^2\big)
+\frac14\int_{\mathbb R^2}q(\Phi),
\]
where
\[
\begin{aligned}
q(\Phi)
&=\tau_0|\Phi|^4
+\tau_1|\mathbf S(\Phi)|^2
+\sum_{J\in\mathcal J_F}\kappa_JW_J(\Phi),\
|\mathbf S(\Phi)|^2\\
&=\sum_{j\in\{x,y,z\}}
  (\Phi^\dagger f_j\Phi)^2,\
W_J(\Phi)
=\sum_{a=-J}^{J}
  |\Phi^TC_{Ja}\Phi|^2.
\end{aligned}
\]
By the continuous embedding, we have
\[
X\hookrightarrow H^1(\mathbb R^2;\mathbb C^n)
\hookrightarrow L^r(\mathbb R^2;\mathbb C^n),
\ 2\leq r<\infty,
\]
and the finite-dimensional estimates
\[
\begin{aligned}
|\mathbf S(z)|&\leq F|z|^2,\ |A_{Ja}(z)|&\leq \|C_{Ja}\|_{\mathrm{op}}|z|^2,\ |q(z)|\leq C|z|^4,
\end{aligned}
\ z\in\mathbb C^n,
\]
we obtain
\[
\left|\int_{\mathbb R^2}q(\Phi)\right|
\leq C\|\Phi\|_4^4
\leq C\|\Phi\|_X^4.
\]
Consequently, $\Phi\mapsto\int_{\mathbb R^2}q(\Phi)$
is a continuous homogeneous polynomial of degree four
on the underlying real Hilbert space $X$. In particular,
$
E_F\in C^\infty(X,\mathbb R),
\
G\in C^\infty(X,\mathbb R^2).
$
For arbitrary $\Phi,h\in X$ and $t\in\mathbb R$,
the identities $f_j^\dagger=f_j$ and
$C_{Ja}^T=C_{Ja}\in\mathbb R^{n\times n}$ yield that
\[
\begin{aligned}
|\Phi+th|^2
&=|\Phi|^2
+2t\operatorname{Re}(h^\dagger\Phi)
+t^2|h|^2,\\
S_j(\Phi+th)
&=S_j(\Phi)
+2t\operatorname{Re}(h^\dagger f_j\Phi)
+t^2S_j(h),\\
A_{Ja}(\Phi+th)
&=A_{Ja}(\Phi)
+2t h^TC_{Ja}\Phi
+t^2A_{Ja}(h).
\end{aligned}
\]
It follows that
\[
\begin{aligned}
D(\rho^2)(\Phi)[h]=2\operatorname{Re}(h^\dagger\Phi),\
DS_j(\Phi)[h]=2\operatorname{Re}(h^\dagger f_j\Phi),\
DA_{Ja}(\Phi)[h]=2h^TC_{Ja}\Phi.
\end{aligned}
\]
Hence
\[
\begin{aligned}
\frac14D(\rho^4)(\Phi)[h]=\rho^2\operatorname{Re}(h^\dagger\Phi),\
\frac14D(|\mathbf S|^2)(\Phi)[h]=\sum_{j\in\{x,y,z\}}
S_j\operatorname{Re}(h^\dagger f_j\Phi).
\end{aligned}
\]
Furthermore,
\[
\begin{aligned}
\frac14D(|A_{Ja}|^2)(\Phi)[h]
&=\frac12\operatorname{Re}
 \big(\overline{A_{Ja}}\,DA_{Ja}(\Phi)[h]\big)=\operatorname{Re}
 \big(\overline{A_{Ja}}\,h^TC_{Ja}\Phi\big)\\
 &=\operatorname{Re}
 \big(A_{Ja}h^\dagger C_{Ja}\overline{\Phi}\big)=\operatorname{Re}
 \big(h^\dagger A_{Ja}C_{Ja}\overline{\Phi}\big).
\end{aligned}
\]
Thus
$
\frac14DW_J(\Phi)[h]
=\operatorname{Re}\left(
h^\dagger\sum_{a=-J}^{J}
A_{Ja}C_{Ja}\overline{\Phi}
\right).
$
Setting $v_{Ja}=C_{Ja}\overline{\Phi}$, we have
\[
\begin{aligned}
v_{Ja}^\dagger\Phi=(C_{Ja}\overline{\Phi})^\dagger\Phi=\Phi^TC_{Ja}^T\Phi=\Phi^TC_{Ja}\Phi=A_{Ja},
\end{aligned}
\]
and therefore
$
v_{Ja}v_{Ja}^\dagger\Phi
=A_{Ja}C_{Ja}\overline{\Phi}.
$
Moreover,
$
(v_{Ja}v_{Ja}^\dagger)^\dagger
=v_{Ja}v_{Ja}^\dagger,\ \xi^\dagger v_{Ja}v_{Ja}^\dagger\xi
=|v_{Ja}^\dagger\xi|^2\geq0,
\ \xi\in\mathbb C^n.
$
In particular,
$
B_{\mathbb C}(\Phi)^\dagger
=B_{\mathbb C}(\Phi),
\
\Phi^\dagger B_{\mathbb C}(\Phi)\Phi
=q(\Phi).
$
Combining the preceding identities gives
\[
\begin{aligned}
\frac14Dq(\Phi)[h]
&=\tau_0\rho^2\operatorname{Re}(h^\dagger\Phi)+\tau_1\sum_{j\in\{x,y,z\}}
S_j\operatorname{Re}(h^\dagger f_j\Phi)\\
&\quad+\sum_{J\in\mathcal J_F}\kappa_J
\sum_{a=-J}^{J}
\operatorname{Re}
\big(h^\dagger A_{Ja}C_{Ja}\overline{\Phi}\big)=\operatorname{Re}
\big(h^\dagger B_{\mathbb C}(\Phi)\Phi\big).
\end{aligned}
\]
Define
$
\mathcal N(\Phi)=B_{\mathbb C}(\Phi)\Phi.
$
The homogeneity of $\mathcal N$ implies
\[
\begin{aligned}
|\mathcal N(z)|\leq C|z|^3,\ |\mathcal N(z)-\mathcal N(w)| \ \leq C(|z|^2+|w|^2)|z-w|,\ z,w\in\mathbb C^n.
\end{aligned}
\]
By H\"older's inequality, we have
\[
\begin{aligned}
\|\mathcal N(\Phi)\|_{4/3}
&\leq C\|\Phi\|_4^3
\leq C\|\Phi\|_X^3,\\
\|\mathcal N(\Phi)-\mathcal N(\Psi)\|_{4/3}
&\leq C\big(\|\Phi\|_4^2+\|\Psi\|_4^2\big)
\|\Phi-\Psi\|_4\leq C\big(\|\Phi\|_X^2+\|\Psi\|_X^2\big)
\|\Phi-\Psi\|_X.
\end{aligned}
\]
Since
$
L^{4/3}(\mathbb R^2;\mathbb C^n)
\hookrightarrow X^*,
$
it follows that
$
\mathcal N\in C_{\mathrm{loc}}^{0,1}(X,X^*).
$
On the other hand, the quartic structure of $q$ yields
the pointwise remainder estimate
\[
\begin{aligned}
\big|q(\Phi+h)-q(\Phi)-Dq(\Phi)[h]\big|\leq C\big(
|\Phi|^2|h|^2+|\Phi||h|^3+|h|^4
\big).
\end{aligned}
\]
Consequently,
\[
\begin{aligned}
&\left|
\int_{\mathbb R^2}
\big(q(\Phi+h)-q(\Phi)-Dq(\Phi)[h]\big)
\right|\leq C\big(
\|\Phi\|_4^2\|h\|_4^2
+\|\Phi\|_4\|h\|_4^3
+\|h\|_4^4
\big)\\
&\qquad\leq C\big(\|\Phi\|_X+\|h\|_X\big)^2
\|h\|_X^2=o(\|h\|_X)
\ \text{as }\|h\|_X\to0.
\end{aligned}
\]
We thus obtain
\[
\begin{aligned}
\langle E_F'(\Phi),h\rangle_{X^*,X}
&=\operatorname{Re}\int_{\mathbb R^2}
\left\{
\sum_{i=1}^{2}
(\partial_i h)^\dagger\partial_i\Phi
+Vh^\dagger\Phi
\right\}+\operatorname{Re}\int_{\mathbb R^2}
h^\dagger\mathcal N(\Phi).
\end{aligned}
\]
Equivalently,
\[
\begin{aligned}
\langle E_F'(\Phi),h\rangle_{X^*,X}
&=\operatorname{Re}\int_{\mathbb R^2}
\left\{
\sum_{i=1}^{2}
(\partial_i h)^\dagger\partial_i\Phi
+(V+\tau_0\rho^2)h^\dagger\Phi
\right\}\\
&\quad+\tau_1\operatorname{Re}
\int_{\mathbb R^2}
\sum_{j\in\{x,y,z\}}
S_jh^\dagger f_j\Phi+\sum_{J\in\mathcal J_F}\kappa_J
\operatorname{Re}\int_{\mathbb R^2}
\sum_{a=-J}^{J}
A_{Ja}h^\dagger C_{Ja}\overline{\Phi}.
\end{aligned}
\]
In particular,
$
E_F'(\Phi)
=(-\Delta+V)\Phi+\mathcal N(\Phi)
\ \text{in }X^*.
$
We next characterize the regular points of the constraint
mapping $G$. For every $h\in X$, we have
\[
\begin{aligned}
\frac12\langle G_0'(\Phi),h\rangle_{X^*,X}
&=\operatorname{Re}\int_{\mathbb R^2}h^\dagger\Phi,\ \frac12\langle G_1'(\Phi),h\rangle_{X^*,X}=\operatorname{Re}\int_{\mathbb R^2}
h^\dagger f_z\Phi.
\end{aligned}
\]
Hence, for $(a,b)\in\mathbb R^2$, we have
\[
\begin{aligned}
&\frac12
\langle aG_0'(\Phi)+bG_1'(\Phi),h\rangle_{X^*,X}=\operatorname{Re}\int_{\mathbb R^2}
h^\dagger(aI_n+bf_z)\Phi=\sum_{m=-F}^{F}(a+bm)
\operatorname{Re}\int_{\mathbb R^2}
\overline{h_m}\varphi_m.
\end{aligned}
\]
Taking $h=(aI_n+bf_z)\Phi$ gives
\[
\begin{aligned}
&\frac12
\langle aG_0'(\Phi)+bG_1'(\Phi),
(aI_n+bf_z)\Phi\rangle_{X^*,X}=\|(aI_n+bf_z)\Phi\|_2^2\\
&\qquad=\sum_{m=-F}^{F}(a+bm)^2
\|\varphi_m\|_2^2=a^2N+2abM+b^2\|f_z\Phi\|_2^2.
\end{aligned}
\]
It follows that
\[
\begin{aligned}
\operatorname{rank}DG(\Phi)<2
\Longleftrightarrow&
\exists\,(a,b)\in\mathbb R^2\setminus\{(0,0)\}
\text{ such that}\ (aI_n+bf_z)\Phi=0
\ \text{a.e. in }\mathbb R^2.
\end{aligned}
\]
Since $\|\Phi\|_2^2=N>0$, necessarily $b\neq0$.
Therefore,
$
(a+bm)\varphi_m=0,
\ m\in\mathcal M_F,
$
which implies that
\[
\begin{gathered}
m_0=-\frac ab\in\mathcal M_F,
\
\varphi_m\equiv0
\ \text{for all }m\neq m_0,\
\Phi=ue_{m_0},
\
\|u\|_2^2=N,
\
M=m_0N.
\end{gathered}
\]
Conversely, if $\Phi=ue_{m_0}$, then
$
f_z\Phi=m_0\Phi,
\
G_1'(\Phi)=m_0G_0'(\Phi),
$
and hence
$
\operatorname{rank}DG(\Phi)=1.
$
Alternatively, consider the Gram matrix
\[
\mathcal G_\Phi
=
\begin{pmatrix}
\|\Phi\|_2^2 &
\displaystyle\int_{\mathbb R^2}\Phi^\dagger f_z\Phi\\[4pt]
\displaystyle\int_{\mathbb R^2}\Phi^\dagger f_z\Phi &
\|f_z\Phi\|_2^2
\end{pmatrix}
=
\begin{pmatrix}
N&M\\
M&\|f_z\Phi\|_2^2
\end{pmatrix}.
\]
Writing $\eta=M/N$, we obtain
\[
\begin{aligned}
\Delta_\Phi&=\det\mathcal G_\Phi=N\|f_z\Phi\|_2^2-M^2=N\sum_{m=-F}^{F}m^2\|\varphi_m\|_2^2
-\left(\sum_{m=-F}^{F}m\|\varphi_m\|_2^2\right)^2\\
&=N\|(f_z-\eta I_n)\Phi\|_2^2=N\sum_{m=-F}^{F}(m-\eta)^2
\|\varphi_m\|_2^2\\
&=\frac12\sum_{m,\ell=-F}^{F}
(m-\ell)^2\|\varphi_m\|_2^2\|\varphi_\ell\|_2^2=\sum_{-F\leq m<\ell\leq F}
(m-\ell)^2\|\varphi_m\|_2^2\|\varphi_\ell\|_2^2
\geq0.
\end{aligned}
\]
Consequently,
\[
\begin{aligned}
\operatorname{rank}DG(\Phi)=2
& \Longleftrightarrow\
\Delta_\Phi>0
\ \Longleftrightarrow\
\dim_{\mathbb R}\operatorname{span}_{\mathbb R}
\{\Phi,f_z\Phi\}=2\\
&\Longleftrightarrow
\exists\,m,\ell\in\mathcal M_F,\
m\neq\ell,
\|\varphi_m\|_2\|\varphi_\ell\|_2>0.
\end{aligned}
\]
Suppose now that $\operatorname{rank}DG(\Phi)=2$.
By the implicit function theorem,
$\mathcal A_{N,M}$ is a smooth submanifold of $X$
of codimension two in a neighborhood of $\Phi$, with
\[
\begin{aligned}
T_\Phi\mathcal A_{N,M}=\ker DG(\Phi)=\ker G_0'(\Phi)\cap\ker G_1'(\Phi)=\left\{
h\in X:
\begin{array}{l}
\displaystyle
\operatorname{Re}\int_{\mathbb R^2}h^\dagger\Phi=0,\\[5pt]
\displaystyle
\operatorname{Re}\int_{\mathbb R^2}
h^\dagger f_z\Phi=0
\end{array}
\right\}.
\end{aligned}
\]
Since $\Phi$ is a constrained critical point, we have
$
\langle E_F'(\Phi),h\rangle_{X^*,X}=0,
\ h\in T_\Phi\mathcal A_{N,M}.
$
Thus
\[
\begin{aligned}
E_F'(\Phi)\in\big(\ker DG(\Phi)\big)^\perp=\operatorname{Ran}DG(\Phi)^*=\operatorname{span}_{\mathbb R}
\{G_0'(\Phi),G_1'(\Phi)\},
\end{aligned}
\]
where $(\ker DG(\Phi))^\perp$ denotes the annihilator
of $\ker DG(\Phi)$ in $X^*$.
The Lagrange multiplier theorem yields a unique pair
$(\lambda,\mu)\in\mathbb R^2$ satisfying
$
E_F'(\Phi)
+\frac{\lambda}{2}G_0'(\Phi)
+\frac{\mu}{2}G_1'(\Phi)=0
\ \text{in }X^*.
$
More precisely, define
\[
\mathcal L(\Phi,\lambda,\mu)
=E_F(\Phi)
+\frac{\lambda}{2}\big(G_0(\Phi)-N\big)
+\frac{\mu}{2}\big(G_1(\Phi)-M\big).
\]
Then
\[
\begin{cases}
D_\Phi\mathcal L(\Phi,\lambda,\mu)=0
\ \text{in }X^*,\\
\partial_\lambda\mathcal L(\Phi,\lambda,\mu)=0,\\
\partial_\mu\mathcal L(\Phi,\lambda,\mu)=0.
\end{cases}
\]
In particular, for every $h\in X$, we have
\[
\begin{aligned}
0=D_\Phi\mathcal L(\Phi,\lambda,\mu)[h]=\operatorname{Re}\int_{\mathbb R^2}
\left\{
\sum_{i=1}^{2}
(\partial_i h)^\dagger\partial_i\Phi
+(V+\lambda)h^\dagger\Phi
\right\}+\operatorname{Re}\int_{\mathbb R^2}
h^\dagger\big[\mu f_z+B_{\mathbb C}(\Phi)\big]\Phi.
\end{aligned}
\]
Since $h,ih\in X$, testing successively with $h$ and $ih$
gives that
\[
\begin{aligned}
&\int_{\mathbb R^2}
\sum_{i=1}^{2}
(\partial_i h)^\dagger\partial_i\Phi+\int_{\mathbb R^2}
h^\dagger\big[
(V+\lambda)I_n+\mu f_z+B_{\mathbb C}(\Phi)
\big]\Phi=0,
\ h\in X.
\end{aligned}
\]
Equivalently,
$
-\Delta\Phi+
\big[(V+\lambda)I_n+\mu f_z
+B_{\mathbb C}(\Phi)\big]\Phi=0
\ \text{in }X^*.
$
Expanding $B_{\mathbb C}(\Phi)$, we arrive at
\[
\begin{aligned}
-\Delta\Phi
&+\big[(V+\lambda+\tau_0\rho^2)I_n+\mu f_z\big]\Phi+\tau_1\sum_{j\in\{x,y,z\}}S_jf_j\Phi\\
&+\sum_{J\in\mathcal J_F}\kappa_J
\sum_{a=-J}^{J}A_{Ja}C_{Ja}\overline{\Phi}
=0
\ \text{in }X^*.
\end{aligned}
\]
Finally, testing the multiplier identity against
$\Phi$ and $f_z\Phi$, respectively, yields
\[
\begin{pmatrix}
N&M\\
M&\|f_z\Phi\|_2^2
\end{pmatrix}
\begin{pmatrix}
\lambda\\
\mu
\end{pmatrix}
=-
\begin{pmatrix}
\langle E_F'(\Phi),\Phi\rangle_{X^*,X}\\
\langle E_F'(\Phi),f_z\Phi\rangle_{X^*,X}
\end{pmatrix}.
\]
Since $\Delta_\Phi>0$, we have
\[
\begin{aligned}
\lambda
&=\frac{
M\langle E_F'(\Phi),f_z\Phi\rangle_{X^*,X}
-\|f_z\Phi\|_2^2
\langle E_F'(\Phi),\Phi\rangle_{X^*,X}
}{\Delta_\Phi},\\
\mu
&=\frac{
M\langle E_F'(\Phi),\Phi\rangle_{X^*,X}
-N\langle E_F'(\Phi),f_z\Phi\rangle_{X^*,X}
}{\Delta_\Phi}.
\end{aligned}
\]
In particular, the multipliers are uniquely determined.
Moreover, the homogeneity of $q$ gives
\[
\begin{aligned}
-\lambda N-\mu M=\langle E_F'(\Phi),\Phi\rangle_{X^*,X}=\int_{\mathbb R^2}
\big(|\nabla\Phi|^2+V|\Phi|^2\big)
+\int_{\mathbb R^2}q(\Phi)=2E_F(\Phi)+\frac12\int_{\mathbb R^2}q(\Phi).
\end{aligned}
\]
For the ground states characterized in Theorem~\ref{t},
if $|M|<FN$, then
\[
\|\varphi_m\|_2^2
=Nc_m^2(M/N)>0,
\ -F\leq m\leq F,
\]
and consequently $\Delta_\Phi>0$.
More precisely, setting
$
p=\frac{FN+M}{2FN},
\
q=1-p,
$
the binomial variance identity yields
\[
\begin{aligned}
\Delta_\Phi
&=N^2\sum_{m=-F}^{F}
\left(m-\frac MN\right)^2c_m^2(M/N)=2FN^2pq=\frac{F^2N^2-M^2}{2F}>0.
\end{aligned}
\]
At saturated magnetization, we have $M=\pm FN$, which implies that $\Phi=ue_{\pm F},
\
\Delta_\Phi=0.$
Furthermore, $\Phi=ue_0,$  which implies that $M=0,\ G_1'(\Phi)=0,
\ \operatorname{rank}DG(\Phi)=1.$

Thus interior magnetization alone does not imply the
regularity of the constraint mapping.
\end{proof}

We next establish a kinetic energy inequality under mass
redistribution, together with an exact representation of
the kinetic energy deficit and a characterization of the
associated equality cases.

\begin{definition}
Let $d\in\{1,2\}$, $n,L\in\mathbb N$, and
\[
f=(f_1,\ldots,f_n)^T
\in H^1(\mathbb R^d;\mathbb R^n).
\]
A nonnegative vector field
\[
g=(g_1,\ldots,g_L)^T:
\mathbb R^d\longrightarrow[0,\infty)^L
\]
is called a \emph{mass redistribution} of $f$ if there
exists a matrix $B=(b_{\ell k})\in\mathbb R^{L\times n}$
satisfying
\[
b_{\ell k}\geq0,
\
\sum_{\ell=1}^{L}b_{\ell k}=1,
\ k=1,\ldots,n,
\]
such that
\[
g_\ell(x)
=\left(\sum_{k=1}^{n}b_{\ell k}f_k(x)^2\right)^{1/2},
\ \ell=1,\ldots,L,
\]
for a.e. $x\in\mathbb R^d$.
Equivalently,
\[
\begin{pmatrix}
g_1^2\\
\vdots\\
g_L^2
\end{pmatrix}
=
B
\begin{pmatrix}
f_1^2\\
\vdots\\
f_n^2
\end{pmatrix},
\qquad
B^T\mathbf 1_L=\mathbf 1_n.
\]
\end{definition}

\begin{proposition}
Let $g$ be a mass redistribution of
$f\in H^1(\mathbb R^d;\mathbb R^n)$.
Then
$
g\in H^1(\mathbb R^d;\mathbb R^L),
$
and the following identities hold a.e. in $\mathbb R^d$,
\[
\sum_{\ell=1}^{L}g_\ell^2
=\sum_{k=1}^{n}f_k^2
\]
and
\[
\begin{aligned}
&\sum_{k=1}^{n}|\nabla f_k|^2
-\sum_{\ell=1}^{L}|\nabla g_\ell|^2=
\sum_{\ell=1}^{L}
\frac{\mathbf 1_{\{g_\ell>0\}}}{g_\ell^2}
\sum_{1\leq j<k\leq n}
b_{\ell j}b_{\ell k}
|f_j\nabla f_k-f_k\nabla f_j|^2,
\end{aligned}
\]
where each quotient is understood to vanish on
$\{g_\ell=0\}$.
In particular,
\[
|g|^2=|f|^2,
\
|\nabla g|^2\leq|\nabla f|^2
\quad\text{a.e. in }\mathbb R^d,
\]
and consequently,
\[
\|g\|_2^2=\|f\|_2^2,
\
\|\nabla g\|_2^2\leq\|\nabla f\|_2^2.
\]
Moreover, the following assertions are equivalent:
\begin{itemize}
\item[(i)]
$\displaystyle
\|\nabla g\|_2^2=\|\nabla f\|_2^2.
$

\item[(ii)]
$\displaystyle
|\nabla g|^2=|\nabla f|^2
\quad\text{a.e. in }\mathbb R^d.
$

\item[(iii)]
For every $1\leq j<k\leq n$ satisfying
$
\sum_{\ell=1}^{L}b_{\ell j}b_{\ell k}>0,
$
one has
\[
f_j\nabla f_k-f_k\nabla f_j=0
\ \text{a.e. in }\mathbb R^d.
\]
\end{itemize}
\end{proposition}

\begin{proof}
For each $\ell\in\{1,\ldots,L\}$, set
$
D_\ell
:=\operatorname{diag}
\big(\sqrt{b_{\ell1}},\ldots,\sqrt{b_{\ell n}}\big),
\
F_\ell:=D_\ell f.
$
Then
\[
F_\ell\in H^1(\mathbb R^d;\mathbb R^n),
\
g_\ell=|F_\ell|,
\
\sum_{\ell=1}^{L}D_\ell^2=I_n.
\]
By the Sobolev chain rule, we have
$
g_\ell\in H^1(\mathbb R^d),
$
with
\[
\nabla g_\ell
=
\begin{cases}
\displaystyle
\frac{\sum_{k=1}^{n}b_{\ell k}f_k\nabla f_k}
{\left(\sum_{k=1}^{n}b_{\ell k}f_k^2\right)^{1/2}},
&\text{a.e. on }\{g_\ell>0\},\\[12pt]
0,
&\text{a.e. on }\{g_\ell=0\}.
\end{cases}
\]
Furthermore,
\[
\begin{aligned}
|g|^2=\sum_{\ell=1}^{L}g_\ell^2=\sum_{\ell=1}^{L}\sum_{k=1}^{n}
b_{\ell k}f_k^2=\sum_{k=1}^{n}
\left(\sum_{\ell=1}^{L}b_{\ell k}\right)f_k^2=\sum_{k=1}^{n}f_k^2
=|f|^2.
\end{aligned}
\]
On $\{g_\ell>0\}$, the Cauchy--Schwarz inequality yields
\[
\begin{aligned}
g_\ell^2|\nabla g_\ell|^2
&=\left|\sum_{k=1}^{n}
b_{\ell k}f_k\nabla f_k\right|^2\leq
\left(\sum_{k=1}^{n}b_{\ell k}f_k^2\right)
\left(\sum_{k=1}^{n}b_{\ell k}|\nabla f_k|^2\right)=g_\ell^2
\sum_{k=1}^{n}b_{\ell k}|\nabla f_k|^2.
\end{aligned}
\]
Hence
$
|\nabla g_\ell|^2
\leq\sum_{k=1}^{n}b_{\ell k}|\nabla f_k|^2
\ \text{a.e. in }\mathbb R^d.
$
Summing over $\ell$, we obtain
\[
\begin{aligned}
|\nabla g|^2=\sum_{\ell=1}^{L}|\nabla g_\ell|^2\leq\sum_{\ell=1}^{L}\sum_{k=1}^{n}
b_{\ell k}|\nabla f_k|^2=\sum_{k=1}^{n}
\left(\sum_{\ell=1}^{L}b_{\ell k}\right)
|\nabla f_k|^2=\sum_{k=1}^{n}|\nabla f_k|^2
=|\nabla f|^2.
\end{aligned}
\]
In particular,
\[
\begin{aligned}
\|g\|_{H^1}^2=\int_{\mathbb R^d}
\big(|g|^2+|\nabla g|^2\big)\leq\int_{\mathbb R^d}
\big(|f|^2+|\nabla f|^2\big)=\|f\|_{H^1}^2.
\end{aligned}
\]
To characterize the equality cases, define
$
\mathcal D_\ell(f)
:=\sum_{k=1}^{n}b_{\ell k}|\nabla f_k|^2
-|\nabla g_\ell|^2.
$
By the preceding estimates, we have
$
\mathcal D_\ell(f)\geq0
\ \text{a.e. in }\mathbb R^d,
$
and
$
|\nabla f|^2-|\nabla g|^2
=\sum_{\ell=1}^{L}\mathcal D_\ell(f).
$
On $\{g_\ell>0\}$, Lagrange's identity gives
\[
\begin{aligned}
g_\ell^2\mathcal D_\ell(f)
&=\left(\sum_{j=1}^{n}b_{\ell j}f_j^2\right)
\left(\sum_{k=1}^{n}b_{\ell k}|\nabla f_k|^2\right)-\left|\sum_{k=1}^{n}
b_{\ell k}f_k\nabla f_k\right|^2\\
&=\sum_{j,k=1}^{n}b_{\ell j}b_{\ell k}
\big(
f_j^2|\nabla f_k|^2
-f_jf_k\nabla f_j\cdot\nabla f_k
\big)\\
&=\frac12\sum_{j,k=1}^{n}b_{\ell j}b_{\ell k}
\big(
f_j^2|\nabla f_k|^2
+f_k^2|\nabla f_j|^2-2f_jf_k\nabla f_j\cdot\nabla f_k
\big)\\
&=\frac12\sum_{j,k=1}^{n}b_{\ell j}b_{\ell k}
|f_j\nabla f_k-f_k\nabla f_j|^2=\sum_{1\leq j<k\leq n}
b_{\ell j}b_{\ell k}
|f_j\nabla f_k-f_k\nabla f_j|^2.
\end{aligned}
\]
On the other hand,
$
\{g_\ell=0\}
=\bigcap_{\{k:\,b_{\ell k}>0\}}\{f_k=0\}.
$
By the locality of weak gradients, we have
\[
\nabla f_k=0
\ \text{a.e. on }\{f_k=0\},
\
\nabla g_\ell=0
\ \text{a.e. on }\{g_\ell=0\}.
\]
Consequently,
$
\sum_{k=1}^{n}b_{\ell k}|\nabla f_k|^2
=|\nabla g_\ell|^2=0
\ \text{a.e. on }\{g_\ell=0\},
$
and hence
$
\mathcal D_\ell(f)=0
\ \text{a.e. on }\{g_\ell=0\}.
$
We therefore obtain
\[
\mathcal D_\ell(f)
=
\frac{\mathbf 1_{\{g_\ell>0\}}}{g_\ell^2}
\sum_{1\leq j<k\leq n}
b_{\ell j}b_{\ell k}
|f_j\nabla f_k-f_k\nabla f_j|^2
\]
a.e. in $\mathbb R^d$.
Summing over $\ell$ yields
\[
\begin{aligned}
|\nabla f|^2-|\nabla g|^2=\sum_{\ell=1}^{L}\mathcal D_\ell(f)=\sum_{\ell=1}^{L}
\frac{\mathbf 1_{\{g_\ell>0\}}}{g_\ell^2}
\sum_{1\leq j<k\leq n}
b_{\ell j}b_{\ell k}\times
|f_j\nabla f_k-f_k\nabla f_j|^2.
\end{aligned}
\]
Integrating over $\mathbb R^d$, we deduce
\[
\begin{aligned}
\|\nabla f\|_2^2-\|\nabla g\|_2^2=
\sum_{\ell=1}^{L}
\sum_{1\leq j<k\leq n}
b_{\ell j}b_{\ell k}
\int_{\{g_\ell>0\}}
\frac{|f_j\nabla f_k-f_k\nabla f_j|^2}
{g_\ell^2}\geq0.
\end{aligned}
\]
Since $\mathcal D_\ell(f)\geq0$, we have
\[
\begin{aligned}
\|\nabla f\|_2^2=\|\nabla g\|_2^2\Longleftrightarrow\
\sum_{\ell=1}^{L}
\int_{\mathbb R^d}\mathcal D_\ell(f)=0\Longleftrightarrow\
\mathcal D_\ell(f)=0
\ \text{a.e. for every }\ell\
\Longleftrightarrow\
|\nabla f|^2=|\nabla g|^2.
\end{aligned}
\]
Moreover, for each $\ell=1,\ldots,L$, we have
\[
\begin{aligned}
\mathcal D_\ell(f)=0\ \text{a.e.}
\ \Longleftrightarrow\
b_{\ell j}b_{\ell k}
|f_j\nabla f_k-f_k\nabla f_j|^2=0\
\text{a.e. for all }1\leq j<k\leq n.
\end{aligned}
\]
Equivalently,
$
f_j\nabla f_k=f_k\nabla f_j
\ \text{a.e. in }\mathbb R^d
$
whenever
$
\sum_{\ell=1}^{L}b_{\ell j}b_{\ell k}>0.
$
This establishes the equivalence of {\rm (i)--(iii)}.
\end{proof}
We next present several frequently used lemmas without the details of the proof.
\begin{lemma}(Pankov \cite{AP1})\label{L7}
Suppose $V\geq0$ is continuous and $V(x)\to\infty$ as $|x|\to\infty$. Then
\[
H_V\hookrightarrow\hookrightarrow L^q(\mathbb R^2),
 2\leq q<\infty.
\]
In particular, the mass and quartic integrals are sequentially weakly continuous on $H_V$.
\end{lemma}
\begin{lemma}\label{L5}
Let $Q$ be the positive radial solution of $-\Delta Q+Q=Q^3$ and $a_*=\|Q\|_2^2$. For every $u\in H^1(\mathbb R^2)$,
\begin{equation*}
\int |u|^4 \le (2/a_*) \int |\nabla u|^2 \int |u|^2
\end{equation*}
Moreover, if $u_n\geq0$ and
\[
\|u_n\|_2^2=\|\nabla u_n\|_2^2=1,\ \|u_n\|_4^4\to2/a_*,
\]
then, up to a subsequence, there exist $y_n\in\mathbb R^2$ such that
\[
u_n(\cdot+y_n)\to Q/\sqrt{a_*}\ \text{strongly in }H^1(\mathbb R^2).
\]
\end{lemma}
\begin{corollary}
For every $\Phi\in H^1(\mathbb R^2;\mathbb C^{2F+1})$, we have
\[
\int_{\mathbb R^2}|\Phi|^4
\leq\frac{2}{a_*}
\left(\int_{\mathbb R^2}|\nabla\Phi|^2\right)
\left(\int_{\mathbb R^2}|\Phi|^2\right),
\]
where the constant $2/a_*$ is optimal. More precisely,
\[
\inf_{\substack{
\Phi\in H^1(\mathbb R^2;\mathbb C^{2F+1})\\
\Phi\neq0}}
\frac{\|\nabla\Phi\|_2^2\|\Phi\|_2^2}
{\|\Phi\|_4^4}
=\frac{a_*}{2}.
\]
Moreover, a nontrivial $\Phi$ attains equality if and only if
\[
\Phi(x)=zQ\big(t(x-x_0)\big)
\ \text{for a.e. }x\in\mathbb R^2,
\]
for some
$
z\in\mathbb C^{2F+1}\setminus\{0\},
\ t>0,
\ x_0\in\mathbb R^2.
$
\end{corollary}

\begin{proof}
Let $\Phi\in H^1(\mathbb R^2;\mathbb C^{2F+1})$
and set
$
\rho:=|\Phi|
=\left(\sum_{m=-F}^{F}|\varphi_m|^2\right)^{1/2}.
$
By Lemma~\ref{L5}, we have
\[
\rho\in H^1(\mathbb R^2),
\
|\nabla\rho|^2\leq|\nabla\Phi|^2
\ \text{a.e. in }\mathbb R^2.
\]
In particular,
\[
\|\rho\|_2^2=\|\Phi\|_2^2,
\
\|\rho\|_4^4=\|\Phi\|_4^4,
\
\|\nabla\rho\|_2^2\leq\|\nabla\Phi\|_2^2.
\]
Applying the sharp scalar Gagliardo--Nirenberg inequality
to $\rho$, we obtain
\[
\begin{aligned}
\|\Phi\|_4^4=\|\rho\|_4^4\leq\frac{2}{a_*}
\|\nabla\rho\|_2^2\|\rho\|_2^2\leq\frac{2}{a_*}
\|\nabla\Phi\|_2^2\|\Phi\|_2^2.
\end{aligned}
\]
For $\Phi\neq0$, define
$
\mathcal J(\Phi)
:=\frac{\|\nabla\Phi\|_2^2\|\Phi\|_2^2}
{\|\Phi\|_4^4}.
$
Then
\[
\begin{aligned}
\mathcal J(\Phi)-\frac{a_*}{2}
&=\frac{\|\Phi\|_2^2}{\|\Phi\|_4^4}
\left(\|\nabla\Phi\|_2^2
-\|\nabla\rho\|_2^2\right)+
\left(
\frac{\|\nabla\rho\|_2^2\|\rho\|_2^2}
{\|\rho\|_4^4}
-\frac{a_*}{2}
\right)\geq0.
\end{aligned}
\]
Consequently,
\[
\mathcal J(\Phi)=\frac{a_*}{2}
\Longleftrightarrow
\begin{cases}
\displaystyle
\|\rho\|_4^4
=\frac{2}{a_*}
\|\nabla\rho\|_2^2\|\rho\|_2^2,\\[6pt]
\|\nabla\Phi\|_2^2=\|\nabla\rho\|_2^2.
\end{cases}
\]
Suppose that $\mathcal J(\Phi)=a_*/2$.
By the characterization of the optimizers for the sharp
scalar Gagliardo--Nirenberg inequality, there exist
$A,t>0$ and $x_0\in\mathbb R^2$ such that
\[
\rho(x)=AQ\big(t(x-x_0)\big)>0
\ \text{in }\mathbb R^2.
\]
In particular,
\[
\inf_{x\in K}\rho(x)>0
\
\text{for every compact }K\subset\mathbb R^2.
\]
Setting
$
\zeta:=\frac{\Phi}{\rho},
$
we have
$
\zeta\in H_{\mathrm{loc}}^1
(\mathbb R^2;\mathbb C^{2F+1}),
\
\zeta^\dagger\zeta=1
\ \text{a.e. in }\mathbb R^2.
$
Hence, for $j=1,2$, we get
\[
\operatorname{Re}
\big(\zeta^\dagger\partial_j\zeta\big)
=\frac12\partial_j|\zeta|^2=0.
\]
Since $\Phi=\rho\zeta$, it follows that
$
\partial_j\Phi
=\zeta\,\partial_j\rho+\rho\,\partial_j\zeta,
$
and therefore
\[
\begin{aligned}
|\partial_j\Phi|^2
&=|\zeta|^2|\partial_j\rho|^2
+\rho^2|\partial_j\zeta|^2+2\rho\,\partial_j\rho\,
\operatorname{Re}
\big(\zeta^\dagger\partial_j\zeta\big)=|\partial_j\rho|^2
+\rho^2|\partial_j\zeta|^2.
\end{aligned}
\]
Summing over $j=1,2$, we obtain the pointwise identity
\[
|\nabla\Phi|^2
=|\nabla\rho|^2+\rho^2|\nabla\zeta|^2
\ \text{a.e. in }\mathbb R^2.
\]
Consequently,
\[
\begin{aligned}
0=\|\nabla\Phi\|_2^2-\|\nabla\rho\|_2^2=\int_{\mathbb R^2}\rho^2|\nabla\zeta|^2=A^2\int_{\mathbb R^2}
Q^2\big(t(x-x_0)\big)|\nabla\zeta|^2.
\end{aligned}
\]
The strict positivity of $Q$ implies
$
\nabla\zeta=0
\ \text{a.e. in }\mathbb R^2.
$
By the connectedness of $\mathbb R^2$, we have
$$
\zeta(x)\equiv\zeta_0
\ \text{a.e. in }\mathbb R^2,
\
\zeta_0\in\mathbb C^{2F+1},
\
|\zeta_0|=1.
$$
Thus
\[
\begin{aligned}
\Phi(x)=\rho(x)\zeta_0=A\zeta_0Q\big(t(x-x_0)\big)=zQ\big(t(x-x_0)\big),
\end{aligned}
\]
where $z=A\zeta_0\neq0$. Conversely, let
\[
\Phi(x)=zQ\big(t(x-x_0)\big),
\
z\in\mathbb C^{2F+1}\setminus\{0\},
\ t>0.
\]
By a change of variables, we get
\[
\begin{aligned}
\|\Phi\|_2^2=t^{-2}|z|^2\|Q\|_2^2,\ \|\nabla\Phi\|_2^2=|z|^2\|\nabla Q\|_2^2,\ \|\Phi\|_4^4=t^{-2}|z|^4\|Q\|_4^4.
\end{aligned}
\]
Recalling the Pohozaev identities
$
\|\nabla Q\|_2^2
=\|Q\|_2^2
=\frac12\|Q\|_4^4
=a_*,
$
we conclude that
\[
\begin{aligned}
\mathcal J(\Phi)=\frac{
t^{-2}|z|^4\|\nabla Q\|_2^2\|Q\|_2^2
}{
t^{-2}|z|^4\|Q\|_4^4
}=\frac{\|\nabla Q\|_2^2\|Q\|_2^2}
{\|Q\|_4^4}=\frac{a_*}{2}.
\end{aligned}
\]
This establishes both the optimality of the constant
and the complete characterization of the optimizers.
\end{proof}

We conclude with the spectral properties of the confining Schr\"odinger operator.

Let $L_V$ be the self-adjoint realization of $-\Delta+V$ associated with
\[
\mathfrak h(u,v)=\int_{\mathbb R^d}(\nabla u\cdot\nabla v+Vuv),\
\Sigma_V=\{u\in H^1(\mathbb R^d):\sqrt V u\in L^2\}.
\]

\begin{lemma}\label{le2.7}
Suppose $V(x)=|x|^p$, $p>0$. Then $L_V$ has compact resolvent and the following properties hold.

(i) Each eigenvalue of $L_{V}$ is real.

(ii) Counting eigenvalues with multiplicity, we have
$$
0<\lambda_{0,V}\le \lambda_{1,V}\le \lambda_{2,V}\le\cdots
$$
and
$$
\lambda_{k,V}\to\infty\ \ \text{as}\ k\to\infty.
$$

(iii) There is an orthonormal basis $(\psi_{k,V})_{k\geq0}$ of $L^2(\mathbb R^d;\mathbb R)$ with $\psi_{k,V}\in D(L_V)\subset\Sigma_V$ and
$$
L_{V}\psi_{k,V} = \psi_{k,V}\lambda_{k,V},
$$
for $k=0,1,2,\ldots.$

(iv) Finally, the first eigenvalue $\lambda_{0,V}$ is simple.
\end{lemma}

\begin{proof}
The compactness argument of Lemma~\ref{L7} in $L^2$ applies in every dimension. Thus
\[
(L_V+I)^{-1}:L^2\longrightarrow\Sigma_V\hookrightarrow\hookrightarrow L^2.
\]
The compact spectral theorem \cite{L.C.Evans-1998} yields (i)--(iii).
The first Rayleigh quotient is attained and
\[
\lambda_{0,V}=\min_{\|u\|_2=1}\mathfrak h(u,u)>0.
\]
For every real first eigenfunction $u$, $|u|$ also minimizes the quotient and is strictly positive by the strong maximum principle. Hence $u$ has constant sign, precluding two orthogonal first eigenfunctions.
\end{proof}

\section{Proof of Theorem \ref{t}}\label{S1}
\begin{proof}[Proof of Theorem \ref{t}]

\textbf{\textit{Step 1}} Let $\Phi\in\mathcal A_{N,M}$ and $\rho=|\Phi|$. Set
\begin{gather*}
T(\Phi) = \sum_{m=-F}^{F} \sum_{i=1}^{2} \int |\partial_i \varphi_m|^2, \ P(\Phi) = \int V \sum_{m=-F}^{F} |\varphi_m|^2, \ U(\Phi) = \int \left( \sum_{m=-F}^{F} |\varphi_m|^2 \right)^2.
\end{gather*}
By the planar Sobolev embedding, we have
\[
U(\Phi)\leq n\sum_m\|\varphi_m\|_4^4<\infty,\
 \int |q(\Phi)|\leq C U(\Phi),\ T(\Phi)+P(\Phi)<\infty.
\]
On $\{\rho>0\}$, for each $i=1,2$, we get
\begin{equation*}
|\operatorname{Re}(\Phi^\dagger \partial_i \Phi)| \le |\Phi^\dagger \partial_i \Phi| \le \left( \sum_m |\varphi_m|^2 \right)^{1/2} \left( \sum_m |\partial_i \varphi_m|^2 \right)^{1/2}.
\end{equation*}
Hence
$$
|\partial_i\rho|^2=\rho^{-2}|\operatorname{Re}(\Phi^\dagger\partial_i\Phi)|^2
\leq|\partial_i\Phi|^2.
$$
For $\epsilon>0$, let
$
\rho_\epsilon = \sqrt{|\Phi|^2 + \epsilon^2} - \epsilon.
$
Then $0\leq\rho_\epsilon\leq\rho$, $\rho_\epsilon\to\rho$ in $L^2((1+V)\,dx)$, and
$$
\partial_i \rho_\epsilon = \frac{\operatorname{Re}(\Phi^\dagger \partial_i \Phi)}{\sqrt{|\Phi|^2 + \epsilon^2}}, \ |\partial_i \rho_\epsilon| \le |\partial_i \Phi|.
$$
Dominated convergence theorem yields that $\rho_\epsilon\to\rho$ in $H_V$ and
\[
\nabla\rho={\bf1}_{\{\rho>0\}}\frac{\operatorname{Re}(\Phi^\dagger\nabla\Phi)}{\rho},\
\|\nabla\rho\|_2^2\leq T(\Phi),
\]
where the quotient is extended by zero. Since $\|\rho\|_2^2=N$ and $\int V\rho^2=P(\Phi)$, Lemma~\ref{L6} gives that
\begin{equation*}
E_F(\Phi) \ge E_b(\rho) \ge e_b(N).
\end{equation*}
\textbf{\textit{Step 2}} Since
\begin{equation*}
E_F(\Phi) - E_b(\rho) = \frac{1}{2} \int \left( \sum_{m,i} |\partial_i \varphi_m|^2 - \sum_{i} |\partial_i \rho|^2 \right) + \frac{1}{4} \int (q(\Phi) - b|\Phi|^4).
\end{equation*}
Both integrands are nonnegative. Thus $m_F(N,M)\geq e_b(N)$.

Conversely, choose a constant unit coherent vector $\zeta$ with $\zeta^\dagger f_z\zeta=M/N$. For every real $r\in H_V$ of mass $N$, by $q(\zeta)=b$, we have $\zeta r\in\mathcal A_{N,M}$ and
$
E_F(\zeta r) = E_b(r)
$
Indeed, for $\Phi=\zeta r$, we have
\[
\begin{aligned}
|\nabla(\zeta r)|^2&=|\zeta|^2|\nabla r|^2,\
 \mathbf S(\zeta r)=r^2\mathbf S(\zeta),\ A_{Ja}(\zeta r)=r^2 A_{Ja}(\zeta),\
 E_F(\zeta r)=\tfrac12\int(|\nabla r|^2+Vr^2)+\tfrac b4\int r^4.
\end{aligned}
\]
Taking the infimum over $r$ gives $m_F(N,M)=e_b(N)$, independently of attainment.\\
\textbf{\textit{Step 3}} Let $\eta=M/N$, $p=(F+\eta)/(2F)$ and $q_0=1-p$. For
\[
c_m=\sqrt{\binom{2F}{F+m}}p^{(F+m)/2}q_0^{(F-m)/2},
\]
the binomial identities yield $\sum_m c_m^2 = \sum_{j=0}^{2F} \binom{2F}{j} p^j q_0^{2F-j} = (p + q_0)^{2F} = 1$ and
\begin{gather*}
\sum_m m c_m^2 = \sum_{j=0}^{2F} j \binom{2F}{j} p^j q_0^{2F-j} - F = 2Fp(p + q_0)^{2F-1} - F = 2Fp - F = M/N.
\end{gather*}
Here $j\binom{2F}{j}=2F\binom{2F-1}{j-1}$ for $j\geq1$. For $\Phi_m=c_m r$, $\|r\|_2^2=N$, we therefore have
\begin{equation*}
\int \sum_{m=-F}^{F} |\Phi_m|^2 = N, \ \int \sum_{m=-F}^{F} m |\Phi_m|^2 = N \sum_{m=-F}^{F} m c_m^2 = M.
\end{equation*}
Moreover,
\[
T(cr)=\|\nabla r\|_2^2,\ P(cr)=\int Vr^2,\
 q(cr)=r^4 q(c)=br^4.
\]
If $E_b(r_j)\to e_b(N)$, then $E_F(cr_j)\to e_b(N)$, also when $e_b(N)=-\infty$.

Every positive scalar minimizer therefore generates a spinor ground state. Conversely, for any spinor minimizer,
$
e_b(N) \le E_b(|\Phi|) \le E_F(\Phi) = e_b(N),
$
so $|\Phi|$ attains $e_b(N)$.\\
\textbf{\textit{Step 4}} For a minimizer $\Phi$, the common infimum is finite and
\[
e_b(N) \le E_b(\rho) \le E_F(\Phi) = m_F(N, M) = e_b(N).
\]
In particular, $\rho$ minimizes $E_b$ on the scalar mass sphere.

The associated scalar Euler--Lagrange equation is
$
-\Delta \rho + V \rho + b \rho^3 = \ell \rho
$
Here $\rho\in L^s$ for every $2\leq s<\infty$, so the equation is well defined in $H_V^*$. On the other hand,
\begin{equation*}
\begin{aligned}
&E_F(\Phi) - E_b(\rho) = \frac{1}{2} \int (|\nabla \Phi|^2 - |\nabla \rho|^2) + \frac{1}{4} \int [q(\Phi) - b\rho^4] = 0.
\end{aligned}
\end{equation*}
By Step 1 and Lemma~\ref{L6}, we have
\[
|\nabla\Phi|^2=|\nabla\rho|^2,\ q(\Phi)=b\rho^4\ \text{a.e. in }\mathbb R^2.
\]
\textbf{\textit{Step 5}} For real $h\in H_V$, we have
$
E_b'(\rho)[h] = \int \nabla \rho \cdot \nabla h + \int V \rho h + b \int \rho^3 h.
$
In particular,
$$
|E_b'(\rho)[h]|\leq(\|\rho\|_V+C|b|\|\rho\|_4^3)\|h\|_V.
$$
For small $|t|$, consider the normalized variation
$
\rho_t = \sqrt{N} \frac{\rho + th}{\|\rho + th\|_2}, \ \left.\frac{d\rho_t}{dt}\right|_{t=0} = h - \frac{\langle \rho, h \rangle}{N} \rho.
$
By minimality, we have
\[
0=E_b'(\rho)[h]-\frac{\langle\rho,h\rangle}{N}E_b'(\rho)[\rho],
\ E_b'(\rho)[h]=\ell\langle\rho,h\rangle,
\]
where
$
\ell = \frac{\int (|\nabla \rho|^2 + V \rho^2) + b \int \rho^4}{N}.
$
This derivation requires no regularity assumption on the two spinor constraints. On each $B_{2R}$, for $s>2$, we have
\[
\|\rho\|_{W^{2,s}(B_R)}\leq C_{R,s}(\|\rho\|_{L^s(B_{2R})}+\|\rho\|_{L^{3s}(B_{2R})}^3),\
 \rho\in C^{1,\alpha}_{\rm loc},\ 0<\alpha<1-2/s.
\]
Since $-\Delta\rho+(V+b\rho^2-\ell)\rho=0$ and $\|\rho\|_2^2=N>0$, Harnack's inequality yields
\[
\inf_{\overline B_R}\rho>0,\ \rho^{-1}\in W^{1,\infty}_{\rm loc}(\mathbb R^2).
\]
Thus $\zeta=\Phi/\rho\in H^1_{\rm loc}$ and
$
|\zeta|^2=1,\ 2\operatorname{Re}(\zeta^\dagger\partial_i\zeta)=\partial_i|\zeta|^2=0.
$

\textbf{\textit{Step 6}} The weak product rule gives, for $\varphi_m=\rho\zeta_m$, we have
\begin{gather*}
|\partial_i \varphi_m|^2 = |\partial_i \rho|^2 |\zeta_m|^2 + \rho^2 |\partial_i \zeta_m|^2 + 2\rho \partial_i \rho \operatorname{Re}(\bar{\zeta}_m \partial_i \zeta_m), \\
\sum_m |\partial_i \varphi_m|^2 = |\partial_i \rho|^2 + \rho^2 \sum_m |\partial_i \zeta_m|^2.
\end{gather*}
In particular,
$
\int_{B_R}|\nabla\zeta|^2\leq(\min_{\overline B_R}\rho)^{-2}
 \int_{B_R}\rho^2|\nabla\zeta|^2.
$
Summing over the spatial indices gives that
\begin{equation*}
|\nabla \Phi|^2 = |\nabla \rho|^2 + \rho^2 |\nabla \zeta|^2.
\end{equation*}
Hence
\[
0=\int\rho^2|\nabla\zeta|^2,\
 \|\zeta-\zeta_{B_R}\|_{L^2(B_R)}\leq C R\|\nabla\zeta\|_{L^2(B_R)}=0.
\]
Nested balls yield $\zeta\equiv\zeta_0$ and $\rho^4(q(\zeta_0)-b)=0$. Thus $\zeta_0$ is coherent. By Lemma~\ref{L1}, we have  $$M=N\zeta_0^\dagger f_z\zeta_0=NF\cos\beta.$$
\textbf{\textit{Step 6}} For $\beta\in[0,\pi]$, we have
\[
(\zeta_0)_m=e^{i(\theta-m\alpha)}\sqrt{\binom{2F}{F+m}}
\cos^{F+m}(\beta/2)\sin^{F-m}(\beta/2),
\]
where
\[
\cos^2(\beta/2) = \frac{1 + M/(FN)}{2} = p, \ \sin^2(\beta/2) = q_0.
\]
For $|M|<FN$ and $m>-F$, we get
\[
\frac{\binom{2F}{F+m-1}}{\binom{2F}{F+m}} = \frac{F + m}{F - m + 1}, \ \frac{p^{F+m-1} q_0^{F-m+1}}{p^{F+m} q_0^{F-m}} = q_0/p.
\]
Hence
\[
\frac{c_{m-1}}{c_m}=\sqrt{\frac{F+m}{F-m+1}}\sqrt{\frac{q_0}{p}},\
\|\varphi_m\|_2^2=N\binom{2F}{F+m}p^{F+m}q_0^{F-m}.
\]
At the upper endpoint we use
$
F N - M = \sum_{m=-F}^{F} (F - m) \int |\varphi_m|^2.
$
Thus $M=FN$ implies $\Phi=e^{i\theta}W_Ne_F$. Similarly, $$FN+M=\sum_m(F+m)\|\varphi_m\|_2^2,\
 M=-FN,$$ which implies that $\Phi=e^{i\theta}W_Ne_{-F}.$
For $|M|<FN$, all $c_m$ are positive. Since $\zeta$ is constant on each ball and the constants agree on overlaps, all phase parameters are global.
In fact $W_N>0$ and the pointwise quartic equality imply
\[
|\mathbf S(\zeta_0)|=F,\ A_{Ja}(\zeta_0)=0\ (J<2F),\
 B_{\mathbb C}(\zeta_0)\zeta_0=b\zeta_0.
\]
For real-valued ground states, we have
$
e^{i\theta - im\alpha} \in \{1, -1\} \ (-F \le m \le F).
$
Taking $m=0,1$ yields $e^{i\theta}=\sigma$, $e^{-i\alpha}=\varepsilon$ in $\{-1,1\}$. Hence
$
\varphi_m=\sigma\varepsilon^m c_mW_N,\
 \Phi\geq0\ \Longleftrightarrow\ \sigma=\varepsilon=1.
$
Finally, substitution into \eqref{E1} gives that
\[
\begin{aligned}
(\ell+\lambda+\mu m)(\zeta_0)_m=0,\
\begin{cases}
 (\lambda,\mu)=(-\ell,0),& |M|<FN,\\
 \lambda\pm F\mu=-\ell,& M=\pm FN.
\end{cases}
\end{aligned}
\]
Thus $(-\ell,0)$ is admissible in both cases.
\end{proof}
\section{Proof of Theorem \ref{T3}}\label{S2}
\begin{proof}[Proof of Theorem \ref{T3}]
\textbf{\textit{Step 1}} Set $T(r)=\|\nabla r\|_2^2$, $P(r)=\int Vr^2$, $U(r)=\|r\|_4^4$.
For $\|r\|_2^2=N$, Lemma~\ref{L5} gives $-\frac{\gamma}{4} U(r) \ge -\frac{\gamma N}{2a_*} T(r)$ and
\begin{gather*}
E_{-\gamma}(r) = \frac{1}{2} T(r) + \frac{1}{2} P(r) - \frac{\gamma}{4} U(r) \ge \frac{1}{2} \left( 1 - \frac{N}{N_*} \right) T(r) + \frac{1}{2} P(r).
\end{gather*}
Here $N_*=a_*/\gamma$. In fact,
$
2E_{-\gamma}(r)=(1-N/N_*)T(r)+P(r)+\frac{\gamma}{2}
\left(\frac{2N}{a_*}T(r)-U(r)\right).
$
By Theorem~\ref{t},  the same estimate applies to $r=|\Phi|$, we have
\begin{equation*}
E_{-\gamma}(r) \ge \frac{1}{2} (1 - \gamma N/a_*) \int |\nabla r|^2 + \frac{1}{2} \int V r^2.
\end{equation*}
For $N<N_*$, $\delta=1-N/N_*>0$, whence
$
\|r\|_V^2\leq N+2\delta^{-1}E_{-\gamma}(r).
$

\textbf{\textit{Step 2}} Choose $0\ne\phi\in C_c^\infty$ and $r_0=\sqrt N\phi/\|\phi\|_2$. Then
$
0\leq e(N)\leq E_{-\gamma}(r_0)<\infty.
$
For a bounded minimizing sequence $r_j\rightharpoonup r$ in $H_V$, Lemma~\ref{L7} yields that
\begin{gather*}
\left| \|r_j\|_2^2 - \|r\|_2^2 \right| \le \|r_j - r\|_2 (\|r_j\|_2 + \|r\|_2) \to 0, \\
\left| \int (r_j^4 - r^4) \right| \le C \|r_j - r\|_4 (\|r_j\|_4^3 + \|r\|_4^3) \to 0.
\end{gather*}
In particular, the negative quartic contribution is continuous along this sequence.

More precisely, after discarding finitely many terms, $E_{-\gamma}(r_n)\leq E_{-\gamma}(r_0)+1$ and
\begin{equation*}
\int |\nabla r_n|^2 \le \frac{2(E_{-\gamma}(r_0) + 1)}{1 - N/N_*},\ \int V r_n^2 \le 2(E_{-\gamma}(r_0) + 1).
\end{equation*}
By the compact embedding $H_V\hookrightarrow L^q(\mathbb R^2)$,
$2\leq q<\infty$, up to a subsequence, we have
\[
\begin{aligned}
    r_n&\rightharpoonup r
    &&\text{weakly in }H_V,\\
    r_n&\longrightarrow r
    &&\text{strongly in }L^2(\mathbb R^2)\cap L^4(\mathbb R^2).
\end{aligned}
\]
In particular,
\[
    \|r\|_2^2=\lim_{n\to\infty}\|r_n\|_2^2=N,
    \
    \int_{\mathbb R^2}r_n^4\,dx
    \longrightarrow\int_{\mathbb R^2}r^4\,dx.
\]
By the weak lower semicontinuity of $T$ and $P$, we have
\[
    e_{-\gamma}(N)
    \leq E_{-\gamma}(r)
    \leq\liminf_{n\to\infty}E_{-\gamma}(r_n)
    =e_{-\gamma}(N).
\]
Hence
\[
    E_{-\gamma}(|r|)=E_{-\gamma}(r)=e_{-\gamma}(N).
\]
The strong maximum principle yields $|r|>0$ in $\mathbb R^2$.

Although the coercivity estimate degenerates as $N\uparrow N_*$,
for each fixed $N\in(0,N_*)$ we have
\[
    e(N)=E_{-\gamma}(r)
    \geq\frac12\left(1-\frac{N}{N_*}\right)T(r)>0,
\]
since $T(r)=0,$ we have  $r=0,$ contradicting $\|r\|_2^2=N$.
By Theorem~\ref{t}, we have
\[
    c(M/N)r\in\mathcal A_{N,M},\
    E_F(c(M/N)r)=e(N)=m_F(N,M),
    \ |M|\leq FN.
\]
Fix $x_0\in\mathbb R^2$ such that $V(x_0)=0$ and set
$
    r_\varepsilon(x)
    :=\sqrt{\frac{N}{a_*}}\,
    \varepsilon^{-1}
    Q\left(\frac{x-x_0}{\varepsilon}\right).
$
Then
\[
\begin{aligned}
    \|r_\varepsilon\|_2^2=N,\
    T(r_\varepsilon)=\frac{N}{\varepsilon^2},\
    \|r_\varepsilon\|_4^4
    &=\frac{2N^2}{a_*\varepsilon^2}.
\end{aligned}
\]
Consequently,
$
    \frac12T(r_\varepsilon)
    -\frac{\gamma}{4}\|r_\varepsilon\|_4^4
    =\frac{N}{2\varepsilon^2}
    \left(1-\frac{N}{N_*}\right),
$
which vanishes identically at $N=N_*$. To avoid any growth restriction on $V$ at infinity,
we localize and renormalize $r_\varepsilon$ in $B_d(x_0)$
so that
\[
    \|r_\varepsilon\|_2^2=N,\
    \operatorname{supp}r_\varepsilon\subset B_d(x_0),
    \
    P(r_\varepsilon)
    \leq N\sup_{B_d(x_0)}V.
\]
\textbf{\textit{Step 3}} Denote the uncut profile by $f_\varepsilon$. The substitution $y=(x-x_0)/\varepsilon$, $dx=\varepsilon^2\,dy$, gives
\begin{gather*}
\|f_\varepsilon\|_2^2 = (N/a_*) \int Q^2 = N, \ T(f_\varepsilon) = (N/a_*) \varepsilon^{-2} \int |\nabla Q|^2 = N \varepsilon^{-2}, \\ U(f_\varepsilon) = (N^2/a_*^2) \varepsilon^{-2} \int Q^4 = (2N^2/a_*) \varepsilon^{-2}.
\end{gather*}
Therefore
$
\tfrac12 T(f_\varepsilon)-\tfrac{\gamma}{4}U(f_\varepsilon)
=\frac{N}{2\varepsilon^2}\left(1-\frac{N}{N_*}\right).
$
Choose $\xi_d\in C_c^\infty(B_d(x_0))$ with $0\leq\xi_d\leq1$, $\xi_d=1$ on $B_{d/2}(x_0)$ and $|\nabla\xi_d|\leq C/d$. Set
\begin{equation*}
\tilde{r}_\varepsilon(x) = \sqrt{\frac{N}{a_*}} \varepsilon^{-1} \xi_d(x) Q\left( \frac{x - x_0}{\varepsilon} \right), \ h_\varepsilon = \left( \frac{N}{\|\tilde{r}_\varepsilon\|_2^2} \right)^{1/2}, \ r_\varepsilon = h_\varepsilon \tilde{r}_\varepsilon.
\end{equation*}
For fixed $d>0$, the exponential decay of $Q$ gives
\[
\begin{aligned}
0\leq N-\|\tilde r_\varepsilon\|_2^2\leq\frac{N}{a_*}\int_{|y|\geq d/(2\varepsilon)}Q^2=O_d(e^{-c_d/\varepsilon}),\ h_\varepsilon&=1+O_d(e^{-c_d/\varepsilon}),\
 h_\varepsilon^j=1+O_d(e^{-c_d/\varepsilon})\ (j=2,4).
\end{aligned}
\]
For the gradient term, we have
\[
|\nabla (\xi_d f_\varepsilon)|^2 = \xi_d^2 |\nabla f_\varepsilon|^2 + 2 \xi_d f_\varepsilon \nabla \xi_d \cdot \nabla f_\varepsilon + f_\varepsilon^2 |\nabla \xi_d|^2.
\]
The errors are supported in $\Omega_d=\{|x-x_0|\geq d/2\}$. By Cauchy--Schwarz inequality, we have
\[
\begin{aligned}
\left|T(\xi_df_\varepsilon)-T(f_\varepsilon)\right|
 &\leq 2\int_{\Omega_d}|\nabla f_\varepsilon|^2+
 2\|\nabla\xi_d\|_\infty^2\int_{\Omega_d} f_\varepsilon^2,\ 0\leq U(f_\varepsilon)-U(\xi_df_\varepsilon)&\leq\int_{\Omega_d}f_\varepsilon^4.
\end{aligned}
\]
Using the weighted tail bounds following Lemma~\ref{L5}, we find
\begin{equation*}
\begin{gathered}
\int |\nabla r_\varepsilon|^2 = \frac{N}{\varepsilon^2} + O_d(\varepsilon^{-2} e^{-c_d/\varepsilon}), \ \int r_\varepsilon^4 = \frac{2N^2}{a_* \varepsilon^2} + O_d(\varepsilon^{-2} e^{-c_d/\varepsilon}).
\end{gathered}
\end{equation*}
Since $\operatorname{supp}r_\varepsilon\subset B_d(x_0)$, we obtain
$
0 \le \frac{1}{2} \int V r_\varepsilon^2 \le \frac{N}{2} \sup_{B_d(x_0)} V.
$
At $N=N_*$, letting $\varepsilon\downarrow0$ with $d$ fixed gives
$
0 \le e(N_*) \le \frac{N_*}{2} \sup_{B_d(x_0)} V
$
for every $d>0$. Continuity at $x_0$ now gives $e(N_*)=0$ as $d\downarrow0$.\\
\textbf{\textit{Step 4}} Suppose $r\geq0$ attains $e(N_*)$. Then
$
0=2e(N_*)=\underbrace{T(r)-\frac{a_*}{2N_*}U(r)}_{\geq0}+
\underbrace{P(r)}_{\geq0},\ P(r)=0.
$
The strong maximum principle gives $r>0$. By confinement and continuity there is a ball $B'$ on which $V\geq v_1>0$ and $r\geq r_1>0$. Thus
$
P(r) \ge \int_{B'} V r^2 \ge v_1 r_1^2 |B'| > 0,
$
a contradiction. Alternatively, equality in Lemma~\ref{L5} gives
\[
r(x)=aQ(t(x-y))>0,\ P(r)=0\ \Longrightarrow\ V=0\ \text{a.e.}
\]
Both arguments apply irrespective of the measure of $V^{-1}(0)$.\\
\textbf{\textit{Step 5}} For $N>N_*$ set $c_N=\frac N2(N/N_*-1)>0$. The expansion in Step 3 gives
\begin{equation*}
\begin{aligned}
\frac{1}{2} \int |\nabla r_\varepsilon|^2 - (\gamma/4) \int r_\varepsilon^4 = [N/(2\varepsilon^2)](1 - N/N_*) + o(\varepsilon^{-2}).
\end{aligned}
\end{equation*}
Since $\operatorname{supp}r_\varepsilon\subset B_d(x_0)$, we have
$
    0\leq P(r_\varepsilon)
    \leq N\sup_{B_d(x_0)}V=O(1).
$
Consequently,
\[
    \varepsilon^2E_{-\gamma}(r_\varepsilon)
    \longrightarrow
    \frac{N}{2}\left(1-\frac{N}{N_*}\right)
    =-c_N<0,
    \ \varepsilon\downarrow0,
\]
whence $e_{-\gamma}(N)=-\infty$ for $N>N_*$. If $\min_{\mathbb R^2}V=v_0>0$, set $\widehat V:=V-v_0$.
Then
\[
    E_{-\gamma}(r)
    =\frac12T(r)-\frac{\gamma}{4}\|r\|_4^4
    +\frac12\int_{\mathbb R^2}\widehat V r^2\,dx
    +\frac{Nv_0}{2}.
\]
The preceding argument yields
$
    e_{-\gamma}(N_*)=\frac{N_*v_0}{2}.
$
If the infimum were attained by some $r\geq0$, then
\[
    \frac12T(r)=\frac{\gamma}{4}\|r\|_4^4,
    \
    \int_{\mathbb R^2}\widehat V r^2\,dx=0.
\]
By the equality characterization of the sharp
Gagliardo--Nirenberg inequality, we have
\[
    r(x)=aQ(t(x-y))>0,
   \ a,t>0,\ y\in\mathbb R^2.
\]
Hence $ \widehat V\equiv0,$ which implies that $V\equiv v_0,$
contradicting $\displaystyle\lim_{|x|\to\infty}V(x)=+\infty$. For either minimum value, at supercritical mass we have
\begin{equation*}
E_{-\gamma}(r_\varepsilon) = \frac{N}{2\varepsilon^2} \left( 1 - \frac{N}{N_*} \right) + O_d(\varepsilon^{-2} e^{-c_d/\varepsilon}) + O_d(1).
\end{equation*}
Thus $E_F(c(M/N)r_\varepsilon)=E_{-\gamma}(r_\varepsilon)\to-\infty$ at fixed mass and magnetization. Finally,
\[
E_b^V(r)=E_b^{\widehat V}(r)+\tfrac12Nv_0,\
 m_F^V(N_*,M)=\tfrac12N_*v_0.
\]
The shift preserves the minimizing set at every mass.
\end{proof}
\section{Proof of Theorem \ref{T4}}\label{S3}
\begin{proof}[Proof of Theorem \ref{T4}]
\textbf{\textit{Step 1}} Let $b\geq0$. For $\|r\|_2^2=N$, we have
\[
2E_b(r)=\|r\|_V^2-N+\tfrac b2\|r\|_4^4\geq\|r\|_V^2-N.
\]
Thus, every minimizing sequence is bounded in $H_V$. By Lemma~\ref{L7},  we have
\[
r_j\rightharpoonup r\ \text{in }H_V,\ r_j\to r\ \text{in }L^2\cap L^4,\
 e_b(N)\leq E_b(|r|)\leq\liminf_j E_b(r_j)=e_b(N).
\]
The strong maximum principle yields a positive minimizer.\\

\textbf{\textit{Step 2}} Let $n_j=r_j^2$ for positive minimizers $r_j$, $j=1,2$, and $n=tn_1+(1-t)n_2$, $0<t<1$. Apply Cauchy--Schwarz to
$
\left( \sqrt{t n_1}, \sqrt{(1 - t) n_2} \right), \ \left( \frac{\sqrt{t} \partial_i n_1}{\sqrt{n_1}}, \frac{\sqrt{1 - t} \partial_i n_2}{\sqrt{n_2}} \right).
$
The scalar product is $\partial_i n$. Hence
\[
\frac{|\partial_i n|^2}{n}\leq t\frac{|\partial_i n_1|^2}{n_1}
 +(1-t)\frac{|\partial_i n_2|^2}{n_2},\
|\nabla r_j|^2=\frac{|\nabla n_j|^2}{4n_j}.
\]
Summation over $i$ gives
\begin{equation*}
\begin{aligned}
|t \nabla n_1 + (1 - t) \nabla n_2|^2/n \le t |\nabla n_1|^2/n_1 + (1 - t) |\nabla n_2|^2/n_2.
\end{aligned}
\end{equation*}
Thus
\[
E_b(\sqrt n)=\frac18\int\frac{|\nabla n|^2}{n}+
 \frac12\int Vn+\frac b4\int n^2,\ \int n=N.
\]
The first term is convex, the second affine and the last strictly convex for $b>0$. In particular, the mass-preserving interpolation is
$
r_t = \sqrt{t r_1^2 + (1 - t) r_2^2}.
$
Since $P(r_t)=tP(r_1)+(1-t)P(r_2)$ and
\begin{equation*}
|\nabla r_t|^2 \le t |\nabla r_1|^2 + (1 - t) |\nabla r_2|^2,
\end{equation*}
we have $r_t\in H_V$. Moreover,
$
t n_1^2 + (1 - t) n_2^2 - (t n_1 + (1 - t) n_2)^2 = t(1 - t)(n_1 - n_2)^2.
$
Consequently,
\begin{equation*}
E_b(r_t) \le t E_b(r_1) + (1 - t) E_b(r_2) - \frac{b}{4} t(1 - t) \|n_1 - n_2\|_2^2.
\end{equation*}
The strictness of this bound can also be quantified at the level of the kinetic energy.\\
\textbf{\textit{Step 3}} For $b>0$, minimality gives that
\[
e_b(N) \le E_b(r_t) \le e_b(N) - \frac{b}{4} t(1 - t) \|r_1^2 - r_2^2\|_2^2.
\]
More precisely, the redistribution identity gives
\[
\begin{aligned}
0\geq E_b(r_t)-e_b(N)&=-\frac{t(1-t)}2\int\frac{|r_1\nabla r_2-r_2\nabla r_1|^2}{r_t^2}-\frac{bt(1-t)}4\|r_1^2-r_2^2\|_2^2\geq0.
\end{aligned}
\]
Thus $r_1^2=r_2^2$ almost everywhere. Positivity and continuity yield $r_1=r_2$ everywhere.

For a complex minimizer $u$, equality in the modulus estimate gives $\int |u|^2|\nabla(u/|u|)|^2=0$, hence $u=e^{i\theta}r_1$.\\
\textbf{\textit{Step 4}} By compactness and the Rayleigh principle, we have
\[
\ell_0=\min_{\|u\|_2=1}\{T(u)+P(u)\},\
 H\psi_0=\ell_0\psi_0,\ \|\psi_0\|_2=1,\ \psi_0>0.
\]
Every real first eigenfunction $g$ has constant sign since $|g|$ is also a minimizer and is strictly positive. Orthogonality therefore excludes multiplicity. Consequently,
\[
e_0(N)=\tfrac12N\ell_0,\ W_N=\sqrt N\psi_0,\
 \Phi_{N,M}=c(M/N)W_N.
\]
Theorem~\ref{t} gives the full phase classification for both cases, without symmetry assumptions on $V$.
\end{proof}
\section{Proof of Theorem \ref{T5}}\label{S4}
\begin{proof}[Proof of Theorem \ref{T5}]
\textbf{\textit{Step 1}} Write $X=H_V(\mathbb R^2;\mathbb R)$, with real dual $X^*$. Set $E=E_{-\gamma}$. We identify $H=-\Delta+V$ with the form operator $H:X\to X^*$ given by
\[
(Hu)[h] = \int \nabla u \cdot \nabla h + \int V u h\  (u, h \in X).
\]
By Cauchy--Schwarz inequality, we have
\[
|(Hu)[h]|\leq\|u\|_V\|h\|_V,\ q_H(u):=(Hu)[u]=T(u)+P(u).
\]
Compactness of $X\hookrightarrow L^2$ yields a positive first eigenvalue $\ell_0=\min_{\|u\|_2=1}q_H(u)$ and
\begin{equation*}
\|u\|_V^2 = q_H(u) + \|u\|_2^2 \le (1 + \ell_0^{-1}) q_H(u).
\end{equation*}
The compact resolvent and simplicity argument above yield
$
0 < \ell_0 < \ell_1 \le \ell_2 \le \cdots \longrightarrow \infty
$
and a complete orthonormal system $(\psi_j)_{j\geq0}$ in $L^2$.
On $X_\perp=\{h\in X:\langle h,\psi_0\rangle=0\}$ the spectral gap yields
\begin{equation*}
q_H(h) - \ell_0 \|h\|_2^2 \ge (\ell_1 - \ell_0) \|h\|_2^2 \ (h \in X_\perp).
\end{equation*}
Since $\ell_1\|h\|_2^2\leq q_H(h)$, we have
\begin{equation*}
q_H(h) - \ell_0 \|h\|_2^2 \ge \left( 1 - \frac{\ell_0}{\ell_1} \right) q_H(h) \ge c \|h\|_V^2.
\end{equation*}
In particular, by the Lax--Milgram theorem $H-\ell_0:X_\perp\to X_\perp^*$ is an isomorphism.\\
\textbf{\textit{Step 2}} By Theorem~\ref{T3}, let $W_N>0$ minimize $E_{-\gamma}$ for $0<N<N_*$. Set $v_N=W_N/\sqrt N$. Then $\|v_N\|_2=1$ and
$
\frac{e(N)}{N} = \frac{1}{2} q_H(v_N) - \frac{\gamma N}{4} \int v_N^4.
$
Testing with $\sqrt N\psi_0$ gives $2e(N)/N\leq\ell_0-\gamma NI_4/2$. For every $\|v\|_2=1$, Lemma~\ref{L5} gives
\[
\begin{aligned}
\frac{2E(\sqrt{N} v)}{N} &= q_H(v) - \frac{\gamma N}{2} \int v^4 \ge q_H(v) - \frac{\gamma N}{a_*} \int |\nabla v|^2 \ge \left( 1 - \frac{\gamma N}{a_*} \right) q_H(v).
\end{aligned}
\]
Hence, for $N\leq N_*/2$, we have
$
0 \le q_H(v_N) - \ell_0 \le \frac{\ell_0 \gamma N/a_*}{1 - \gamma N/a_*} \le \frac{2\ell_0 \gamma}{a_*} N.
$
The bound is uniform over the entire minimizing set. In particular,
\begin{equation*}
\ell_0 \le q_H(v_N) \le \ell_0/(1 - \gamma N/a_*) = \ell_0 + O(N)
\end{equation*}
Decomposing $v_N=a_N\psi_0+r_N$, $r_N\perp\psi_0$, we obtain
\[
c\|r_N\|_V^2\leq q_H(r_N)-\ell_0\|r_N\|_2^2=q_H(v_N)-\ell_0=O(N),\
 a_N=\sqrt{1-\|r_N\|_2^2}.
\]
Equivalently, for any $N_n\downarrow0$ and positive minimizers $v_n=v_{N_n}$, Lemma~\ref{L7} gives that
\[
v_n\rightharpoonup v\ \text{in }X,\ \|v\|_2=1,\  v\geq0,\
 \ell_0\leq q_H(v)\leq\liminf_n q_H(v_n)=\ell_0.
\]
Thus $v=\psi_0$. Convergence of the form norms gives
\begin{equation*}
\|v_n - \psi_0\|_V^2 = \|v_n\|_V^2 + \|\psi_0\|_V^2 - 2(v_n, \psi_0)_V \longrightarrow 0,
\end{equation*}
since $\|v_n\|_V^2\to1+\ell_0=\|\psi_0\|_V^2$. Testing $Hv_N-\gamma Nv_N^3=\ell_Nv_N$ with $v_N$ yields $\ell_N\to\ell_0$.\\
\textbf{\textit{Step 3}} If a neighborhood $\mathcal U$ of $(\psi_0,\ell_0)$ failed to contain all normalized minimizers for small $N$, there would be $N_j\downarrow0$ and $(v_j,\ell_j')\notin\mathcal U$ with
$
\ell_j'=q_H(v_j)-\gamma N_j\|v_j\|_4^4 .
$
Step 2 gives $v_j\to\psi_0$ in $X$ and $N_j\|v_j\|_4^4\to0$, contradicting $(v_j,\ell_j')\notin\mathcal U$.

Consider the map $\mathcal F:\mathbb R\times X\times\mathbb R\to X^*\times\mathbb R$,
\begin{equation*}
\mathcal F(N,v,\ell)=\left(Hv-\gamma Nv^3-\ell v,\ \tfrac12(\|v\|_2^2-1)\right).
\end{equation*}
Since $\|v^3\|_{X^*}\leq C\|v\|_4^3$, we get  $\mathcal F$ is analytic and $\mathcal F(0,\psi_0,\ell_0)=0$.\\
\textbf{\textit{Step 4}} For $(h,s)\in X\times\mathbb R$, we have
\begin{gather*}
\mathcal{F}_1(N, v + th, \ell + ts) = \mathcal{F}_1(N, v, \ell) + t\{(H - \ell)h - 3\gamma N v^2 h - sv\} + O_{X^*}(t^2), \\
\mathcal{F}_2(N, v + th, \ell + ts) = \mathcal{F}_2(N, v, \ell) + t\langle v, h \rangle + \tfrac{1}{2} t^2 \|h\|_2^2.
\end{gather*}
The remainder of the first component equals
$
-t^2(3\gamma Nvh^2+sh)-\gamma Nt^3 h^3.
$
Indeed, for $\|k\|_V\leq1$, we have
\[
\begin{aligned}
\left|\int vh^2k\right|&\leq \|v\|_4\|h\|_4^2\|k\|_4
 \leq C\|v\|_V\|h\|_V^2,\  \left|\int h^3k\right|\leq\|h\|_4^3\|k\|_4\leq C\|h\|_V^3.
\end{aligned}
\]
Thus the remainder is $O_{X^*}(t^2)$ uniformly on bounded sets. Hence $\mathcal L:=D_{(v,\ell)}\mathcal F(0,\psi_0,\ell_0)$ is given by
\begin{equation*}
(h, s) \mapsto ((H - \ell_0)h - s\psi_0, \ \langle \psi_0, h \rangle)
\end{equation*}
Given $(f,g)\in X^*\times\mathbb R$, write $h=g\psi_0+h_\perp$. Testing the first equation against $\psi_0$ gives $s=-f[\psi_0]$. On the orthogonal complement, we have
\begin{equation*}
\begin{aligned}
&\langle h_\perp, (H - \ell_0)h_\perp \rangle \ge (1 - \ell_0/\ell_1)q_H(h_\perp) \ge c\|h_\perp\|_{H_V}^2.
\end{aligned}
\end{equation*}
Thus,  by Lax--Milgram theorem, we know that  the projected equation has a unique solution. To record the higher derivatives, introduce the trilinear map
$
\mathcal{T}(u_1, u_2, u_3)[h] = \int u_1 u_2 u_3 h
$
which satisfies
$
\|\mathcal T(u_1,u_2,u_3)\|_{X^*}\leq C\prod_{j=1}^3\|u_j\|_V.
$
The first three derivatives of $v\mapsto v^3$ are respectively
$$
3v^2 h, \ 6v h_1 h_2, \ 6h_1 h_2 h_3,
$$
with all higher derivatives identically zero. The map $(\ell,v)\mapsto\ell v$ is continuous bilinear. For the projected equation set
\begin{equation*}
f_\perp[h] = f[h] - f[\psi_0]\langle \psi_0, h \rangle.
\end{equation*}
Let $R_\perp$ denote the inverse on $X_\perp$. Then
$
h = g\psi_0 + R_\perp f_\perp, \ s = -f[\psi_0].
$
Indeed,
\[
\begin{aligned}
(H-\ell_0)h-s\psi_0 &= f_\perp+f[\psi_0]\psi_0=f,\
\langle\psi_0,h\rangle=g.
\end{aligned}
\]
If $f=g=0$, then $s=0$, $h\in X_\perp$ and
$
c\|h\|_V^2\leq q_H(h)-\ell_0\|h\|_2^2=0.
$\\
\textbf{\textit{Step 5}} The solution of $\mathcal L(h,s)=(f,g)$ satisfies
\[
\|h_\perp\|_V \le C \|f_\perp\|_{X_\perp^*} \le C' \|f\|_{X^*}, \ |s| \le \|f\|_{X^*} \|\psi_0\|_V.
\]
Thus $\mathcal L^{-1}$ is bounded. The analytic implicit function theorem gives neighborhoods $\mathcal I$ of $0$ and $\mathcal U$ of $(\psi_0,\ell_0)$ such that
$
\{(v,\ell)\in\mathcal U:\mathcal F(N,v,\ell)=0\}=\{(v(N),\ell(N))\},\ N\in\mathcal I.
$
By Step 3 every normalized positive minimizer belongs to $\mathcal U$ for $N>0$ sufficiently small. It follows that $W_N=\sqrt N v(N)$ is the unique positive minimizer. The smallness threshold depends only on the scalar problem.\\
\textbf{\textit{Step 6}} Differentiating $\|v(N)\|_2^2=1$ gives $\langle\psi_0,\chi\rangle=0$, where $\chi=v'(0)$. Differentiating the first equation yields
$
(H - \ell_0)\chi = \gamma \psi_0^3 + \ell'(0)\psi_0.
$
Testing against $\psi_0$ gives $0=\gamma I_4+\ell'(0)$, where $I_4=\int\psi_0^4$.
The linearized system is therefore
$$
(H-\ell_0)\chi=\gamma(\psi_0^3-I_4\psi_0),\ \langle\psi_0,\chi\rangle=0.
$$
Hence $\chi=\gamma R_\perp(\psi_0^3-I_4\psi_0)$.

Write $v_N=\psi_0+N\chi+N^2h_2+O_X(N^3)$. Since $\|v_N\|_2=1$ and
$$
q_H(v_N)-\ell_0=\langle v_N-\psi_0,(H-\ell_0)(v_N-\psi_0)\rangle.
$$
Thus
\begin{equation*}
\begin{gathered}
q_H(v_N) = \ell_0 + N^2 D + O(N^3), \ D = \langle \chi, (H - \ell_0)\chi \rangle,\ \int v_N^4 = I_4 + 4N \int \psi_0^3 \chi + O(N^2),\ D = \gamma \int \psi_0^3 \chi.
\end{gathered}
\end{equation*}
The cubic coefficient in $e(N)$ is $D/2-\gamma\int\psi_0^3\chi=-D/2$.\\
\textbf{\textit{Step 7}} Analyticity in $X$ gives the normalization identity
\[
\|v(N)\|_2^2 = 1 + 2N\langle \psi_0, \chi \rangle + N^2 \{\|\chi\|_2^2 + 2\langle \psi_0, h_2 \rangle\} + O(N^3).
\]
Equating powers of $N$ determines the longitudinal coefficients. More precisely, write
\begin{equation*}
v(N) = \psi_0 + N\chi + N^2 h_2 + N^3 h_3 + O_{H_V}(N^4).
\end{equation*}
The coefficients of $N,N^2,N^3$ in the normalization constraint give
\begin{equation*}
\langle \psi_0, \chi \rangle = 0, \ 2\langle \psi_0, h_2 \rangle = -\|\chi\|_2^2, \ \langle \psi_0, h_3 \rangle = -\langle \chi, h_2 \rangle.
\end{equation*}
Since $\langle H\psi_0,\chi\rangle=\ell_0\langle\psi_0,\chi\rangle=0$, the first nonzero correction to $q_H(v(N))$ is quadratic, with coefficient
\begin{equation*}
q_H(\chi) + 2\ell_0 \langle \psi_0, h_2 \rangle = q_H(\chi) - \ell_0 \|\chi\|_2^2 = D.
\end{equation*}
By multilinearity, we have
$$
\int v(N)^4=\int\psi_0^4+4N\int\psi_0^3\chi+N^2\left(6\int\psi_0^2\chi^2+4\int\psi_0^3 h_2\right)+O(N^3).
$$
In particular,
$
\int v(N)^4 = I_4 + 4N \int \psi_0^3 \chi + O(N^2).
$
Testing the equation for $\chi$ against $\chi$ yields $D=\gamma\int\psi_0^3\chi$. Hence
\begin{equation*}
\begin{aligned}
e(N) &= \frac{N}{2} \{\ell_0 + D N^2 + O(N^3)\} - \frac{\gamma N^2}{4} \left\{ I_4 + 4N \int \psi_0^3 \chi + O(N^2) \right\} \\
&= \frac{\ell_0 N}{2} - \frac{\gamma I_4 N^2}{4} - \frac{D N^3}{2} + O(N^4).
\end{aligned}
\end{equation*}
The quadratic and quartic remainders contribute $O(N^4)$ to the energy.

 Indeed, with $R_N=v_N-\psi_0-N\chi-N^2h_2$, we have
\[
\begin{aligned}
\|R_N\|_V\leq CN^3,\ |(Hu)[R_N]|\leq CN^3\|u\|_V,\ \left|\int (v_N^4-\psi_0^4-4N\psi_0^3\chi)\right|\leq CN^2(1+\|\chi\|_V+\|h_2\|_V)^4.
\end{aligned}
\]
Expanding in the eigenbasis of $H$ gives that
$$
\chi = \gamma \sum_{j \ge 1} \frac{\int \psi_0^3 \psi_j}{\ell_j - \ell_0} \psi_j, \ D = \gamma^2 \sum_{j \ge 1} \frac{|\int \psi_0^3 \psi_j|^2}{\ell_j - \ell_0}.
$$
Both series converge in their respective norms, since $\psi_0^3\in L^2$ and
$
\sum_{j\geq1}\frac{(1+\ell_j)|\langle\psi_0^3,\psi_j\rangle|^2}{(\ell_j-\ell_0)^2}
\leq C\|\psi_0^3\|_2^2.
$\\

\textbf{\textit{Step 8}} Returning to the prescribed mass yields
$
W_N = \sqrt{N} \psi_0 + N^{3/2} \chi + O_{H_V}(N^{5/2}).
$
For every $|\eta|\leq F$, we have
\[
\|c(\eta) f\|_{H_V^{2F+1}}^2 = \sum_m c_m(\eta)^2 \|f\|_V^2 = \|f\|_V^2.
\]
Therefore
\[
\sup_{|\eta|\leq F}\|\Phi_{N,\eta}-\sqrt N c(\eta)\psi_0\|_{H_V^n}
 =\sqrt N\|v_N-\psi_0\|_V=O(N^{3/2}).
\]
The first correction is $N^{3/2}c(\eta)\chi$, uniformly in $\eta$. To determine the next term in the multiplier, write
\begin{equation*}
\ell(N) = \ell_0 + \ell^{(1)} N + \ell^{(2)} N^2 + O(N^3), \ v(N) = \psi_0 + N\chi + N^2 h_2 + O_{H_V}(N^3).
\end{equation*}
Substitution into $Hv-\gamma Nv^3=\ell v$ at order $N^2$ gives
$$
(H - \ell_0)h_2 = 3\gamma \psi_0^2 \chi - \gamma I_4 \chi + \ell^{(2)} \psi_0.
$$
Pairing with $\psi_0$ and using $\chi\perp\psi_0$, we find
$
\ell^{(2)} = -3\gamma \int \psi_0^3 \chi = -3D.
$
Consequently,
\begin{equation*}
\ell(N) = \ell_0 - \gamma I_4 N - 3D N^2 + O(N^3).
\end{equation*}
The normalization and the inverse on $X_\perp$ give
$$
h_2 = -\frac{\|\chi\|_2^2}{2} \psi_0 + R_\perp (3\gamma \psi_0^2 \chi - \gamma I_4 \chi - 3D\psi_0).
$$
The argument of $R_\perp$ annihilates $\psi_0$ by the identity for $D$. Finally, differentiating along $W(N)=\sqrt N v(N)$ gives
\begin{equation*}
\frac{dE(W(N))}{dN} = E'(W(N))[W'(N)] = \ell(N) \langle W(N), W'(N) \rangle = \frac{\ell(N)}{2},
\end{equation*}
since $2\langle W(N),W'(N)\rangle=1$. Integrating from $0$ to $N$ yields
\[
\begin{aligned}
e(N)&=\tfrac12\int_0^N\left(\ell_0-\gamma I_4 t-3Dt^2+O(t^3)\right)\,dt=\tfrac12\ell_0 N-\tfrac14\gamma I_4N^2-\tfrac12 DN^3+O(N^4).
\end{aligned}
\]
\end{proof}
\section{Proof of Theorem \ref{T6}}\label{S5}
\begin{proof}[Proof of Theorem \ref{T6}]
\textbf{\textit{Step 1}} Fix $N>0$ and a positive scalar minimizer $r$ of mass $N$. For $M\uparrow FN$ set
$$
d=\frac{FN-M}{2FN},\ p=1-d,\ \eta=F(1-2d).
$$
For $0\leq k\leq2F$, Theorem~\ref{t} gives that
\[
\varphi_{F-k}=\sqrt{\binom{2F}{k}}(1-d)^{F-k/2}d^{k/2}r,\
 \|\varphi_{F-k}\|_2^2=N\binom{2F}{k}(1-d)^{2F-k}d^k.
\]
In particular,
$
d^{-k/2} \varphi_{F-k} \to \sqrt{\binom{2F}{k}} r \ (k \ge 1)
$
in every normed function space containing $r$. For complex representatives the same assertion holds for $|\varphi_{F-k}|$.\\
\textbf{\textit{Step 2}} For $X=H_V$ or $L^q$ with $r\in L^q$, homogeneity gives
\begin{gather*}
\|\varphi_{F-k}\|_X = \sqrt{\binom{2F}{k}} (1 - d)^{F-k/2} d^{k/2} \|r\|_X, \ d^{-k/2} \|\varphi_{F-k}\|_X \longrightarrow \sqrt{\binom{2F}{k}} \|r\|_X.
\end{gather*}
Since $\|r\|_X>0$, the limit is strictly positive. In particular,
\[
\|\varphi_F-r\|_X=(1-(1-d)^F)\|r\|_X,\
 \|\varphi_{F-k}\|_X\asymp d^{k/2}\quad(1\leq k\leq2F).
\]
\textbf{\textit{Step 3}} Put $a_k=F-k/2$ and $g_k(d)=(1-d)^{a_k}$. On $[0,1/2]$, we have
\[
g_k'(d) = -a_k(1 - d)^{a_k - 1}, \ g_k''(d) = a_k(a_k - 1)(1 - d)^{a_k - 2}.
\]
Since $\max_{0\leq k\leq2F}\|g_k''\|_{L^\infty(0,1/2)}<\infty$, we have
\[
g_k(d) = 1 - a_k d + \int_0^d (d - t) g_k''(t) \, dt, \ |g_k(d) - 1 + a_k d| \le C_F d^2.
\]
Taking $k=0$ yields $\varphi_F=(1-Fd+O_F(d^2))r$. In general, suppressing the dependence of $\eta$ on $d$,
\begin{equation*}
c_{F-k}(d) = \sqrt{\binom{2F}{k}} d^{k/2} \left[ 1 - \left( F - \frac{k}{2} \right) d + O_F(d^2) \right].
\end{equation*}
Thus, we have
\begin{equation*}
\left\| d^{-k/2} \varphi_{F-k} - \sqrt{\binom{2F}{k}} r \right\|_X \le C_F d \|r\|_X.
\end{equation*}
The total mass outside the dominant component is
\begin{equation*}
\sum_{k=1}^{2F} \|\varphi_{F-k}\|_2^2 = N\{1 - (1 - d)^{2F}\} = 2FNd + O_F(Nd^2).
\end{equation*}
\textbf{\textit{Step 4}} Summation of the component masses gives
\begin{gather*}
\sum_{k=0}^{2F} \|\varphi_{F-k}\|_2^2 = N \sum_{k=0}^{2F} \binom{2F}{k} (1 - d)^{2F-k} d^k = N, \\
\sum_{k=0}^{2F} k \|\varphi_{F-k}\|_2^2 = 2FN d \sum_{k=1}^{2F} \binom{2F-1}{k-1} (1 - d)^{2F-k} d^{k-1} = 2FN d [(1 - d) + d]^{2F-1} = 2FN d.
\end{gather*}
Here $k\binom{2F}{k}=2F\binom{2F-1}{k-1}$. In particular,
$$
\|\varphi_{F-1}\|_2^2 = 2FN d(1 - d)^{2F-1} = 2FN d + O_F(Nd^2),
$$
whereas $\sum_{k=2}^{2F}\|\varphi_{F-k}\|_2^2=O_F(Nd^2)$.
The weighted deficit is
$
FN - M = \sum_{k=1}^{2F} k \|\varphi_{F-k}\|_2^2 = 2FN d.
$\\
\textbf{\textit{Step 5}} Let $N\uparrow N_*$ and $0<d_N=(FN-M_N)/(2FN)\to0$. Suppose $\varepsilon_N W_N(z_N)\to K_0>0$ for a maximum point $z_N$. Then
\begin{equation*}
\begin{aligned}
\varepsilon_N d_N^{-k/2} |\varphi_{F-k,N}(z_N)| &= \sqrt{\binom{2F}{k}} (1 - d_N)^{F-k/2} \varepsilon_N W_N(z_N) \longrightarrow \sqrt{\binom{2F}{k}} K_0.
\end{aligned}
\end{equation*}
With $B_k=\sqrt{\binom{2F}{k}}$ and $R_{k,N}=d_N^{k/2}/\varepsilon_N$, we have
$
\|\varphi_{F-k,N}\|_\infty=(B_kK_0+o(1))R_{k,N}.
$
Thus for $1\leq k\leq2F$, we get
\[
\begin{aligned}
\|\varphi_{F-k,N}\|_\infty\to\begin{cases}
0,&R_{k,N}\to0,\\ B_kK_0L,&R_{k,N}\to L\in(0,\infty),\\
+\infty,&R_{k,N}\to+\infty .
\end{cases}
\end{aligned}
\]
In the two settings of Theorem~\ref{T7}, the scalar estimate proved independently below gives
\begin{equation*}
\varepsilon_N d_N^{-k/2} |\varphi_{F-k,N}(z_N)| \longrightarrow \sqrt{\binom{2F}{k}} \sqrt{\frac{N_*}{a_*}} Q(0).
\end{equation*}
The normalized ratio requires $d_N>0$. At $d_N=0$, $\varphi_{F-k,N}\equiv0$ for $k\geq1$.\\
\textbf{\textit{Step 6}} As $M\downarrow-FN$, put $\tilde d=(FN+M)/(2FN)$. Replacing $(m,M)$ by $(-m,-M)$ gives that
\[
c_{-F+k} = \sqrt{\binom{2F}{k}} \tilde{d}^{k/2} (1 - \tilde{d})^{F-k/2}.
\]
In particular,
\[
\|\varphi_{-F+k}\|_2^2=N\binom{2F}{k}\tilde d^k(1-\tilde d)^{2F-k},
 \ \sum_{k=1}^{2F}k\|\varphi_{-F+k}\|_2^2=FN+M.
\]
In the joint limit the same alternatives hold with $R_{k,N}$ replaced by $\tilde d_N^{k/2}/\varepsilon_N$. For fixed $N$, every assertion holds along the family generated by any one scalar minimizer. The population identities are independent of that choice.
\end{proof}
\section{Proof of Theorem \ref{T7}}\label{S6}
We first establish compactness modulo translations and mass-preserving dilations.
\begin{lemma}\label{L8}
Suppose $V\geq0$ is continuous and coercive, with $\min V=0$. Let $W_N$ be any positive minimizer of mass $N<N_*$. Then, as $N\uparrow N_*$, we have
\[
e(N)\to0,\ \int V W_N^2\to0,\ \|\nabla W_N\|_2^2\to\infty.
\]
Set
$
u_N = W_N/\sqrt{N}, \ a_N = \gamma N, \ s_N = \left( \int |\nabla u_N|^2 \right)^{-1/2} \to 0.
$
Along a subsequence there exist $y_N\in\mathbb R^2$ such that
\begin{equation*}
w_N(x) = s_N u_N(y_N + s_N x) \longrightarrow Q(x)/\sqrt{a_*}\ \text{strongly in } H^1.
\end{equation*}
The centers are bounded and each accumulation point belongs to $V^{-1}(0)$. Moreover, $HW_N-\gamma W_N^3=\ell_NW_N,$ which implies that
$
s_N^2\ell_N\to-1.
$
\end{lemma}
\begin{proof}
\textbf{\textit{Step 1}} Write $E=E_{-\gamma}$. Given $\epsilon>0$, choose $r_\epsilon$ of mass $N_*$ with $0\leq E(r_\epsilon)<\epsilon$. For $t=N/N_*$, we have
$
E(\sqrt{t} r_\epsilon) = \frac{t}{2} \{T(r_\epsilon) + P(r_\epsilon)\} - \frac{\gamma t^2}{4} U(r_\epsilon) \longrightarrow E(r_\epsilon)
$
as $t\uparrow1$. Since $\|\sqrt t r_\epsilon\|_2^2=N$, we get
\[
0\leq\liminf_{N\uparrow N_*}e(N)\leq\limsup_{N\uparrow N_*}e(N)
 \leq E(r_\epsilon)<\epsilon.
\]
Letting $\epsilon\downarrow0$ and using Lemma~\ref{L5}, we obtain
\[
0\leq \delta_N T(W_N)+P(W_N)\leq 2e(N)\to0.
\]
In particular, $P_N:=P(u_N)=o(1)$.

\textbf{\textit{Step 2}} If $T(W_N)$ were bounded along a subsequence, Lemma~\ref{L7} would yield
\[
W_N\rightharpoonup W\text{ in }H_V,\ W_N\to W\text{ in }L^2\cap L^4,\ \|W\|_2^2=N_*.
\]
Then $0\leq E(W)\leq\liminf E(W_N)=0$, contradicting Theorem~\ref{T3}. Thus $s_N\to0$. For arbitrary $y\in\mathbb R^2$ put $w(x)=s_Nu_N(y+s_Nx)$. A change of variables gives that
\[
\int w^2 = \int u_N^2 = 1, \ \int |\nabla w|^2 = s_N^2 \int |\nabla u_N|^2 = 1, \ \int w^4 = s_N^2 \int u_N^4.
\]
Both quadratic norms are normalized, and the optimal quotient is invariant under this rescaling.
With $w=w_N$ define
$
D_N = 1 - (a_*/2) \int w_N^4 \ge 0, \
P_N = \int V u_N^2
$, we have
\begin{equation*}
e(N)/N = \frac{1}{2} s_N^{-2} [\delta_N + (1 - \delta_N) D_N] + \frac{1}{2} P_N.
\end{equation*}
Since $e(N)\to0$, $s_N\to0$ and $N\to N_*>0$, we obtain $D_N\to0$. Indeed, for the rescaled functions, we have
\begin{equation*}
\|w_N\|_2^2 = \|\nabla w_N\|_2^2 = 1, \ \int u_N^4 = s_N^{-2} \int w_N^4.
\end{equation*}
Since $a_N=\gamma N=a_*(1-\delta_N)$, we have
\begin{equation*}
\begin{aligned}
\frac{1}{2} \int |\nabla u_N|^2 - \frac{a_N}{4} \int u_N^4 &= \frac{1}{2s_N^2} \left[ 1 - (1 - \delta_N) \frac{a_*}{2} \int w_N^4 \right] = \frac{1}{2s_N^2} \{ \delta_N + (1 - \delta_N) D_N \}.
\end{aligned}
\end{equation*}
Both contributions are nonnegative. Thus
\begin{equation*}
\delta_N \le \frac{2s_N^2 e(N)}{N}, \ D_N \le \frac{2s_N^2 e(N)}{N(1 - \delta_N)}.
\end{equation*}
The sharper estimate $D_N=o(\delta_N)$ will follow from the matching energy bounds for each potential.\\
\textbf{\textit{Step 3}} The normalized nonnegative functions satisfy
\[
0 \le D_N \le \frac{2s_N^2 e(N)}{N(1 - \delta_N)} \longrightarrow 0, \ \delta_N = 1 - N/N_* \downarrow 0.
\]
Hence $\int w_N^4\to2/a_*$. Lemma~\ref{L5} gives translations $x_N$ in the rescaled variables for which
\[
s_Nu_N(s_Nx_N+s_N\,\cdot)\to Q_0:=Q/\sqrt{a_*}\quad\text{strongly in }H^1.
\]
Taking $y_N=s_Nx_N$, we have $w_N=s_Nu_N(y_N+s_N\,\cdot)$. Choose $R>0$ such that $\int_{B_R}w_N^2\geq c_0>0$ for large $N$. Then
$
P_N=\int V(y_N+s_N x)w_N^2(x)\,dx
\geq c_0\inf_{B_{Rs_N}(y_N)}V.
$
The identity for the multiplier follows by testing the normalized equation with $u_N$, we have
\begin{equation*}
\ell_N s_N^2 = 1 + s_N^2 P_N - a_N \int w_N^4 \to -1
\end{equation*}
where the limit uses $a_N\to a_*$ and $\int w_N^4\to2/a_*$. If $|y_N|\to\infty$ along a subsequence, confinement gives
\begin{equation*}
P_N \ge \left( \inf_{x \in y_N + s_N B_R} V(x) \right) \int_{B_R} w_N^2 \longrightarrow \infty,
\end{equation*}
contradicting $P_N\to0$. For $y_N\to y_*$, local uniform convergence gives that
\[
0=\lim P_N\geq V(y_*)\int_{B_R}Q_0^2,\ V(y_*)=0.
\]
Finally $s_N^2P_N=o(1)$, and the sign of the limiting multiplier is fixed by
\begin{equation*}
s_N^2 \ell_N \longrightarrow 1 - a_* \frac{2}{a_*} = -1.
\end{equation*}
In particular, $\ell_N<0$ near the threshold and the rescaled equation becomes
\[
-\Delta w_N+s_N^2(V(y_N+s_Nx)-\ell_N)w_N=a_Nw_N^3,\
 -\Delta Q_0+Q_0=a_*Q_0^3.
\]
\end{proof}
\begin{proof}[Proof of Theorem~\ref{T7}\textup{(i)}]
\textbf{\textit{Step 1}} Let $r^*$ denote the symmetric decreasing rearrangement of $r\geq0$. By the P\'olya--Szeg\H{o} inequality and equimeasurability, we have
\[
E(r) - E(r^*) = \frac{1}{2} \{ T(r) - T(r^*) \} + \frac{1}{2} \{ P(r) - P(r^*) \} \ge 0.
\]
For a minimizer both nonnegative differences vanish. Indeed, $|\{r^2>t\}|=|\{(r^*)^2>t\}|$ and $\{(r^*)^2>t\}$ is a centered ball up to null sets. The layer-cake representation gives
\begin{equation*}
\int |x|^p r^2(x)\,dx=\int_0^\infty\left(\int_{\{r^2>t\}}|x|^p\,dx\right)dt.
\end{equation*}
Strict radial increase of the weight implies uniqueness of the optimal level sets. To see this, let $0<|E|=|B_R|<\infty$ and $B=B_R(0)$. Then
\begin{equation*}
\int_E |x|^p - \int_B |x|^p = \int_{E \setminus B} (|x|^p - R^p) + \int_{B \setminus E} (R^p - |x|^p) \ge 0.
\end{equation*}
Equality holds precisely when $|E\mathbin{\triangle}B|=0$, since the sphere $|x|=R$ has measure zero. Applying this identity at each level and using Tonelli's theorem yields $P(r)=P(r^*)$, which implies that
\[
 \int_0^\infty|\{r^2>t\}\mathbin{\triangle}\{(r^*)^2>t\}|\,dt=0.
\]
Thus $r=r^*$ almost everywhere and, by continuity, the minimizer is radially nonincreasing about the origin. Taking $y_N=0$ and $w_N=s_Nu_N(s_N\,\cdot)$, we claim that
$
\int_{|x| > R} w_N^4 \le 1/(\pi R^2)
$
This uniform bound and local compactness imply strong $L^4$ convergence along subsequences. Indeed, radial monotonicity gives
$
\pi R^2 w_N(R)^2 \le \int_{B_R} w_N^2 \le 1.
$
and therefore
\begin{equation*}
\int_{|x| > R} w_N^4 \le \sup_{|x| > R} w_N^2 \int_{|x| > R} w_N^2 \le \frac{1}{\pi R^2}.
\end{equation*}
If $w_N\rightharpoonup w$ in $H^1$, set $m=\|w\|_2^2$, $t=\|\nabla w\|_2^2$.
For fixed $R$ the local $L^4$ convergence and uniform tail estimate yield
\[
\limsup_{N\uparrow N_*}\|w_N-w\|_4^4
 \leq 8\limsup_{N\uparrow N_*}\int_{|x|>R}w_N^4+8\int_{|x|>R}w^4
 \leq\frac{16}{\pi R^2}.
\]
Hence $\|w\|_4^4=2/a_*$. Lemma~\ref{L5} gives
$
\frac{2}{a_*} \le \frac{2}{a_*} tm \le \frac{2}{a_*}.
$
Necessarily $m=t=1$. Thus $w_N\to Q_0$ in $H^1$ without translations, and uniqueness of the limit removes the subsequence. For any $p>0$, including $0<p<1$, set
\[
C_p=\int |x|^pQ_0^2,\
 r_{N,\varepsilon}(x)=\frac{\sqrt N}{\varepsilon}Q_0(x/\varepsilon).
\]
Exponential decay gives $r_{N,\varepsilon}\in H_V$ and
\begin{equation*}
E_{-\gamma}(r_{N,\varepsilon}) = (N/2)[\delta_N \varepsilon^{-2} + C_p \varepsilon^p]
\end{equation*}
\textbf{\textit{Step 2}} For $g(\varepsilon)=\delta_N\varepsilon^{-2}+C_p\varepsilon^p$, we have
\[
g'(\varepsilon) = -2\delta_N \varepsilon^{-3} + p C_p \varepsilon^{p-1} = \varepsilon^{-3} (p C_p \varepsilon^{p+2} - 2\delta_N).
\]
Hence $g$ has a unique minimum at $\varepsilon_N=(2\delta_N/(pC_p))^{1/(p+2)}$ and
\[
\delta_N \varepsilon_N^{-2} = (p C_p/2) \varepsilon_N^p, \ \frac{N}{2} g(\varepsilon_N) = \frac{N(p + 2)}{4} C_p \left( \frac{2\delta_N}{p C_p} \right)^{p/(p+2)}.
\]
In particular, $e(N)\leq Ng(\varepsilon_N)/2$. At the intrinsic scale $s_N$, the potential energy is
\[
P_N=s_N^p C_N,\ C_N:=\int |x|^p w_N^2(x)\,dx.
\]
Fatou's lemma yields $\liminf C_N\geq C_p$. The exact decomposition becomes
\begin{equation*}
e(N)/N = \frac{1}{2} [\delta_N s_N^{-2} + (1 - \delta_N) D_N s_N^{-2} + C_N s_N^p] .
\end{equation*}
\textbf{\textit{Step 3}} Set $K_p=(p+2)C_p(2/(pC_p))^{p/(p+2)}/4$. Since $C_N\geq C_p/2$, we have $$\frac{\delta_N}{2s_N^2} \le K_p \delta_N^{p/(p+2)},\ \frac{C_p}{4} s_N^p \le K_p \delta_N^{p/(p+2)}, $$ which implies that $$s_N \ge (2K_p)^{-1/2} \delta_N^{1/(p+2)},\ s_N \le (4K_p/C_p)^{1/p} \delta_N^{1/(p+2)}.$$
These estimates use only the lower semicontinuity of the weighted moment. Let $t_N=s_N/\varepsilon_N$. Then $0<\liminf t_N\leq\limsup t_N<\infty$. Along any subsequence with $t_N\to t$, dividing by $C_p\varepsilon_N^p/2$ gives
\begin{equation*}
p/2 + 1 \ge (p/2)t^{-2} + t^p \ge p/2 + 1
\end{equation*}
The minimum is attained only at $t=1$, hence $s_N\sim\varepsilon_N$. To track the energy deficit, recall that
\begin{equation*}
K_p = \frac{p + 2}{4} C_p \left( \frac{2}{p C_p} \right)^{p/(p+2)}, \ \frac{e(N)}{N} \le K_p \delta_N^{p/(p+2)}.
\end{equation*}
and the kinetic and potential contributions separately satisfy
\begin{equation*}
\frac{\delta_N}{2s_N^2} \le K_p \delta_N^{p/(p+2)}, \ \frac{C_p}{4} s_N^p \le K_p \delta_N^{p/(p+2)}.
\end{equation*}
Normalizing the exact energy identity now gives
\begin{equation*}
\frac{2e(N)}{N C_p \varepsilon_N^p} = \frac{p}{2} t_N^{-2} + \frac{p}{2} (1 - \delta_N) \frac{D_N}{\delta_N} t_N^{-2} + \frac{C_N}{C_p} t_N^p.
\end{equation*}
The left-hand side is bounded above by $p/2+1$. For $f(t)=pt^{-2}/2+t^p$, we have
\begin{equation*}
f'(t) = p t^{-3} (t^{p+2} - 1),
\end{equation*}
so $f(t)>f(1)$ for $t\ne1$.\\
\textbf{\textit{Step 4}} Write $A_N=2e(N)/(NC_p\varepsilon_N^p)$. Then
\[
A_N = \frac{p}{2} t_N^{-2} + B_N + (C_N/C_p) t_N^p, \  B_N = \frac{p}{2} (1 - \delta_N) (D_N/\delta_N) t_N^{-2} \ge 0.
\]
Since $A_N\leq f(1)$ and $f(t_N)\geq f(1)$, we have
\[
0\leq B_N+(C_N/C_p-1)_+t_N^p
 \leq(1-C_N/C_p)_+t_N^p=o(1).
\]
It follows that $D_N/\delta_N\to0$, $C_N\to C_p$, and
$
e(N)\sim N_*K_p\delta_N^{p/(p+2)},\ P_N\sim C_p\varepsilon_N^p.
$\\
\textbf{\textit{Step 5}} For $\mathcal D_t f(x)=t^{-1}f(x/t)$ in dimension two, we have
\[
\|\mathcal{D}_t f\|_2 = \|f\|_2, \ \|\nabla \mathcal{D}_t f\|_2 = t^{-1} \|\nabla f\|_2.
\]
Thus $\sup_{1/2\leq t\leq2}\|\mathcal D_t\|_{H^1\to H^1}\leq2$. For $\phi\in C_c^\infty$, the mean value theorem gives
\[
\begin{aligned}
\|\mathcal D_t\phi-\phi\|_{H^1}&\leq C_\phi|t-1|,\ 1/2\leq t\leq 2,\\
\|\mathcal D_tQ_0-Q_0\|_{H^1}&\leq3\|Q_0-\phi\|_{H^1}+C_\phi|t-1|.
\end{aligned}
\]
By density, we get
\[
\|\mathcal D_{t_N}w_N-Q_0\|_{H^1}
 \leq2\|w_N-Q_0\|_{H^1}+\|\mathcal D_{t_N}Q_0-Q_0\|_{H^1}\to0.
\]
Since $\varepsilon_N W_N(\varepsilon_N\,\cdot)=\sqrt N\,\mathcal D_{t_N}w_N$, we obtain
$
\varepsilon_N W_N(\varepsilon_N x) \to \sqrt{N_*/a_*} Q(x).
$
Theorem~\ref{t} and continuity of $c_m$ on the closed interval give
\[
\varepsilon_N\varphi_{m,N}(\varepsilon_N\,\cdot)\to
 c_m(\eta_*)\sqrt{N_*}\,Q_0\quad\text{in }H^1.
\]
In terms of the original variables the matched bounds yield
$
D_N = o(\delta_N), \ C_N \to C_p, \
\int V W_N^2 \sim N_* C_p \varepsilon_N^p
$
The kinetic energy satisfies
$
\int |\nabla W_N|^2 = N/s_N^2 \sim N_*/\varepsilon_N^2.
$
By Lemma~\ref{L8}, we have $\lambda_N\varepsilon_N^2=(-\ell_Ns_N^2)t_N^{-2}\to1$. The local $C^1$ and peak estimates follow from Lemma~\ref{L9} below.
\end{proof}
\begin{proof}[Proof of Theorem~\ref{T7}\textup{(ii)}]
\textbf{\textit{Step 1}} Let $V(x)=(|x|-A)^2$, $A>0$. For $z=Ae$, $e\in\mathbb S^1$, we have
\[
\frac{|Ae + \varepsilon x| - A}{\varepsilon} = \frac{2A(e \cdot x) + \varepsilon |x|^2}{|Ae + \varepsilon x| + A} \longrightarrow e \cdot x.
\]
The absolute value of the quotient is bounded by $|x|$. Center the mass-$N$ profile at $z$,
\[
r_{N,\varepsilon}(x) = \sqrt{N/a_*} \varepsilon^{-1} Q((x - z)/\varepsilon).
\]
The reverse triangle inequality gives
$
V(Ae + \varepsilon x)/\varepsilon^2 \le |x|^2.
$
Since $|x|^2Q^2\in L^1$, dominated convergence theorem yields
\begin{equation*}
(1/a_*) \int V(Ae + \varepsilon x)Q^2(x) = \varepsilon^2 [C_r + o(1)]
\end{equation*}
with $C_r=\int(e\cdot x)^2Q_0^2(x)\,dx$. Consequently,
$$
E_{-\gamma}(r_{N,\varepsilon}) = (N/2)[\delta_N \varepsilon^{-2} + (C_r + o(1))\varepsilon^2].
$$
Taking $\varepsilon_N=(\delta_N/C_r)^{1/4}$ gives $e(N)/N\leq\sqrt{C_r\delta_N}(1+o(1))$. More explicitly, the normal derivative of the distance function at $Ae$ satisfies
$
\frac{|Ae + \varepsilon x| - A}{\varepsilon} \to e \cdot x.
$
Since $Q_0$ is radial, its second moment matrix is a scalar multiple of the identity. Taking its trace gives
$
2C_r = \frac{1}{a_*} \int (x_1^2 + x_2^2)Q^2.
$
Thus only the normal second moment enters the leading term.
Since $\delta_N\varepsilon_N^{-2}=C_r\varepsilon_N^2$, we have
\begin{equation*}
\frac{E(r_{N,\varepsilon_N})}{N} = C_r \varepsilon_N^2 + o(\varepsilon_N^2) = \sqrt{C_r} \delta_N^{1/2} + o(\delta_N^{1/2}).
\end{equation*}
Rotation of the integration variables makes the error uniform in $e$.

By Lemma~\ref{L8}, $|y_N|\to A$ along the selected subsequence. Set
$
e_N = y_N/|y_N|, \ \beta_N = (|y_N| - A)/s_N.
$
We first estimate the normalized potential independently of the relative scales.\\
\textbf{\textit{Step 2}} Define $q_N(x)=(|y_N+s_Nx|-A)/s_N$. For $e_N\to e$ and $\beta_N\to\beta\in\mathbb R$, local uniform convergence of $q_N$ gives
\[
\begin{aligned}
\left| \int_{B_R} q_N^2 w_N^2 - \int_{B_R} (\beta + e \cdot x)^2 Q^2/a_* \right| &\le \|q_N^2\|_{\infty, B_R} \|w_N^2 - Q^2/a_*\|_{1, B_R} \\
&\quad + \|q_N^2 - (\beta + e \cdot x)^2\|_{\infty, B_R} \int_{B_R} Q^2/a_* \to 0.
\end{aligned}
\]
Here $\|w_N^2-Q_0^2\|_1\leq(\|w_N\|_2+\|Q_0\|_2)\|w_N-Q_0\|_2=o(1)$.
Indeed, uniformly on $B_R$ give that
\begin{equation*}
\begin{aligned}
(|y_N + s_N x| - A)/s_N = \beta_N + e_N \cdot x + O(s_N |x|^2).
\end{aligned}
\end{equation*}
Passing to a further subsequence, let $e_N\to e$ and $\beta_N\to\beta\in[-\infty,\infty]$. Since $\int x Q_0^2\,dx=0$ and $\|Q_0\|_2=1$. For finite $\beta$, Fatou's lemma gives
\begin{equation*}
\begin{aligned}
\liminf P_N/s_N^2 \ge (1/a_*) \int (\beta + e \cdot x)^2 Q^2 = C_r + \beta^2.
\end{aligned}
\end{equation*}
 For the uniform remainder put $r_N=|y_N|\geq A/2$. Rationalizing the difference gives
\[
|y_N+s_Nx|-r_N-s_N e_N\cdot x
 =\frac{s_N^2(|x|^2-(e_N\cdot x)^2)}
 {|y_N+s_N x|+r_N+s_N e_N\cdot x}.
\]
For $s_NR<A/4$, the denominator is bounded below by $A/2$, whence
\begin{equation*}
||y_N + s_N x| - r_N - s_N e_N \cdot x| \le C_A s_N^2 |x|^2 \ (|x| \le R).
\end{equation*}
Dividing by $s_N$ yields the local expansion and
\begin{equation*}
\int_{B_R} \frac{V(y_N + s_N x)}{s_N^2} w_N^2 \to \frac{1}{a_*} \int_{B_R} (\beta + e \cdot x)^2 Q^2.
\end{equation*}
Nonnegativity permits $R\uparrow\infty$ after taking the lower limit in $N$.

If $|\beta_N|\to\infty$, then $|q_N|\geq(|\beta_N|-R)_+$ on $B_R$, so
$
\frac{P_N}{s_N^2}\geq (|\beta_N|-R)_+^2\int_{B_R}w_N^2\longrightarrow\infty.
$\\
\textbf{\textit{Step 3}} Thus $\liminf P_N/s_N^2\geq C_r$. Using $P_N\geq C_rs_N^2/2$ and $e(N)/N\leq C_E\delta_N^{1/2}$ gives $$\frac{\delta_N}{2s_N^2} \le C_E \delta_N^{1/2},\ \frac{C_r}{4} s_N^2 \le C_E \delta_N^{1/2},$$ which implies that $$s_N \ge (2C_E)^{-1/2} \delta_N^{1/4},\ s_N \le (4C_E/C_r)^{1/2} \delta_N^{1/4}.$$
In particular, $P_N/s_N^2\leq2C_E\delta_N^{1/2}/s_N^2=O(1)$, excluding unbounded normal displacements.
Equivalently, the two estimates give
$
c \delta_N^{1/4} \le s_N \le C \delta_N^{1/4}
$
The localized bound of Step 2 now implies
\[
|\beta_N|\leq R+\left(\frac{P_N}{s_N^2\int_{B_R}w_N^2}\right)^{1/2}\leq C_R.
\]
In physical variables,
$
\big||y_N|-A\big|\leq C s_N\leq C'\delta_N^{1/4}.
$
Thus both $t_N=s_N/\varepsilon_N$ and $\beta_N$ are bounded, with $\inf t_N>0$ near the threshold.

Along $t_N\to t>0$ and $\beta_N\to\beta$, the energy bounds imply
\begin{equation*}
\begin{aligned}
1 \ge \frac{1}{2} [t^{-2} + (1 + \beta^2/C_r)t^2] \ge \sqrt{1 + \beta^2/C_r} \ge 1.
\end{aligned}
\end{equation*}
\textbf{\textit{Step 4}} For $B=1+\beta^2/C_r$ and $t>0$, we have
\[
\frac{1}{2}(t^{-2} + B t^2) - \sqrt{B} = \frac{1}{2}(t^{-1} - \sqrt{B} t)^2 \ge 0.
\]
Consequently, the energy can reach the trial bound only if $B=1$ and $t^{-1}=\sqrt B\,t$. This proves $t=1$ and $\beta=0$ for every subsequential limit.

To identify the remaining terms, set
$
t_N = \frac{s_N}{\varepsilon_N}, \ L_N = \frac{P_N}{C_r s_N^2}, \ \varepsilon_N^4 = \frac{\delta_N}{C_r}.
$
The normalized identity reads
\begin{equation*}
\frac{e(N)}{N C_r \varepsilon_N^2} = \frac{1}{2} t_N^{-2} + \frac{1}{2} (1 - \delta_N) \frac{D_N}{\delta_N} t_N^{-2} + \frac{1}{2} L_N t_N^2.
\end{equation*}
The trial upper bound gives a limit superior at most one. In addition,
$
\frac{P_N}{s_N^2} \le \frac{2e(N)}{N s_N^2} \le C.
$
Thus each convergent subsequence satisfies
\begin{equation*}
1 \ge \frac{1}{2} \left[ t^{-2} + \left( 1 + \frac{\beta^2}{C_r} \right) t^2 \right] \ge \sqrt{1 + \frac{\beta^2}{C_r}} \ge 1.
\end{equation*}
The equality conditions give $s_N/\varepsilon_N\to1$ and $|y_N|-A=o(s_N)$.\\
\textbf{\textit{Step 5}} Since $\liminf L_N\geq1$ and $D_N\geq0$, both the normalized deficit and the excess potential energy must vanish. Consequently,
\[
\begin{aligned}
e(N) &= N C_r \varepsilon_N^2 [1 + o(1)] = N_* \sqrt{C_r} \delta_N^{1/2} [1 + o(1)], \\
\int V W_N^2 &= N P_N = N C_r s_N^2 [1 + o(1)] = N_* C_r \varepsilon_N^2 [1 + o(1)], \\
\int |\nabla W_N|^2 &= N/s_N^2 = N_*/\varepsilon_N^2 [1 + o(1)], \ \lambda_N \varepsilon_N^2 = (-\ell_N s_N^2)(\varepsilon_N/s_N)^2 \longrightarrow 1.
\end{aligned}
\]
Since $|c(\eta_N)|=1$, these identities hold for $\Phi_N$. Indeed, subtracting $(t_N^{-2}+t_N^2)/2$ from the normalized identity gives
\[
0\leq(1-\delta_N)\frac{D_N}{\delta_N}t_N^{-2}+(L_N-1)_+t_N^2
 \leq (1-L_N)_+t_N^2+o(1)=o(1).
\]
Hence
\begin{equation*}
\frac{D_N}{\delta_N} \to 0, \ L_N \to 1, \ \frac{e(N)}{N C_r \varepsilon_N^2} \to 1.
\end{equation*}
In particular, the two leading contributions to the minimum energy have the same magnitude. Restoring the original normalization gives
$
D_N = o(\delta_N), \ P_N/s_N^2 \to C_r,
$
and $e(N)=N_*\sqrt{C_r\delta_N}(1+o(1))$. For every global maximum point $z_N$, Lemma~\ref{L9} gives $|z_N-y_N|=o(s_N)$. Therefore
$
(|z_N| - A)/\varepsilon_N \to 0.
$
\end{proof}
\begin{lemma}\label{L9}
Under the hypotheses of Theorem~\ref{T7}, let $w_N\to Q_0=Q/\sqrt{a_*}$ in $H^1$ as in Lemma~\ref{L8}. Then
\[
w_N\to Q_0\ \text{in }C^1_{\rm loc}(\mathbb R^2),\
 \lim_{R\to\infty}\limsup_{N\uparrow N_*}\sup_{|x|>R} w_N(x)=0.
\]
Every maximum point $z_N$ of $W_N$ satisfies $(z_N-y_N)/s_N\to0$. In the power-law case one may take $y_N=0$.
\end{lemma}
\begin{proof}
\textbf{\textit{Step 1}} The rescaled equation reads
\begin{equation*}
\begin{aligned}
-\Delta w_N + s_N^2 V(y_N + s_N x) w_N = s_N^2 \ell_N w_N + a_N w_N^3.
\end{aligned}
\end{equation*}
Fix $R>0$ and $q>2$. Since $(y_N)$ is bounded, $s_N\to0$ and $s_N^2\ell_N\to-1$, we have
\[
\begin{aligned}
\sup_{B_{2R}}s_N^2 V(y_N+s_N x)=o(1),\
\|\Delta w_N\|_{L^q(B_{2R})}\leq C_R\big(\|w_N\|_{L^q(B_{2R})}+\|w_N\|_{L^{3q}(B_{2R})}^3\big)\leq C_{R,q}.
\end{aligned}
\]
Interior compactness in $C^{1,\alpha}(\overline B_R)$, $0<\alpha<1-2/q$, identifies $Q_0$ as the only possible limit. To control maxima outside compact sets, note that $\ell_N<0$ eventually. Thus
\[
-\Delta w_N\leq h_Nw_N,\ h_N=a_Nw_N^2,\
 \sup_N\|h_N\|_2\leq a_*\sup_N\|w_N\|_4^2=:H_0<\infty.
\]
The local estimate proved in Step 3 is uniform in $x$ and $N$,
$
\sup_{B_1(x)} w_N \le C \|w_N\|_{L^2(B_2(x))}
$
Strong convergence in $L^2$ then implies
$
\lim_{R \to \infty} \limsup_{N} \sup_{|x| > R} w_N(x) = 0.
$
Each $w_N$ vanishes at infinity by the same estimate and hence attains its maximum.\\
\textbf{\textit{Step 2}} For $\epsilon>0$ choose $R$ such that $\|Q_0\|_{L^2(B_R^c)}<\epsilon$. Then
\[
\limsup_{N\uparrow N_*}\|w_N\|_{L^\infty(B_{R+2}^c)}
\leq C\limsup_{N\uparrow N_*}\|w_N\|_{L^2(B_R^c)}\leq C\epsilon.
\]
Since $w_N(0)\to Q_0(0)>0$, all global maxima lie in a fixed ball for $N$ close to $N_*$.

For completeness, the local estimate in Step 1 gives
\begin{equation*}
\|w_N\|_{W^{2,q}(B_R)} \le C_R \left( \|w_N\|_{L^q(B_{2R})} + \|w_N^3\|_{L^q(B_{2R})} \right) \le C_{R,q}.
\end{equation*}
Compactness of $W^{2,q}(B_R)\hookrightarrow C^1(\overline B_{R/2})$ gives convergence on every fixed ball.

For $R>3$, $B_2(x)\subset B_{R-2}^c$ whenever $|x|>R$. Consequently,
\begin{equation*}
\sup_{|x| > R} w_N(x) \le C \left( \int_{|z| > R-2} w_N(z)^2 \, dz \right)^{1/2}.
\end{equation*}
Let $\xi_N$ be any maximum point of $w_N$. Passing to a subsequence with $\xi_N\to x_*$, local uniform convergence and $w_N(\xi_N)\geq w_N(x)$ give
$
Q(x_*) \ge Q(x) \ \text{for every fixed } x.
$
By strict radial decrease $x_*=0$. Since the choice was arbitrary, we have
\[
\sup_{z\in\operatorname*{arg\,max}W_N}\frac{|z-y_N|}{s_N}\longrightarrow0.
\]
It remains to establish the uniform local estimate. Write $w=w_N$, $h=h_N$ and let $B_r\subset B_R$ be concentric, $1\leq r<R\leq2$. Choose $\eta\in C_c^\infty(B_R)$ equal to one on $B_r$, with $0\leq\eta\leq1$ and $|\nabla\eta|\leq C/(R-r)$.\\
\textbf{\textit{Step 3}} Testing $-\Delta w\leq hw$ with $\eta^2w^{\beta-1}$, $\beta\geq2$, gives
\[
(\beta - 1) \int \eta^2 w^{\beta-2} |\nabla w|^2 + 2 \int \eta w^{\beta-1} \nabla w \cdot \nabla \eta \le \int h \eta^2 w^\beta.
\]
Set $J=\int\eta^2w^{\beta-2}|\nabla w|^2$ and $K=\int|\nabla\eta|^2 w^\beta$. By Young's inequality, we have
\[
2\eta w^{\beta-1} |\nabla w| |\nabla \eta| \le \frac{\beta - 1}{2} \eta^2 w^{\beta-2} |\nabla w|^2 + \frac{2}{\beta - 1} |\nabla \eta|^2 w^\beta.
\]
Thus $J\leq2(\beta-1)^{-1}\int h z^2+4(\beta-1)^{-2}K$ for $z=\eta w^{\beta/2}$. The product rule gives
\[
\int |\nabla z|^2 \le 2K + \frac{1}{2}\beta^2 J \le C\beta^2 \left( K + \int h z^2 \right),
\]
where $C$ is independent of the ball center. In particular,
$
\int |\nabla z|^2 \le C \beta^2 \left[ \int |\nabla \eta|^2 w^\beta + \int h z^2 \right].
$
By H\"older's inequality and planar interpolation, we have
\begin{equation*}
\begin{aligned}
\int h z^2 &\le \|h\|_2 \|z\|_4^2 \le \|h\|_2 [\varepsilon \|\nabla z\|_2^2 + C \varepsilon^{-1} \|z\|_2^2]
\end{aligned}
\end{equation*}
Taking $\varepsilon=(2C(1+H_0)\beta^2)^{-1}$ and absorbing the gradient term, we find
\begin{equation*}
\begin{aligned}
\|\nabla z\|_2^2 + \|z\|_2^2 \le [C \beta^4/(R - r)^2] \int_{B_R} w^\beta
\end{aligned}
\end{equation*}
The Sobolev inequality applied to the zero extension of $z$ yields
\begin{equation*}
\begin{aligned}
\|w\|_{L^{2\beta}(B_r)} \le [C \beta^4/(R - r)^2]^{1/\beta} \|w\|_{L^\beta(B_R)}.
\end{aligned}
\end{equation*}
With $\beta_k=2^{k+1}$ and $R_k=1+2^{-k}$, iteration gives the required $L^\infty$ estimate. To justify the power test independently of any uniform $L^\infty$ bound, let $w_L=\min(w,L)$ and set
\[
\varphi = \eta^2 w w_L^{\beta-2}, \ z_L = \eta w w_L^{(\beta-2)/2}.
\]
Since $\varphi\in H_0^1(B_R)$ is nonnegative, it is an admissible test. The gradient terms satisfy
\[
\begin{aligned}
\nabla(ww_L^{\beta-2})=
 \begin{cases}(\beta-1)w^{\beta-2}\nabla w,&w<L,\\ L^{\beta-2}\nabla w,&w\geq L,\end{cases}
\end{aligned}
\]
and
\begin{equation*}
2\eta w w_L^{\beta-2} |\nabla \eta| |\nabla w| \le \frac{1}{2} \eta^2 w_L^{\beta-2} |\nabla w|^2 + 2 |\nabla \eta|^2 w^2 w_L^{\beta-2}.
\end{equation*}
Consequently, we have
\begin{equation*}
\int |\nabla z_L|^2 \le C \beta^2 \left[ \int |\nabla \eta|^2 w^2 w_L^{\beta-2} + \int h z_L^2 \right].
\end{equation*}
Extending $z_L$ by zero gives
\begin{equation*}
\|z_L\|_4^2 \le C \|z_L\|_2 \|\nabla z_L\|_2 \le \epsilon \|\nabla z_L\|_2^2 + C \epsilon^{-1} \|z_L\|_2^2.
\end{equation*}
Choosing $\epsilon=(2C(1+H_0)\beta^2)^{-1}$ yields
\begin{equation*}
\|\nabla z_L\|_2^2 + \|z_L\|_2^2 \le \frac{C(1 + H_0)^2 \beta^4}{(R - r)^2} \int_{B_R} w^2 w_L^{\beta-2}.
\end{equation*}
For each fixed $\beta$ with $w\in L^\beta(B_R)$, monotone convergence on the right and weak lower semicontinuity on the left justify the passage $L\to\infty$. The iteration starts at $\beta=2$. More explicitly, $R_k-R_{k+1}=2^{-k-1}$, and the successive factors satisfy
$
A_k = [C \beta_k^4 (R_k - R_{k+1})^{-2}]^{1/\beta_k}, \ \log A_k \le \frac{C_0 + C_1 k}{2^{k+1}}.
$
Therefore
\[
\begin{aligned}
\prod_{k=0}^\infty A_k&\leq
 \exp\left(\sum_{k=0}^\infty\frac{C_0+C_1k}{2^{k+1}}\right)<\infty,\\
 \|w\|_{L^\infty(B_1(x))}&\leq
 \liminf_{k\to\infty}\|w\|_{L^{\beta_k}(B_{R_k}(x))}
 \leq C\|w\|_{L^2(B_2(x))}.
\end{aligned}
\]
\textbf{\textit{Step 4}}Set $\xi_N=(z_N-y_N)/s_N\to0$ and $t_N=s_N/\varepsilon_N\to1$. Then
\[
\varepsilon_N W_N(z_N + \varepsilon_N x) = \sqrt{N} t_N^{-1} w_N(\xi_N + t_N^{-1} x).
\]
Let $f_N=\varepsilon_NW_N(z_N+\varepsilon_N\,\cdot)$, $f=\sqrt{N_*}Q_0$. By the chain rule, we have
\[
\nabla f_N(x)=\sqrt N\,t_N^{-2}(\nabla w_N)(\xi_N+t_N^{-1}x).
\]
For any compact $K$ the arguments belong to a fixed compact set $K'$ for $N$ sufficiently close to $N_*$. Thus
\[
\begin{aligned}
\|f_N-f\|_{C^1(K)}&\leq C\|w_N-Q_0\|_{C^1(K')}+o(1)\to0,\\
\|f_N-f\|_{H^1}&\leq C\|w_N-Q_0\|_{H^1}+o(1)\to0.
\end{aligned}
\]
The second estimate follows from continuity of translations and dilations in $H^1$. Consequently,
\[
\begin{aligned}
\|c_m(\eta_N) f_N - c_m(\eta_*) f\|_{H^1} \le |c_m(\eta_N)| \|f_N - f\|_{H^1} + |c_m(\eta_N) - c_m(\eta_*)| \|f\|_{H^1} \longrightarrow 0.
\end{aligned}
\]
The same bound holds in $C^1(K)$ for each compact $K$. By Theorem~\ref{t}, all nonzero components have the same maximum set as $W_N$. In particular, the normalized profile satisfies
\begin{equation*}
\varepsilon_N u_N(z_N + \varepsilon_N x) = t_N^{-1} w_N(\xi_N + t_N^{-1} x) \longrightarrow Q(x)/\sqrt{a_*}
\end{equation*}
in $H^1$ and $C^1_{\rm loc}$. Every subsequence has the same limit after centering at a maximum, even when $z_N/|z_N|$ does not converge in the ring case. Moreover,
\begin{equation*}
\frac{||z_N| - |y_N||}{\varepsilon_N} \le \frac{|z_N - y_N|}{s_N} \frac{s_N}{\varepsilon_N} \to 0,
\end{equation*}
which yields $|z_N|-A=o(\varepsilon_N)$. To obtain uniform exponential decay, choose $R_0$ so large that $a_Nw_N^2\leq1/4$ for $|x|\geq R_0$. Since $-s_N^2\ell_N\geq3/4$ eventually,
\begin{equation*}
-\Delta w_N + c_N(x) w_N = 0, \ c_N(x) = s_N^2 V(y_N + s_N x) - s_N^2 \ell_N - a_N w_N^2 \ge \frac{1}{2}.
\end{equation*}
Thus $(-\Delta+1/2)w_N\leq0$ in $B_{R_0}^c$. Take $K\geq\sup_{N,|x|=R_0}w_N(x)$ and $0<c<1/\sqrt2$. Set
\begin{equation*}
H(x) = K \exp\{-c(|x| - R_0)\},
\end{equation*}
since $(-\Delta+1/2)H=(1/2-c^2+c/|x|)H>0$, exterior comparison yields
\begin{equation*}
0 < w_N(x) \le C \exp(-c|x|) \ (|x| \ge R_0)
\end{equation*}
uniformly for $N$ sufficiently close to $N_*$. In particular, for every $p>0$, we have
\begin{equation*}
\int_{|x| > R} |x|^p w_N^2 \le C \int_{|x| > R} |x|^p e^{-2c|x|} \longrightarrow 0
\end{equation*}
uniformly in $N$. Thus $\int |x|^pw_N^2\to C_p$. For the ring potential, we get
\begin{equation*}
\frac{||y_N + s_N x| - A|}{s_N} \le |\beta_N| + |x|.
\end{equation*}
Since $\beta_N\to0$, uniform integrability gives, along $e_N\to e$,
\[
\frac{P_N}{s_N^2}=\int\left(\frac{|y_N+s_Nx|-A}{s_N}\right)^2w_N^2
 \to\int(e\cdot x)^2Q_0^2=C_r.
\]
This recovers the weighted moment after the normal displacement has been determined. Evaluating the centered profile at zero gives
$
\varepsilon_N \max_x W_N(x) \to \sqrt{\frac{N_*}{a_*}} Q(0).
$
For a nonzero component,
\[
\|\varphi_{m,N}\|_\infty=\frac{c_m(\eta_N)}{\varepsilon_N}
 \sqrt{\frac{N_*}{a_*}}Q(0)(1+o(1)).
\]
For $|\eta_*|<F$, $c_m(\eta_*)>0$. At either endpoint, Theorem~\ref{T6} determines the additional vanishing factors. The moduli of complex representatives satisfy the same estimates.
\end{proof}
\section{Proof of Theorem \ref{T8}}\label{S7}
\begin{proof}
By Theorem~\ref{T5}, the positive scalar minimizer is unique for sufficiently small $N$. Since $V(Rx)=V(x)$ for every $R\in SO(2)$, we have
\[
\|W_N(R\,\cdot)\|_2^2=N,\ E_b(W_N(R\,\cdot))=e_b(N),
\]
which implies that $W_N(R\,\cdot)=W_N.$
Theorem~\ref{t} transfers radiality to each spin component.
Suppose there are radial minimizers along $N\uparrow N_*$. By Theorem~\ref{T7}(ii), after extraction $y_N\to y_*$ with $|y_*|=A$. For every $d>0$ we claim
$
\int_{B_d(y_*)} W_N^2 \to N_*.
$
Taking $0<d<A/3$ gives disjoint balls centered at $\pm y_*$. Radial symmetry would imply
\[
N\geq\int_{B_d(y_*)}W_N^2+\int_{B_d(-y_*)}W_N^2=
 2\int_{B_d(y_*)}W_N^2\to2N_*,
\]
contrary to $N\to N_*>0$. To prove the claim, write $u_n=W_{N_n}/\sqrt{N_n}$ and $w_n=s_n u_n(y_n+s_n\,\cdot)\to Q_0$ in $L^2$. Given $\epsilon>0$, take $R$ with $\int_{B_R}Q_0^2>1-\epsilon$. For $n$ large, $y_n+s_n B_R\subset B_d(y_*)$, and hence
\begin{equation*}
\liminf \int_{B_d(y_*)} u_n^2 \ge \lim \int_{B_R} w_n^2 > 1 - \epsilon.
\end{equation*}
Letting $\epsilon\downarrow0$ proves the claim. More generally, for $f\in C_b(\mathbb R^2)$, we have
\[
\begin{aligned}
\left|\int f W_{N_n}^2-N_n f(y_*)\right|
&\leq N_n\|f\|_\infty\|w_n^2-Q_0^2\|_1+N_n\int|f(y_n+s_nx)-f(y_*)|Q_0^2(x)\,dx=o(1).
\end{aligned}
\]
Thus, writing $W_n=W_{N_n}$, we get
$
\int f(x) W_n(x)^2 \, dx \longrightarrow N_* f(y_*).
$
Equivalently, $W_n^2\,dx\rightharpoonup N_*\delta_{y_*}$ as finite measures. The argument applies to any choice of radial minimizers with $N_j\in(N_*-1/j,N_*)$. Hence a single interval $(N_2,N_*)$ excludes all radial minimizers, uniformly in the magnetization.

For $T_\alpha u=u(R_\alpha\,\cdot)$, density of $C_c^\infty$ and radiality of $V$ yield
\[
\begin{aligned}
\|T_\alpha u\|_V&=\|u\|_V,\ \|T_\alpha u-u\|_V&\leq 2\|u-v\|_V+\|T_\alpha v-v\|_V
 \ (v\in C_c^\infty).
\end{aligned}
\]
Thus $\alpha\mapsto T_\alpha W_N$ is continuous in $H_V$. For nonradial $W_N$ there is $\alpha_0$ with $d_0=\|T_{\alpha_0}W_N-W_N\|_V>0$, so
\[
[0,d_0]\subset\{\|T_\alpha W_N-W_N\|_V:\alpha\in[0,2\pi]\}.
\]
All elements of the orbit $c(M/N)T_\alpha W_N$ minimize the constrained energy. Distinct nonnegative envelopes remain distinct under internal phase transformations.
\end{proof}

	\section*{Acknowledgments}
	This paper was completed when Maoding Zhen was visiting the Chinese University of Hong Kong. He is grateful to the members in the department of Mathematics at Chinese University of Hong Kong for their invitation and hospitality. The research of Juncheng Wei is partially supported by National R\&D Program of China (No. 2022YFA1005602) and Hong Kong General Research Fund "New frontiers in singular limits of nonlinear partial differential equation". Maoding Zhen was supported by Anhui Provincial Natural Science Foundation (No.2608085MA003).
	
\section*{Declaration of AI assistance}

This work continues a series of our previous studies on spinor Bose--Einstein condensates. Since 2025, we have been interested in the classification of solutions to general spin-\(F\) systems. A major difficulty lies in the algebraic complexity of the spin-dependent interactions for arbitrary integer spin. In the present work, we used ChatGPT (OpenAI) to assist with the algebraic computations and the analysis of the spin-dependent interaction structure. These algebraic results enabled us to extend the variational ideas developed in our previous works to the classification of ground states for general spin-\(F\) systems. We also used AI to  discuss technical details of the proofs, and assist in the preparation of the manuscript. The authors take full responsibility for all mathematical results and proofs presented in this work.

\end{document}